\documentclass[letterpaper,11pt]{article}

\usepackage[margin=1in]{geometry}
\usepackage{graphicx}
\usepackage{amsmath,amssymb,amsthm,bm}
\usepackage{enumerate}
\usepackage{xcolor}

\usepackage[
    bookmarksnumbered=true,
    bookmarksopen=true,
    colorlinks=true,
    citecolor=red,
    linkcolor=blue,
    anchorcolor=red,
    urlcolor=blue
]{hyperref}

\newtheorem{theorem}{Theorem}[section]
\newtheorem{lemma}[theorem]{Lemma}
\newtheorem{proposition}[theorem]{Proposition}

\def\R{\mathbb{R}}
\def\P{\mathbb{P}}
\def\Prob{\mathbb{P}}
\def\E{\mathbb{E}}
\def\N{\mathcal{N}}

\def\cA{\mathcal{A}}
\def\cB{\mathcal{B}}
\def\cE{\mathcal{E}}
\def\cF{\mathcal{F}}
\def\cH{\mathcal{H}}
\def\cP{\mathcal{P}}
\def\cR{\mathcal{R}}
\def\sF{\mathsf{F}}
\def\sP{\mathsf{P}}

\def\b{\mathbf{b}}
\def\e{\mathbf{e}}
\def\g{\mathbf{g}}
\def\h{\mathbf{h}}
\def\q{\mathbf{q}}
\def\u{\mathbf{u}}
\def\v{\mathbf{v}}
\def\w{\mathbf{w}}
\def\x{\mathbf{x}}
\def\z{\mathbf{z}}

\def\A{\mathbf{A}}
\def\B{\mathbf{B}}
\def\D{\mathbf{D}}
\def\I{\mathbf{I}}
\def\M{\mathbf{M}}
\def\O{\mathbf{O}}
\def\W{\mathbf{W}}
\def\Y{\mathbf{Y}}

\def\btheta{\boldsymbol{\theta}}
\def\bfeta{\boldsymbol{\eta}}

\newcommand{\ceil}[1]{\left\lceil #1 \right\rceil}
\newcommand{\pnorm}[2]{\lVert #1\rVert_{#2}}
\newcommand{\Bigpnorm}[2]{\Big\lVert#1\Big\rVert_{#2}}
\newcommand{\iprod}[2]{\left\langle#1,#2\right\rangle}

\DeclareMathOperator{\Var}{Var}
\DeclareMathOperator{\Cov}{Cov}
\DeclareMathOperator{\diag}{Diag}
\DeclareMathOperator{\Tr}{Tr}
\def\sgn{\operatorname{sgn}}
\def\op{\mathrm{op}}

\DeclareMathOperator{\sph}{sph}
\DeclareMathOperator{\smc}{\mathsf{sc}}
\DeclareMathOperator{\rand}{\mathsf{null}}
\DeclareMathOperator{\info}{\mathsf{info}}
\def\wk{\mathsf{wk}}
\newcommand{\II}{I\!I}
\newcommand{\III}{I\!I\!I}

\def\eps{\varepsilon}
\def\d{\mathrm{d}}
\renewcommand{\tilde}{\widetilde}

\begin{document}

\title{Non-asymptotic dynamical mean field theory of Langevin algorithms in the spiked matrix model}

\author{Yuchen Chen\qquad George Giapitzakis\footnote{Supported by the Onassis Foundation  - Scholarship ID: F ZU 020-2/2026-2027 and the A.G. Leventis Foundation.}\qquad Yandi Shen}
\date{}

\maketitle

\begin{abstract}
We study discrete-time Langevin dynamics with a soft spherical constraint in the rank-one spiked Wigner model, starting from a random initialization. Classical dynamical mean field theory (DMFT), which takes the large-$N$ limit at each fixed time, fails to capture signal recovery from such an initialization, as the initial overlap of order $N^{-1/2}$ vanishes in the limit, and the limiting overlap remains zero at every finite time. To overcome this limitation, we develop a non-asymptotic theory of DMFT based on a spectral representation of the dynamics. For every fixed signal strength $\lambda>1$ and sufficiently small step size $\gamma$, we identify a critical inverse temperature $\beta_c(\gamma,\lambda)$ above which the dynamics achieve weak recovery within $O(\log N)$ iterations with high probability. Moreover, the absolute correlation with the spike approaches $\sqrt{(1-\lambda^{-2})(1-\beta_c(\gamma,\lambda)/\beta)}$ at an exponential rate, up to a finite-size error controlled uniformly over a polynomial time horizon. As $\gamma\rightarrow0$, both the critical inverse temperature and the limiting correlation agree with their counterparts for a sample from the invariant Gibbs distribution of the corresponding Langevin diffusion.
\end{abstract}

\setcounter{tocdepth}{2}
\tableofcontents

\section{Introduction}
We consider the spiked Wigner model
\begin{align}\label{eq:model}
\Y=\frac{\lambda}{N}\btheta^\star\btheta^{\star\top}+\W,
\end{align}
where $\lambda>0$ is the signal strength and $\btheta^\star\in\R^N$ is an unknown deterministic signal with $\pnorm{\btheta^\star}{}^2=N$. The noise matrix $\W$ is symmetric, with independent centered upper-triangular entries satisfying
\begin{align}\label{eq:W_wigner}
\E W_{ij}^2=\frac1N\quad(i<j),\qquad \E W_{ii}^2=\frac2N,\qquad \sup_{N\geq1}\max_{1\leq i\leq j\leq N} \pnorm{\sqrt N\,W_{ij}}{\psi_2}\leq C_{\W},
\end{align}
for a fixed constant $C_{\W}>0$, where $\pnorm{\cdot}{\psi_2}$ denotes the sub-Gaussian norm. Given $\Y$, our goal is to estimate $\btheta^\star$ up to the inherent sign symmetry.

The spiked Wigner model provides a canonical setting for several fundamental problems: spectral phase transitions in random matrix theory \cite{baik2005phase,benaychgeorges2011eigenvalues}, detection limits in hypothesis testing \cite{perry2018optimality,el2020fundamental}, and the connections between statistical inference and spin glasses in statistical physics \cite{lesieur2017constrained}. For the estimation problem we consider, its static properties are well understood. For example, a series of work \cite{deshpande2016asymptotic, krzakala2016mutual, barbier2016mutual, lelarge2019fundamental} characterize the asymptotic mutual information and minimum mean square error, thereby deriving the information-theoretic limits of estimating $\btheta^\star.$ The well-understood statistical limits of the spiked Wigner model make it a useful benchmark for studying the dynamical aspects of signal recovery, where precise theoretical characterizations are less known.

Motivated by their widespread applications in sampling and statistical learning, we study Langevin algorithms for the model \eqref{eq:model}. For a differentiable confining function $f:\R_+\to\R$, the continuous-time dynamic is
\begin{align}\label{eq:langevin_dynamic_main}
\d\btheta^t = \bigg(\Y\btheta^t-f'\Big(\frac{1}{N}\pnorm{\btheta^t}{}^2\Big)\btheta^t\bigg)\d t+\beta^{-1/2}\d\B^t,
\end{align}
where $\beta>0$ is the inverse temperature and $(\B^t)_{t\geq 0}$ is a standard Brownian motion in $\R^N$, independent of $(\W,\btheta^0)$. We focus on its discretization
\begin{align}\label{eq:langevin}
\btheta^{t+1} = \btheta^t+\gamma\bigg(\Y\btheta^t-f'\Big(\frac{1}{N}\pnorm{\btheta^t}{}^2\Big)\btheta^t\bigg)+\sqrt{\frac{\gamma}{\beta}}\b^t,
\end{align}
where $\gamma>0$ is the step size and $(\b^t)_{t\geq0}$ are independent $\N(0,\I_N)$ vectors, independent of $(\W,\btheta^0)$. Equivalently, this is gradient descent on the objective $\frac{N}{2}f(\pnorm{\btheta}{}^2/N)-\frac{1}{2}\btheta^\top\Y\btheta$, with independent Gaussian noise added at each iteration.

A standard tool for describing the trajectory of first-order algorithms such as (\ref{eq:langevin_dynamic_main}) and (\ref{eq:langevin}) in high dimensions is dynamical mean field theory (DMFT). Originating in the study of spin glasses \cite{sompolinsky1982relaxational,crisanti1993spherical,cugliandolo1993analytical}, it reduces the high-dimensional dynamics to a low-dimensional effective stochastic process, whose correlation and response functions solve a closed system of integro-differential equations. Rigorous versions, which take the limit $N\to\infty$ over fixed time horizons, have been established for spherical spin glasses \cite{benarous2006cugliandolo} and, more recently, for broad classes of first-order algorithms with random data \cite{celentano_high-dimensional_2021,gerbelot2024rigorous}.

For the continuous-time dynamic (\ref{eq:langevin_dynamic_main}), \cite{liang2022high} extend these equations to the spiked matrix model (\ref{eq:model}): they derive a closed system for the signal overlap and correlation, and further analyze its long-time behavior, obtaining an explicit formula for the limiting correlation. However, a key limitation is that their asymptotic characterization predicts non-trivial recovery only from an informative initialization (i.e., nonzero initial overlap with the signal). In practice, an informative start is often obtained through a specially designed procedure such as spectral initialization. Such an initialization depends on the data $\Y$, however, and the corresponding DMFT characterization and its long-time analysis become considerably more involved \cite{chen2025learning}.  A simpler, model-agnostic alternative is the random initialization
\begin{align}\label{eq:random_init}
\btheta^0\sim\N(0,\I_N),
\end{align}
drawn independently of $\W$. Its theoretical analysis remains challenging, as the initial overlap is microscopic and its growth is not captured by the fixed-time characterization of \cite{liang2022high}. This motivates the following question:
\begin{quote}
    \emph{Can we precisely characterize the trajectory of the discrete-time Langevin dynamic (\ref{eq:langevin}) from the random initialization (\ref{eq:random_init})?}
\end{quote}
We answer this question by developing a non-asymptotic analysis that follows (\ref{eq:langevin}) from random initialization through weak recovery, and then tracks the overlap and second moment using DMFT over polynomially many iterations.

\subsection{Overview of the main result}
For simplicity of presentation, we state our main result for the quadratic confining function $f(q)=q^2/2$, which we fix in \eqref{eq:langevin_dynamic_main} and \eqref{eq:langevin} from here on; more general $f$ are discussed after Theorem \ref{thm:main}. To state it, define
\begin{align}\label{eq:empirical_coefficients}
\rho_{N,t}:=\frac{1}{N}\iprod{\btheta^t}{\btheta^\star},\qquad m_{N,t}:=\frac{1}{N}\pnorm{\btheta^t}{}^2
\end{align}
to be the empirical signal overlap and second moment respectively, which determine the absolute correlation between the iterate and the signal as $|\rho_{N,t}|/\sqrt{m_{N,t}}$.
Define the weak recovery time
\begin{align}
\label{eq:weak_recover_def}
    \tau_{\wk}:=\inf\{t\geq0:|\rho_{N,t}|\geq c_{\wk}\},
\end{align}
for a sufficiently small $c_{\wk} > 0$ independent of $N$.

Let $\mu_{\smc}$ denote the semicircle law on $[-2,2]$, with density $\frac{1}{2\pi}\sqrt{4-x^2}$, and let $S(z):=\int(z-x)^{-1}\mu_{\smc}(\d x)$ for $z\in\R\setminus[-2,2]$ be its Stieltjes transform. For $\lambda>1$, let $\tilde\lambda:=\lambda+\lambda^{-1}$, which is the limit of the largest eigenvalue of $\Y$ \cite{baik2005phase,knowles2013isotropic}. For sufficiently small $\gamma>0$, define the critical inverse temperature
\begin{align}\label{eq:beta_crit}
\beta_c(\gamma,\lambda) := \frac{S(\tilde\lambda)-S(\tilde\lambda-2/\gamma)}{2\tilde\lambda} =\frac{1}{2(\lambda^2+1)} -\frac{S(\tilde\lambda-2/\gamma)}{2\tilde\lambda},
\end{align}
where the second equality follows from $S(\tilde\lambda)=\lambda^{-1}$. In the continuous-time limit, we have $\beta_c(\lambda):=\lim_{\gamma\rightarrow 0} \beta_c(\gamma,\lambda)= 1/[2(\lambda^2+1)]$. The following theorem is our main result, whose proof is outlined in Section \ref{subsec:proof_outline} and completed in Section \ref{subsec:proof_main}.
\begin{theorem}\label{thm:main}
Fix $\lambda>1$. There exists $\gamma_0=\gamma_0(\lambda)>0$ such that, for every $0<\gamma\leq\gamma_0$ and $\beta_c(\gamma,\lambda)<\beta<\infty$, there is a constant $c_{\wk}=c_{\wk}(\lambda,\beta,\gamma)>0$ for which, with $\tau_{\wk}$ defined by \eqref{eq:weak_recover_def}, the following statements hold for every fixed $0<\varepsilon<1/20$, with probability $1-O(N^{-10})$ for all $N\geq N_0(\gamma,\lambda,\beta,\varepsilon)$.
\begin{itemize}
\item (Weak recovery) $\tau_{\wk}\leq C\log N$, for a constant $C>0$ independent of $N$.
\item (Long-time recovery) There exist constants $C,C_{\varepsilon},c>0$, independent of $N$, such that uniformly over $\tau_{\wk}\leq t\leq N^{10}$,
\begin{gather*}
\Big||\rho_{N,t}|-\rho_\star\Big|+|m_{N,t}-\tilde\lambda|\leq Ce^{-c\gamma(t-\tau_{\wk})} + C_\varepsilon N^{-1/2+\varepsilon} \log^8 N,
\end{gather*}
where $\rho_\star:=\sqrt{\tilde\lambda\Big(1-\frac{1}{\lambda^2}\Big)\Big(1-\frac{\beta_c(\gamma,\lambda)}{\beta}\Big)}$.
\end{itemize}
\end{theorem}

\begin{figure}[!t]
\centering
\includegraphics[width=\textwidth]{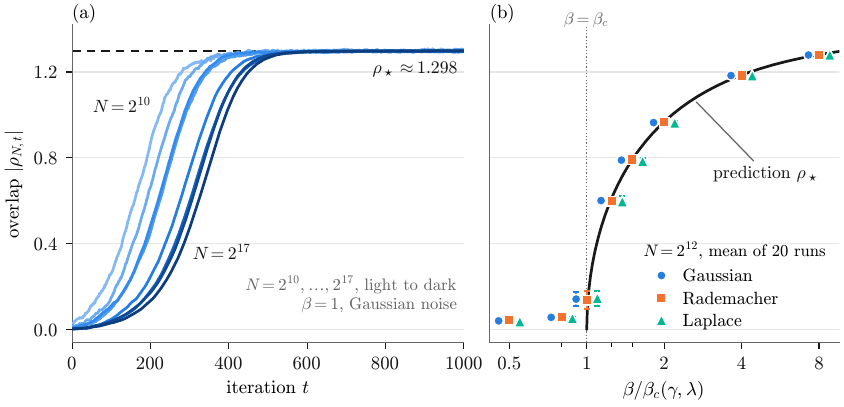}
\caption{Recovery from random initialization, with $\lambda=2$ and $\gamma=0.02$. (a) Overlap along the trajectory for Gaussian noise, $\beta=1$ and $N\in\{2^{10},2^{11},\ldots,2^{17}\}$ (light to dark). Each curve is the pointwise median of $|\rho_{N,t}|$ over $20$ independent runs of $1000$ iterations, and the dashed line is the predicted limit $\rho_\star\approx1.298$. (b) Terminal overlap against $\beta/\beta_c(\gamma,\lambda)\in\{0.5,0.8,1,1.25,1.5,2,4,8\}$ for $N=2^{12}$, $\btheta^\star=(1,\ldots,1)$ and Wigner noise with Gaussian, Rademacher and Laplace entries, centered and scaled to variance $1/N$ off the diagonal and $2/N$ on the diagonal. The solid curve is the prediction $\rho_\star$ for $\beta>\beta_c(\gamma,\lambda)$. Each point averages $|\rho_{N,t}|$ over the last $800$ iterations (to average over Brownian noise after convergence) and over $20$ independent runs of $4000$ iterations, with $95\%$ confidence intervals; points at the same $\beta$ are offset horizontally for visibility.}
\label{fig:recovery}
\end{figure}

In particular, the absolute correlation $|\rho_{N,t}|/\sqrt{m_{N,t}}$ approaches
\begin{align*}
\frac{\rho_\star}{\sqrt{\tilde\lambda}}=\sqrt{\Big(1-\frac{1}{\lambda^2}\Big)\Big(1-\frac{\beta_c(\gamma,\lambda)}{\beta}\Big)},
\end{align*}
which is positive precisely when $\beta>\beta_c(\gamma,\lambda)$. We expect this threshold to be sharp, in the sense that the dynamic \eqref{eq:langevin} fails to achieve weak recovery when $\beta\leq\beta_c(\gamma,\lambda)$. Two pieces of evidence support this. First, as $\gamma\to0$, both the threshold and the limiting correlation coincide with those of a sample from the Gibbs distribution of the diffusion \eqref{eq:langevin_dynamic_main}, whose correlation with the signal vanishes for $\beta\leq\beta_c(\lambda)$ (see Theorem \ref{thm:static}). Second, for fixed $\gamma>0$, the simulations in Figure \ref{fig:recovery}(b) show a terminal overlap close to zero below $\beta_c(\gamma,\lambda)$ and in agreement with $\rho_\star$ above it, for each of the noise distributions considered (including Laplace noise, which is not sub-Gaussian and hence falls outside the condition \eqref{eq:W_wigner}). Figure \ref{fig:recovery}(a) illustrates the two statements of Theorem \ref{thm:main}: the overlap grows from its initial value of order $N^{-1/2}$ and converges to the predicted limit $\rho_\star$, and the time needed to reach weak recovery increases slowly with $N$, consistent with the bound $\tau_{\wk}=O(\log N)$. Finally, we note that Theorem \ref{thm:main} covers only finite $\beta$. In the noiseless case $\beta=\infty$, \eqref{eq:langevin} reduces to gradient descent, whose analysis is simpler and much closer to that of power iteration. We treat this case separately in Proposition \ref{appdx:gd_recovery} of Appendix \ref{sec:gd_weak_recovery}, where the limits of the overlap and second moment coincide with those of Theorem \ref{thm:main} with $\beta=\infty$.

Compared with \cite{liang2022high}, Theorem \ref{thm:main} provides a non-asymptotic characterization of Langevin dynamics from random initialization, capturing recovery that is not visible in the fixed-time DMFT limit. It establishes weak recovery within $O(\log N)$ iterations and tracks the subsequent overlap and second moment evolution uniformly through $N^{10}$ iterations, with explicit error bounds that hold with high probability. In addition, we analyze the discrete-time iteration (\ref{eq:langevin}) with a fixed step size, obtaining explicit dependence of the critical inverse temperature and predicted overlap on $\gamma$. As $\gamma\rightarrow 0$, these formulas agree with the continuous-time expressions in \cite{liang2022high}. Finally, our conclusions hold for Wigner matrices with uniformly sub-Gaussian entries, without requiring the rotational invariance assumed in \cite{liang2022high}. The formulas for the critical inverse temperature, overlap, and second moment are universal across this class of noise distributions.

We emphasize that several choices in Theorem \ref{thm:main} are made only to simplify the presentation, and essentially the same arguments apply more generally. First, the standard Gaussian initialization (\ref{eq:random_init}) is a prototypical choice: other initializations with a microscopic initial overlap, such as the small random initialization $\btheta^0\sim\N(0,\alpha^2\I_N)$ of \cite{stoger2021small}, can be handled in the same way. Second, we expect the analysis to extend to sufficiently smooth, strongly convex confining functions satisfying $f'(0)<\tilde\lambda$ (otherwise the informative fixed point equation $f'(m_\star) = \tilde\lambda$ has no solution), with suitable modifications to the step-size restriction, critical inverse temperature $\beta_c$, and limiting overlap and second moment. Third, the exponent $10$ plays no special role: for any fixed $D>0$, the conclusions hold with probability $1-O(N^{-D})$ uniformly over $\tau_{\wk}\leq t\leq N^{D}$, with constants depending on $D$.

\subsection{Related work}
\paragraph{\noindent Spin glasses and spiked models.}
The information-theoretic limits of the spiked Wigner model have been extensively studied. For hypothesis testing, \cite{perry2018optimality} establish the optimality of PCA for consistent detection under several natural spike priors in Gaussian Wigner noise, and show that entrywise preprocessing can improve the detection threshold for non-Gaussian Wigner noise. \cite{el2020fundamental} further characterize the asymptotic distribution of the log-likelihood ratio and the limiting error of the optimal test. For estimation, early work established the information-theoretic limits of sparse PCA in certain parameter regimes \cite{deshpande2014information} and of community detection in the two-group stochastic block model \cite{deshpande2016asymptotic}. Rigorous bounds on the mutual information for general rank-one matrix estimation were obtained in \cite{krzakala2016mutual}, followed by proofs of the replica formula in \cite{barbier2016mutual,lelarge2019fundamental}, which characterize the limiting mutual information and the associated minimum mean square error. A related static question is how strongly a Gibbs sample at a given inverse temperature correlates with the spike. We address this question in Appendix~\ref{sec:asymptotics_static} using the asymptotics of spherical integrals \cite{guionnet2005fourier}.

The dynamical aspects of signal recovery have also been studied
in the spiked matrix model. \cite{pmlr-v134-bodin21a} use random matrix theory to derive explicit formulas for the evolution of the overlap along spherical gradient flow from an informative initialization, recovering the spectral phase transition of \cite{baik2005phase,knowles2013isotropic} in the long-time limit. As with the analysis of \cite{liang2022high} discussed above, this result takes $N\to\infty$ at fixed $t$, and thus does not cover random initialization. For spiked tensors of order greater than two, \cite{Ben_Arous_2020} establish recovery guarantees for gradient descent and Langevin dynamics from random initialization at signal strengths growing with the dimension. More recently, \cite{benarous2026langevin} study Langevin dynamics for multi-spiked matrix and tensor models under a hard orthonormality constraint. In the matrix case, they establish strong recovery of the leading spike under suitable separation conditions on the signal strengths, given $N^\delta$ independent observations for any fixed $\delta>0$, corresponding to a diverging effective signal-to-noise ratio. \cite{gheissari2026mixing} establish $O(\log N)$ mixing in total variation for spherical Langevin dynamics from a uniform initialization in a low-temperature regime with sufficiently large but dimension-independent signal strength. In contrast, our analysis concerns the single-observation setting with general Wigner noise, any fixed signal strength $\lambda>1$, and any inverse temperature above the threshold $\beta_c(\gamma,\lambda)$.

\paragraph{\noindent Dynamical mean field theory.}
DMFT was first introduced to study the relaxation dynamics of spin glasses \cite{sompolinsky1981dynamic,sompolinsky1982relaxational}. For spherical spin glasses, it takes the form of a closed system of equations for the two-time correlation and response functions, known as the \emph{Cugliandolo--Kurchan equations} \cite{cugliandolo1993analytical}. On the rigorous side, early results on the limiting empirical law of Langevin dynamics were obtained in \cite{benarous1997symmetric}. The Cugliandolo--Kurchan equations were then established on fixed time horizons in \cite{benarous2006cugliandolo}, and their long-time behavior at high temperature was studied in \cite{dembo2007limiting}. In the spherical SK model, the quadratic Hamiltonian allows a more explicit analysis of the dynamics through the spectral decomposition of the disorder matrix \cite{cugliandolo1995full,benarous2001aging}. Universality of dynamical observables with respect to the distribution of the disorder, including for the soft spherical SK model, was established in \cite{dembo2021diffusions}.

More recently, DMFT has been used to study a variety of statistical learning problems, including matrix--tensor estimation~\cite{sarao2020marvels}, Gaussian mixture classification~\cite{mignacco2020dynamical}, and the effect of reusing training data in two-layer networks \cite{dandi2024benefits}. Rigorous DMFT characterizations for general first-order methods have been obtained through a reduction to approximate message passing (AMP) \cite{bayati2011dynamics,javanmard2013state,celentano_high-dimensional_2021} and by direct Gaussian conditioning~\cite{gerbelot2024rigorous}. For Langevin algorithms in particular, \cite{fan2025propagation,fan2025replica} establish DMFT for adaptive Langevin diffusions motivated by empirical Bayes learning, and analyze the convergence of the limiting dynamics to replica-symmetric fixed points. Langevin DMFT has recently been extended to systems with orthogonally invariant interaction matrices, with a characterization of its long-time behavior under rapid-mixing assumptions~\cite{fan2026dynamical}.

The above DMFT characterizations typically take the high-dimensional limit over fixed time horizons. Recovery from random initialization in our model instead requires a non-asymptotic analysis over a growing number of iterations. Such analyses have been developed for general first-order methods~\cite{han2024entrywise} and for AMP in spiked matrix models~\cite{li2023nonasymptoticframeworkapproximatemessage}. The amplification of a microscopic initial overlap has been studied for online stochastic gradient descent \cite{arous2021online}, and for AMP in $\mathbb{Z}_2$ synchronization \cite{li2023approximate} and phase retrieval \cite{chen2026approximate}. Here we develop a non-asymptotic spectral approach to DMFT that follows the Langevin dynamic from random initialization over polynomially many iterations.

\paragraph{\noindent Random matrices and spectral methods.}
The BBP transition~\cite{baik2005phase} describes the emergence of outlier eigenvalues in spiked sample covariance matrices. Analogous phase transitions for additive perturbations of Wigner matrices were studied in \cite{feral2007largest,capitaine2009largest}. In the spiked Wigner model, the leading eigenvalue separates from the semicircle bulk for $\lambda>1$, and its eigenvector has limiting absolute correlation $\sqrt{1-\lambda^{-2}}$ with the signal \cite{benaychgeorges2011eigenvalues,knowles2013isotropic}. The same phenomenon appears in regression models: in generalized linear models, including phase retrieval, the leading eigenvector of a suitably weighted sample covariance matrix exhibits a phase transition in its correlation with the signal~\cite{lu2020phase,mondelli2019fundamental}, and is widely used to initialize iterative algorithms in nonlinear estimation problems \cite{chen2017solving}.

The role of spectral outliers in learning dynamics has also received considerable attention. Hessian outliers have been studied in generalized linear models~\cite{liao2021hessian}, along gradient flow for phase retrieval~\cite{sarao2020complex,bonnaire2025role}, and at initialization in overparametrized networks \cite{annesi2025overparametrization}. \cite{benarous2025alignment} establish alignment between SGD trajectories and the emerging outlier eigenspaces of Hessian and gradient matrices in high-dimensional mixture models. Further results characterize the spectrum of the Hessian evaluated on fresh data along SGD~\cite{benarous2025local} and on the training data along gradient descent \cite{montanari2026phase}. In our setting, the fixed spectral decomposition of $\W$ allows us to quantify the different growth rates of the iterates along the outlier eigenvector of $\Y$ and along its bulk eigenvectors, which play a central role in our non-asymptotic analysis of the Langevin dynamics.

\subsection*{Organization of the paper} 
The rest of the paper is organized as follows. Section~\ref{subsec:outline_discussion} introduces the spectral formulation of DMFT, outlines the three-phase proof strategy, and discusses future directions. Sections~\ref{sec:phase_I}--\ref{sec:phase_III} detail the analysis of the three phases. The remaining proofs and auxiliary results are collected in Appendix~\ref{sec:auxiliary_proof}. Appendix~\ref{app:spectral_dmft} establishes the connection between the spectral and stochastic process formulations of DMFT in both discrete and continuous time. Appendix~\ref{sec:gd_weak_recovery} treats gradient descent (the case $\beta=\infty$). Finally, Appendix~\ref{sec:asymptotics_static} establishes the asymptotic properties of a sample from the Gibbs distribution.

\subsection*{Notation}  
Bold lowercase and uppercase letters denote vectors and matrices, respectively. For vectors $\u,\v\in\R^N$, we write $\iprod{\u}{\v}$ for their Euclidean inner product, $\pnorm{\v}{}$ for the Euclidean norm, and $\diag(\v)$ for the diagonal matrix with entries $\v$. For a matrix $\M$, we denote its operator norm and trace by $\pnorm{\M}{\op}$ and $\Tr(\M)$, respectively. For a symmetric matrix $\M$, we write its eigenvalues in decreasing order as $\lambda_1(\M)\geq\cdots\geq\lambda_N(\M)$. For a real-valued function $f$ we define
$
f(\M):=\sum_{i=1}^N f(\lambda_i(\M))\v_i\v_i^\top,
$
where $(\v_i)_{i=1}^N$ is an orthonormal eigenbasis of $\M$. For symmetric matrices $\M_1,\M_2$, we write $\M_1\preceq\M_2$ if $\M_2-\M_1$ is positive semidefinite. We use $\sP(X)$ to denote the law of a random variable $X$,
and $W_p$ to denote the Wasserstein distance of order $p$. We write $\xrightarrow{\Prob}$ for convergence in probability.

Unless otherwise specified, $C,c>0$ denote constants independent of $N$ that may depend on the fixed model parameters $(\lambda,\beta,\gamma)$ and the sub-Gaussian norm bound $C_{\W}$ in \eqref{eq:W_wigner}, and may change from line to line. Additional parameter dependence is indicated by subscripts, as in $C_\eps$ and $C_{\eps,D}$. For two sequences $a_N,b_N$ with $b_N\geq0$, we write $a_N=O(b_N)$ if $|a_N|\leq Cb_N$ for all sufficiently large $N$, and $a_N=O_\eps(b_N)$ if the corresponding constant may additionally depend on $\eps$.

\section{Proof outline and discussion}
\label{subsec:outline_discussion}

\subsection{A spectral approach to DMFT}\label{subsec:dmft_prelim}

We describe the dynamics through mean and variance functions in the eigenbasis of $\W$. In this section, we consider a general initialization $\btheta^0$, independent of $\W$ and the Gaussian noise vectors $\{\b^t\}$, such that
\begin{align}\label{eq:init_general}
\frac{1}{N}\pnorm{\btheta^0}{}^2\overset{\Prob}{\to} m_0, \qquad \frac{1}{N}\iprod{\btheta^0}{\btheta^\star} \overset{\Prob}{\to}\rho_0.
\end{align}
The random initialization \eqref{eq:random_init} corresponds to $(m_0,\rho_0)=(1,0)$.

Replacing the empirical coefficients $(m_{N,t},\rho_{N,t})$ in \eqref{eq:langevin} by deterministic sequences $(m_t,\rho_t)$ gives the auxiliary linear dynamic
\begin{align}\label{eq:auxiliary_ideal}
\bar\btheta^{t+1} =\big(\I+\gamma(\W-m_t\I)\big)\bar\btheta^t + \gamma\lambda\rho_t\btheta^\star + \sqrt{\frac{\gamma}{\beta}}\b^t, \qquad \bar\btheta^0=\btheta^0,
\end{align}
where the coefficients $(m_t,\rho_t)$ will be determined consistently by spectral averages below. Let $\W=\O\D\O^\top$, where $\D=\diag(\sigma_1,\ldots,\sigma_N)$, and write $\bfeta^t=\O^\top\bar\btheta^t$, $\bfeta^\star=\O^\top\btheta^\star$, and $\z^t=\O^\top\b^t$. The rotated coordinates satisfy
\begin{align*}
\eta_i^{t+1} = \big(1+\gamma(\sigma_i-m_t)\big)\eta_i^t + \gamma\lambda\rho_t\eta_i^\star + \sqrt{\frac{\gamma}{\beta}}z_i^t.
\end{align*}
Define the propagator
\begin{align}\label{eq:P_t_def}
P_{t,s}(x):=\prod_{r=s+1}^{t-1} \big(1+\gamma(x-m_r)\big), \qquad -1\leq s<t,
\end{align}
where empty products equal one. Iterating the above recursion, we obtain the decomposition
\begin{align*}
\eta_i^t = \mu_t(\sigma_i)\eta_i^\star + \xi_i^t,
\end{align*}
where
\begin{align*}
\mu_t(x) = \rho_0P_{t,-1}(x) + \gamma\lambda\sum_{r=0}^{t-1}P_{t,r}(x)\rho_r, \qquad 
\xi_i^t = P_{t,-1}(\sigma_i)(\eta_i^0-\rho_0\eta_i^\star) +\sqrt{\frac{\gamma}{\beta}} \sum_{r=0}^{t-1}P_{t,r}(\sigma_i)z_i^r.
\end{align*}
Equivalently, $\mu_t(x)$ and $\xi_i^t$ satisfy the recursions
\begin{align*}
\mu_{t+1}(x) &= \big(1+\gamma(x-m_t)\big)\mu_t(x)+\gamma\lambda\rho_t,\\
\xi_i^{t+1} &= \big(1+\gamma(\sigma_i-m_t)\big)\xi_i^t
+\sqrt{\frac{\gamma}{\beta}}z_i^t.
\end{align*}
Since $z_i^t$ is centered with unit variance and independent of
$\xi_i^t$, the second moment of $\xi_i^t$ also satisfies a linear recursion. This motivates the following system for the mean function $\mu_t(x)$, the residual variance function $v_t(x)$, and their spectral averages $(\rho_t,m_t)$:
\begin{equation}\label{eq:spectral_dmft}
\begin{gathered}
\mu_{t+1}(x) =\big(1+\gamma(x-m_t)\big)\mu_t(x)+\gamma\lambda\rho_t,\qquad \mu_0(x)=\rho_0,\\
v_{t+1}(x) =\big(1+\gamma(x-m_t)\big)^2v_t(x)+\frac{\gamma}{\beta},\qquad v_0(x)=m_0-\rho_0^2,\\
\rho_t = \int\mu_t(x)\mu_{\smc}(\d x),\qquad m_t = \int\big(\mu_t(x)^2+v_t(x)\big)\mu_{\smc}(\d x),
\end{gathered}
\end{equation}
where we recall that $\mu_{\smc}$ denotes the semicircle law on $[-2,2]$, and $(m_0,\rho_0)$ are the limits in \eqref{eq:init_general}. Using the propagator \eqref{eq:P_t_def}, we further define the response and correlation functions by
\begin{align}
R(t,s) &:= \gamma\int P_{t,s}(x)\mu_{\smc}(\d x), \qquad 0\leq s<t,\label{eq:R_spectral}\\
C(t,s) &:= \int\Big(\mu_t(x)\mu_s(x) + P_{t,s-1}(x)v_s(x)\Big)\mu_{\smc}(\d x), \qquad 0\leq s\leq t.\label{eq:C_spectral}
\end{align}
We set $C(s,t)=C(t,s)$ and note that $C(t,t)=m_t$. Lemma \ref{lem:dmft_equiv} in Appendix \ref{sec:DMFT_deriv} identifies these quantities with the overlap, second moment, correlation, and response of the full stochastic process formulation of DMFT (see \cite{celentano_high-dimensional_2021,gerbelot2024rigorous}). For general Wigner $\W$, and under the additional condition on the initialization stated before \eqref{eq:fix_time_dmft}, the distributional characterization \eqref{eq:fix_time_dmft} of \cite{celentano_high-dimensional_2021,gerbelot2024rigorous} then implies that, for each fixed $t$,
\begin{align*}
\rho_{N,t} \overset{\Prob}{\to} \rho_t, \qquad m_{N,t} \overset{\Prob}{\to} m_t.
\end{align*}
In other words, the coefficients $(m_t,\rho_t)$ determined by \eqref{eq:spectral_dmft} are the limits of the empirical coefficients that they replace in \eqref{eq:auxiliary_ideal}, so the auxiliary dynamic \eqref{eq:auxiliary_ideal} approximates the original dynamic \eqref{eq:langevin} at each fixed time. We note that this fixed-time convergence serves only as motivation for our proof strategy and is not used in the proofs themselves.

The spectral formulation also explains the critical inverse temperature $\beta_c(\gamma,\lambda)$ in \eqref{eq:beta_crit}. By analyzing the fixed point of the system (\ref{eq:spectral_dmft}), Lemma \ref{prop:fixed_point} shows that the only informative fixed point (up to sign) of $(m_t,\rho_t)$ is
\begin{align}\label{eq:informal_fixed_point_intro}
m_\star=\tilde\lambda,\qquad \rho_\star^2 =\tilde\lambda(1-\lambda^{-2}) \Big(1-\frac{\beta_c(\gamma,\lambda)}{\beta}\Big).
\end{align}
Thus $\beta>\beta_c(\gamma,\lambda)$ is precisely the condition for this fixed point to have nonzero overlap. On the other hand, if $\mu_0\equiv0$, then $\mu_t\equiv0$ and $\rho_t=0$ for every $t$. In particular, the spectral system (\ref{eq:spectral_dmft}) started from the limiting random initialization (\ref{eq:random_init}) does not capture the growth of the empirical overlap from its initial $N^{-1/2}$ scale. Our analysis, which is outlined in the next two subsections, uses two auxiliary dynamics different from (\ref{eq:auxiliary_ideal}) (see \eqref{eq:aux_def} and \eqref{eq:bar_theta_def} below) to track, non-asymptotically, this growth and the subsequent convergence to the informative fixed point (\ref{eq:informal_fixed_point_intro}).

\subsection{Null and informative DMFT}\label{subsec:null_informative_dmft}

Our proof uses two versions of the spectral system \eqref{eq:spectral_dmft}. Before weak recovery, we use a null system, started from zero overlap, which provides a deterministic reference for the second moment. After weak recovery, we use an informative system initialized from the mean and variance functions generated by the preceding empirical trajectory. We define these two systems below.

\medskip
\noindent\textbf{Null DMFT.}
The null system is \eqref{eq:spectral_dmft} with $\mu_0^{\rand}\equiv0$ and $v_0^{\rand}\equiv1$, as prescribed by the limiting moments of the Gaussian initialization \eqref{eq:random_init}. The mean recursion gives $\mu_t^{\rand}\equiv0$ and $\rho_t^{\rand}=0$ for every $t$, so the system reduces to
\begin{equation}\label{eq:null_dmft_recursion}
\begin{gathered}
v_{t+1}^{\rand}(x) = \big(1+\gamma(x-m_t^{\rand})\big)^2v_t^{\rand}(x) + \frac{\gamma}{\beta},\qquad v_0^{\rand}(x)=1,\\
m_t^{\rand}=\int v_t^{\rand}(x)\mu_{\smc}(\d x).
\end{gathered}
\end{equation}
Its propagator is
\begin{align}\label{eq:P_rand_def}
P_{t,s}^{\rand}(x) := \prod_{r=s+1}^{t-1}\big(1+\gamma(x-m_r^{\rand})\big), \qquad -1\leq s<t,
\end{align}
with empty products equal to one. Iterating \eqref{eq:null_dmft_recursion} gives 
\begin{align}\label{eq:v_explicit}
v_t^{\rand}(x) = P_{t,-1}^{\rand}(x)^2 +\frac{\gamma}{\beta} \sum_{s=0}^{t-1}P_{t,s}^{\rand}(x)^2.
\end{align}
Analogous to (\ref{eq:R_spectral}), we write
\begin{align}\label{eq:R_rand_spectral}
R^{\rand}(t,s) := \gamma\int P^{\rand}_{t,s}(x)\mu_{\smc}(\d x), \qquad 0\leq s<t,
\end{align}
for the response function of the null system.

\medskip
\noindent\textbf{Informative DMFT.}
We construct an informative DMFT to describe the evolution after weak recovery. To initialize the informative DMFT at $\tau_{\wk}$, we evolve the mean and variance functions using the empirical coefficients for $t<\tau_{\wk}$.
Starting from
\begin{align}\label{eq:profile_initial}
\mu_0(x):=0,\qquad v_0(x):=1,
\end{align}
we use the recursions
\begin{align}\label{eq:mean_update}
\mu_{t+1}(x) :=\big(1+\gamma(x-m_t^{\info})\big)\mu_t(x) + \gamma\lambda\rho_t^{\info},
\end{align}
and
\begin{align}\label{eq:variance_update}
v_{t+1}(x) :=\big(1+\gamma(x-m_t^{\info})\big)^2v_t(x) + \frac{\gamma}{\beta},
\end{align}
where we use the empirical coefficients in (\ref{eq:empirical_coefficients}):
\begin{align}\label{eq:rho_m_empirical}
\rho_t^{\info} := \rho_{N,t},\qquad m_t^{\info} := m_{N,t}, \qquad t<\tau_{\wk}.
\end{align}
At and after the weak recovery time $\tau_{\wk}$, we evolve the mean/variance functions $(\mu_{t},v_t)$ by the same recursions \eqref{eq:mean_update}--\eqref{eq:variance_update}, while the coefficients $(\rho_t^{\info},m_t^{\info})$ are now given by the spectral averages
\begin{align}\label{eq:rho_m_informative}
\rho_t^{\info} &:= \int\mu_t(x)\mu_{\smc}(\d x),\qquad m_t^{\info} :=\int\big(\mu_t(x)^2+v_t(x)\big)\mu_{\smc}(\d x), \qquad t\geq\tau_{\wk}.
\end{align}
Thus, for $t\geq\tau_{\wk}$, the recursions \eqref{eq:mean_update}--\eqref{eq:variance_update}, together with \eqref{eq:rho_m_informative}, form a closed spectral system with random initial functions $(\mu_{\tau_{\wk}},v_{\tau_{\wk}})$ determined by the empirical overlap and second moment before weak recovery. Bound (\ref{eq:handoff_moment_comparison}), established in the proof of Lemma \ref{lem:handoff}, shows that $(\rho_{\tau_{\wk}}^{\info},m_{\tau_{\wk}}^{\info})$ is close to $(\rho_{N,\tau_{\wk}},m_{N,\tau_{\wk}})$ with high probability.

Define the associated propagator by
\begin{align}\label{eq:P_info_def}
P_{t,s}^{\info}(x) := \prod_{r=s+1}^{t-1}\big(1+\gamma(x-m_r^{\info})\big), \qquad -1\leq s<t,
\end{align}
again with empty products equal to one. Iterating (\ref{eq:mean_update})--(\ref{eq:variance_update}) gives
\begin{align}\label{eq:profile_explicit}
\mu_t(x) &= \gamma\lambda\sum_{s=0}^{t-1} P_{t,s}^{\info}(x)\rho_s^{\info},\qquad v_t(x) = P_{t,-1}^{\info}(x)^2 + \frac{\gamma}{\beta}\sum_{s=0}^{t-1}P_{t,s}^{\info}(x)^2.
\end{align}

\subsection{Proof outline}\label{subsec:proof_outline}

For the Gaussian initialization \eqref{eq:random_init}, the initial empirical overlap satisfies $\rho_{N,0}\sim\N(0,N^{-1})$. We follow its evolution through three phases:
\begin{itemize}
\item \emph{Phase I: initial amplification.} The overlap reaches magnitude $N^{-1/4}$ within $O(\log N)$ iterations. We denote this first crossing time by $\tau_I$; see \eqref{eq:tau_I}.
\item \emph{Phase II: exponential growth.} From time $\tau_I$, the overlap preserves its sign and grows geometrically until its magnitude reaches $c_{\wk}$, within a further $O(\log N)$ iterations.
\item \emph{Phase III: long-time convergence.} After $\tau_{\wk}$, the empirical overlap and second moment track the informative spectral system (\ref{eq:rho_m_informative}) uniformly up to time $N^{10}$, while that system converges exponentially to an informative fixed point.
\end{itemize}
This organization follows the three-phase strategy for randomly initialized AMP in \cite{li2023approximate,chen2026approximate}. The analysis in all three phases relies on three ingredients:
\begin{enumerate}
\item[(i)] controlling the approximation error between the original dynamic and an auxiliary dynamic;
\item[(ii)] establishing concentration of the relevant empirical quantities of the auxiliary dynamic around their DMFT counterparts; 
\item[(iii)] analyzing the spectral DMFT itself, i.e., the null DMFT (\ref{eq:null_dmft_recursion}) for Phases I and II, and the informative DMFT (\ref{eq:mean_update})--(\ref{eq:rho_m_empirical}) for Phase III.
\end{enumerate}
For Phases I and II, an additional difficulty is that the errors in (i) and (ii) are of the same order as the signal (up to logarithmic factors), hence an explicit signal recursion is necessary to analyze its growth (see the general signal recursion \eqref{eq:phase_12_memory_replaced} and its simplification (\ref{eq:signal_analysis_phase1}), (\ref{eq:phase2_geometric}) in Phases I and II below). 

The first two phases rely on a common comparison with an auxiliary dynamic. Expanding $\Y$ in \eqref{eq:langevin} gives
\begin{align}\label{eq:dynamic_split}
\btheta^{t+1} = \big(\I+\gamma(\W-m_{N,t}\I)\big)\btheta^t + \gamma\lambda\rho_{N,t}\btheta^\star + \sqrt{\frac{\gamma}{\beta}}\b^t.
\end{align}
Starting from $\btheta^{0,\rand}:=\btheta^0$, define
\begin{align}\label{eq:aux_def}
\btheta^{t+1,\rand} = \big(\I+\gamma(\W-m_t^{\rand}\I)\big)\btheta^{t,\rand} + \gamma\lambda\rho_{N,t}\btheta^\star + \sqrt{\frac{\gamma}{\beta}}\b^t.
\end{align}
Compared to \eqref{eq:dynamic_split}, this auxiliary dynamic replaces the empirical second moment by its null DMFT counterpart and retains the empirical overlap. Keeping the latter allows us to capture the finite-dimensional signal fluctuations that drive weak recovery (see below for more details).

The key property of the null DMFT (\ref{eq:null_dmft_recursion}), which corresponds to ingredient (iii) above, is the uniform bound on its second moment. More precisely, Lemma~\ref{lem:threshold} shows that when $\lambda > 1$ and $\beta > \beta_c(\gamma,\lambda)$, there exists some $m_\star^{\rand}\in(2,\tilde\lambda)$ such that
\begin{align*}
m_t^{\rand}\leq m_\star^{\rand},\qquad t\geq0.
\end{align*}
Consequently, the null propagator (\ref{eq:P_rand_def}) satisfies
\begin{align*}
P_{t,s-1}^{\rand}(\tilde\lambda) \geq \big(1+\gamma(\tilde\lambda-m_\star^{\rand})\big)^{t-s}, \qquad 0\leq s\leq t,
\end{align*}
so the propagator grows exponentially at the outlier eigenvalue $\tilde\lambda$ of $\Y$. In contrast, Lemma~\ref{lem:products} shows that $P_{t,s-1}^{\rand}$ grows at most polynomially on the bulk of the spectrum of $\Y$ for $t\leq\log^2N$. The importance of this separation is that the growth of the approximation error is governed by $P_{t,s-1}^{\rand}$ on the bulk spectrum of $\Y$, whereas the amplification of the overlap is governed by $P_{t,s-1}^{\rand}$ at $\tilde\lambda$. Together with the concentration ingredient (ii), provided by Lemma \ref{lem:m_null_concentration}, this allows us to control the approximation error while amplifying the signal (see (\ref{eq:approximation_phase1}) and (\ref{eq:approximation_phase2}) below). We next explain how the approximation bounds and the resulting signal recursion yield weak recovery.

\medskip
\noindent\textbf{Phase I: initial amplification.}
For the approximation ingredient (i),   Lemma \ref{lem:confinement} shows that, with high probability,
\begin{align}\label{eq:approximation_phase1}
\frac{\pnorm{\btheta^t-\btheta^{t,\rand}}{}}{\sqrt N} +|m_{N,t}-m_t^{\rand}| \leq CN^{-1/2}\log^{12}N, \qquad 0\leq t\leq\tau_I\wedge\log^2N.
\end{align}
Combining this bound with $|\rho_{N,t}|<N^{-1/4}$ before $\tau_I$ and the sharper estimates in \eqref{eq:phase_I_directional_from_general}, we reduce the general signal recursion \eqref{eq:phase_12_memory_replaced} to
\begin{align}\label{eq:signal_analysis_phase1}
\rho_{N,t+1} =\big(1+\gamma(\tilde\lambda-m_t^{\rand})\big)\rho_{N,t} +\varphi_t + O_\eps\big(N^{-3/4+\eps}\log^{20}N\big), \qquad t<\tau_I\wedge\log^2N,
\end{align}
for fixed $0<\eps<1/20$. Here $\varphi_t$ (see \eqref{eq:phase_I_gaussian_forcing} for its definition) is a Gaussian term conditional on $\W$ which includes the fresh noise $\sqrt{\gamma/(\beta N)}Z_t$ with $Z_t=N^{-1/2}\iprod{\btheta^\star}{\b^t}$. Since the fresh noise is on the same $N^{-1/2}$ scale as the initial overlap, $\varphi_t$ cannot be neglected in Phase I. Instead, we exploit the Gaussian structure of $\varphi_t$ and anti-concentration to show that the overlap cannot remain below $N^{-1/4}$ in magnitude for too long. This gives $\tau_I=O(\log N)$ with high probability; see Section~\ref{subsec:phase_I_proof} for details.

\medskip
\noindent\textbf{Phase II: exponential growth.}
Once the overlap reaches magnitude $N^{-1/4}$, the Gaussian fluctuations of $\varphi_t$ become negligible relative to the signal. Starting again from the general signal recursion \eqref{eq:phase_12_memory_replaced} and using the bounds on $P_{t,s-1}^{\rand}$ stated above, Lemma \ref{lem:control} establishes that, with high probability, for $\tau_I\leq t<\tau_{\wk}\wedge\log^2N$,
\begin{align}\label{eq:approximation_phase2}
\frac{\pnorm{\btheta^t-\btheta^{t,\rand}}{}}{\sqrt N} + |m_{N,t}-m_t^{\rand}| \leq Cc_{\wk}|\rho_{N,t}|,
\end{align}
and that the signal recursion reduces to
\begin{align}\label{eq:phase2_geometric}
\frac{\rho_{N,t+1}}{\rho_{N,t}} \geq 1+\frac{\gamma}{2}(\tilde\lambda-m_\star^{\rand})>1.
\end{align}
The first bound ensures that the approximation error remains small relative to the overlap, while the second ensures that the overlap preserves its sign and grows geometrically. Consequently, the overlap reaches magnitude $c_{\wk}$ (i.e., weak recovery) within a further $O(\log N)$ iterations; see Section \ref{subsec:phase_II_proof} for details.

\medskip
\noindent\textbf{Phase III: long-time convergence.}
Analogous to \eqref{eq:aux_def}, we introduce an auxiliary dynamic $\btheta^{t,\info}$ that agrees with $\btheta^t$ for $t\leq\tau_{\wk}$ and satisfies
\begin{align*}
\btheta^{t+1,\info} = \big(\I+\gamma(\W-m_t^{\info}\I)\big)\btheta^{t,\info} +\gamma\lambda\rho_t^{\info}\btheta^\star + \sqrt{\frac{\gamma}{\beta}}\b^t, \qquad t\geq\tau_{\wk}.
\end{align*}
Unlike \eqref{eq:aux_def}, this auxiliary dynamic replaces both the empirical overlap and second moment by their informative DMFT counterparts.

For ingredient (iii), the key property of the informative
DMFT is its exponential convergence to the informative
fixed point. More precisely, let $\sigma:=\sgn(\rho_{N,\tau_{\wk}})$. Lemma~\ref{lem:handoff} combined with Proposition~\ref{lem:coercive} shows that the informative DMFT functions $(\mu_t, v_t)$ converge exponentially fast to the fixed point $(\sigma\mu_\star,v_\star)$ of the system (\ref{eq:mean_update})--(\ref{eq:rho_m_informative}), with $(\mu_\star,v_\star)$ given in (\ref{eq:fixed_profiles}), and in particular,
\begin{align}\label{eq:info_dmft_convergence}
|\rho_t^{\info}-\sigma\rho_\star| + |m_t^{\info}-\tilde\lambda| \leq Ce^{-c\gamma(t-\tau_{\wk})}, \qquad t\geq\tau_{\wk}.
\end{align}
Consequently, unlike the null propagator $P^{\rand}_{t,s}$, the informative propagator $P^{\info}_{t,s}$ in (\ref{eq:P_info_def}) is uniformly bounded at $\tilde\lambda$ and decays exponentially on the bulk spectrum of $\Y$ after weak recovery (see \eqref{eq:stable_products} for details).

For the approximation and concentration ingredients (i) and (ii), Lemmas~\ref{lem:phaseIII_vector_tracking} and \ref{lem:bar_concentration} establish that, with high probability, uniformly for $\tau_{\wk}\leq t\leq N^{10}$,
\begin{align}
\frac{\pnorm{\btheta^t-\btheta^{t,\info}}{}}{\sqrt N} &\leq C_\eps N^{-1/2+\eps}\log^8N,\label{eq:approximation_phase3}\\
|\rho_{N,t}^{\info}-\rho_t^{\info}| + |m_{N,t}^{\info}-m_t^{\info}| &\leq C_\eps N^{-1/2+\eps}\log^8N, \label{eq:concentration_phase3}
\end{align}
where $(\rho_{N,t}^{\info},m_{N,t}^{\info})$ are the empirical overlap and second moment of $\btheta^{t,\info}$ defined in \eqref{eq:bar_scalars}. The key to obtaining both bounds uniformly over a polynomial time horizon is to prevent errors from accumulating multiplicatively over time. For (\ref{eq:concentration_phase3}), this is ensured by the exponential decay of the informative propagator on the spectrum of $\W$ as mentioned above. For (\ref{eq:approximation_phase3}), we establish a contraction estimate for the recursion governing $\btheta^t-\btheta^{t,\info}$; see \eqref{eq:phaseIII_comparison_step} and the subsequent argument.

Combining (\ref{eq:approximation_phase3}) and (\ref{eq:concentration_phase3}) gives
\begin{align*}
|\rho_{N,t}-\rho_t^{\info}| + |m_{N,t}-m_t^{\info}| \leq C_\eps N^{-1/2+\eps}\log^8 N.
\end{align*}
Together with (\ref{eq:info_dmft_convergence}), this shows that, uniformly over the polynomial time horizon, the empirical overlap and second moment approach their informative fixed-point values $(\sigma\rho_\star,\tilde\lambda)$ exponentially fast after weak recovery, up to an error of order $N^{-1/2+\eps}\log^8N$; see Section~\ref{subsec:phase_III_proof} for details.

\subsection{Future directions}

We discuss three possible extensions of this work.

\begin{itemize}
\item \emph{Long-time distributional characterization.}
Our results track the overlap and second moment over a polynomial time horizon. A natural extension, motivated by the fixed-time stochastic process formulation of DMFT \eqref{eq:fix_time_dmft}, is to approximate the empirical distribution of the coordinates of each iterate jointly with the signal. More precisely, consider Gaussian comparison vectors
\begin{align}\label{eq:hat_theta}
\widehat\btheta^t :=\rho_t^{\info}\btheta^\star +\sqrt{m_t^{\info}-(\rho_t^{\info})^2}\,\g^t, \qquad t\geq\tau_{\wk},
\end{align}
where each $\g^t\sim\N(0,\I_N)$ is coupled with the dynamic $\{\btheta^t\}_{t\geq 0}$ but independent of the empirical quantities $(\tau_{\wk},(\rho_{N,s},m_{N,s})_{s<\tau_{\wk}})$ before weak recovery.  The desired comparison is
\begin{align}\label{eq:long_time_empirical_law}
\sup_{\tau_{\wk}\leq t\leq N^{10}} W_2\Big(\frac{1}{N}\sum_{j=1}^N\delta_{(\theta_j^t,\theta_j^\star)},\frac{1}{N}\sum_{j=1}^N\delta_{(\widehat\theta_j^t,\theta_j^\star)}\Big) \overset{\Prob}{\to}0.
\end{align}
For GOE $\W$, this claim indeed holds by the rotational invariance of $\W$ and the long-time bounds on $|\rho_{N,t} - \rho_t^{\info}|$ and $|m_{N,t} - m_t^{\info}|$ of (\ref{eq:phase_3_tracking}). In fact, one can prove a stronger result by constructing a coupling of (\ref{eq:hat_theta}) and $\btheta^t$ such that $\sup_{\tau_{\wk}\leq t\leq N^{10}}\pnorm{\btheta^t - \widehat\btheta^t}{}/\sqrt N \leq C_\eps N^{-1/2+\eps}\log^8 N$ with probability $1-O(N^{-10})$, from which (\ref{eq:long_time_empirical_law}) follows by taking the coordinate coupling. For general Wigner noise, rotational invariance is unavailable, and a delocalization condition $\pnorm{\btheta^\star}{\infty}=o(\sqrt N)$ on the signal is in general expected to be necessary for the Gaussian comparison \eqref{eq:long_time_empirical_law}. It would be interesting to establish \eqref{eq:long_time_empirical_law} under this delocalization condition alone.

\item \emph{Mixing from random initialization.}
For spherical Langevin dynamics, the recent work \cite{gheissari2026mixing} establishes $O(\log N)$ mixing from a uniform initialization for every $\lambda>1$ at sufficiently low temperatures. A natural question is whether, for the diffusion \eqref{eq:langevin_dynamic_main} with $f(q)=q^2/2$ and Gaussian initialization, for every fixed $\lambda>1$, $\beta>\beta_c(\lambda)$ and $\eps>0$, there exists a constant $C>0$ such that
\begin{align*}
d_{\mathrm{TV}}\Big(\mathcal L(\btheta^{C\log N}\mid\Y), \Pi_{N,\beta}^{\Y}\Big)\leq\eps
\end{align*}
with probability tending to one over $\Y$, where $\Pi_{N,\beta}^{\Y}$ is the invariant Gibbs distribution \eqref{eq:soft-gibbs}. The recovery and stability estimates developed in the current paper yield that, within $O(\log N)$ time, the diffusion enters one of two regions with non-trivial positive or negative overlap with the leading eigenvector of $\Y$ and remains there for a polynomial time horizon. The remaining challenge, as in \cite{gheissari2026mixing}, is to establish rapid mixing within each of these regions.

\item \emph{Beyond the rank-one matrix model.}
It would be interesting to extend the analysis to higher-rank spiked matrices, spiked tensors \cite{sarao2020marvels}, and single- and multi-index models \cite{celentano_high-dimensional_2021, gerbelot2024rigorous,montanari2026phase}. For higher-rank matrix models, one would need to track several interacting overlaps and spectral functions. For tensor and nonlinear regression models, the spectral representation through a fixed noise matrix used here is generally unavailable. Adapting the Gaussian-conditioning methods of \cite{li2023nonasymptoticframeworkapproximatemessage,li2024non,chen2026approximate} may provide a way to quantify the  dependence between the iterates and the data over growing time horizons.
\end{itemize}

\section{Analysis of Phase I}\label{sec:phase_I}
Throughout Sections \ref{sec:phase_I}--\ref{sec:phase_III}, we fix $\lambda>1$, $0<\gamma\leq\gamma_0(\lambda)$, and $\beta>\beta_c(\gamma,\lambda)$, where $\gamma_0(\lambda)>0$ is sufficiently small depending only on $\lambda$. Since $S(\tilde\lambda-2/\gamma)<0$ in \eqref{eq:beta_crit}, we have $\beta>\beta_c(\gamma,\lambda)>1/[2(\lambda^2+1)]$, so $\beta^{-1}$ is bounded in terms of $\lambda$ alone. This lower bound on $\beta$ is used below to choose constants, and hence conditions on $\gamma$, depending only on $\lambda$. Results that involve additional parameters (Lemma \ref{lem:aux_reduction} and Proposition \ref{lem:coercive}) state their own conditions on $\gamma$ in terms of those parameters. In every application below, these parameters take values that depend only on $\lambda$, so the resulting conditions are again covered by $\gamma\leq\gamma_0(\lambda)$.

Define the Phase I crossing time as
\begin{align}\label{eq:tau_I}
\tau_I:=\inf\{t>0:\ |\rho_{N,t}|\geq N^{-1/4}\}.
\end{align}

\begin{proposition}\label{prop:phase_I_main}
Suppose that $\lambda > 1, \beta > \beta_c(\gamma,\lambda)$ and that $\gamma >0$ is sufficiently small. With probability $1-O(N^{-10})$, $\tau_I\leq C_I\log N$ for a constant
$C_I=C_I(\lambda,\beta,\gamma)$. 
\end{proposition}

The rest of the section is devoted to proving Proposition \ref{prop:phase_I_main}. We start by analyzing the deterministic null DMFT system in Section \ref{subsec:null_dmft}, followed by an introduction of an auxiliary dynamic and approximation bounds in Section \ref{subsec:aux_dynamic}. We then derive a general signal recursion in Section \ref{subsec:signal_recursion}, which will be useful for both Phases I and II. Specializing this general signal recursion to Phase I and applying a Gaussian anti-concentration argument, we prove the main Phase I result in Section \ref{subsec:phase_I_proof}. 

\subsection{Preliminary bounds for null DMFT}\label{subsec:null_dmft}

Recall the null DMFT system \eqref{eq:null_dmft_recursion} and $P_{t,s}^{\rand}$ of (\ref{eq:P_rand_def}). We first establish some preliminary bounds needed in Phases I and II.

\begin{lemma}\label{lem:null_spectral}
The following hold.
\begin{enumerate}[(i)]
\item For every $-1\leq s<t$,
\begin{align}\label{eq:ibp1}
\frac{P^{\rand}_{t,s}(x)-P^{\rand}_{t,s}(y)}{x-y} = \gamma\sum_{\ell=s+1}^{t-1}P^{\rand}_{t,\ell}(x)P^{\rand}_{\ell,s}(y).
\end{align}
\item For every $0\leq s<t$,
\begin{align}\label{eq:xP_identity}
\gamma\int xP^{\rand}_{t,s}(x)\mu_{\smc}(\d x) = \sum_{\ell=s+1}^{t-1}R^{\rand}(t,\ell)R^{\rand}(\ell,s).
\end{align}
\end{enumerate}
\end{lemma}
\begin{proof}
See Appendix \ref{subsec:null_spec_proof}.
\end{proof}

The next lemma shows that the null second moment $m_t^{\rand}$ stays below $\tilde\lambda=\lambda+\lambda^{-1}$ with a strict gap, where the condition $\beta>\beta_c(\gamma,\lambda)$ plays a crucial role.

\begin{lemma}\label{lem:threshold}
There exists $m_\star^{\rand}=m_\star^{\rand}(\lambda,\beta,\gamma)\in(2,\tilde\lambda)$ such that
\begin{align}\label{eq:m_star_null}
\sup_{t\geq0}m_t^{\rand}\leq m_\star^{\rand}.
\end{align}
Consequently, for all integers $0\leq s\leq t$,
\begin{align}\label{eq:P_spike}
\big(1+\gamma(\tilde\lambda-m_\star^{\rand})\big)^{t-s} \leq P^{\rand}_{t,s-1}(\tilde\lambda) \leq(1+\gamma\tilde\lambda)^{t-s}.
\end{align}
\end{lemma}
\begin{proof}
Recall from (\ref{eq:null_dmft_recursion}) that
\begin{align}\label{eq:v_recursion}
v_{t+1}^{\rand}(x) = \big(1+\gamma(x-m_t^{\rand})\big)^2 v_t^{\rand}(x) + \frac{\gamma}{\beta}, \quad v_0^{\rand}(x) = 1,
\end{align}
and $m_t^{\rand} = \int v_t^{\rand}(x)\mu_{\smc}(\d x)$. For any $m\in(2,\tilde\lambda]$, consider the fixed point of
\begin{align}\label{eq:v_fixed_point}
v(x;m) = \big(1 + \gamma (x - m)\big)^2 v(x;m) + \frac{\gamma}{\beta}.
\end{align}
Since $1 + \gamma(x-m) \in (0,1)$ for $x\in [-2,2]$ and sufficiently small $\gamma$, it admits a unique solution given by
\begin{align*}
v(x;m) = \frac{1}{\beta(m - x)\big(2 - \gamma(m - x)\big)} > 0.
\end{align*}
Using 
\begin{align*}
\frac{1}{(m - x)\big(2 - \gamma(m - x)\big)} = \frac{1}{2}\Big(\frac{1}{m-x} - \frac{1}{m - 2/\gamma - x}\Big),
\end{align*}
we have, with $S(\cdot)$ the Stieltjes transform of the semicircle law defined before \eqref{eq:beta_crit},
\begin{align*}
\int v(x;m) \mu_{\smc}(\d x) = \frac{S(m) - S(m-2/\gamma)}{2\beta}.
\end{align*}
In particular, this yields that
\begin{align}\label{eq:v_integral}
\int v(x;\tilde\lambda) \mu_{\smc}(\d x) = \frac{S(\tilde\lambda) - S(\tilde\lambda-2/\gamma)}{2\beta} = \tilde\lambda\frac{\beta_c(\gamma,\lambda)}{\beta} < \tilde\lambda,
\end{align}
where the last step applies the condition $\beta>\beta_c(\gamma,\lambda)$. Define the map
\begin{align*}
\Phi(m):=\int v(x;m)\mu_{\smc}(\d x)-m=\frac{S(m)-S(m-2/\gamma)}{2\beta}-m,\qquad m\in(2,\tilde\lambda].
\end{align*}
Then \eqref{eq:v_integral} reads $\Phi(\tilde\lambda)<0$. The map $\Phi$ is continuous on $(2,\tilde\lambda]$, because $S$ is continuous on $\R\setminus[-2,2]$ and $m-2/\gamma<-2$ for sufficiently small $\gamma$. Hence $\Phi$ remains negative on a left neighborhood of $\tilde\lambda$, and we may fix some $m_\star^{\rand}\in(2,\tilde\lambda)$ with $\Phi(m_\star^{\rand})<0$, or in other words,
\begin{align*}
v_\star^{\rand}(x) :=  v(x;m_\star^{\rand}), \quad M_\star := \int v_\star^{\rand}(x) \mu_{\smc}(\d x)  < m_\star^{\rand}.
\end{align*}
We will show that $\sup_{t\geq 0} m_t^{\rand} \leq m_\star^{\rand}$. Since $m_\star^{\rand}<\tilde\lambda$, for $\gamma$ small enough that $\gamma(\tilde\lambda+2)\leq 1/4$ we have
\begin{align}\label{eq:gamma_small_consequence}
\frac{3}{4} \leq 1 + \gamma(x - m_\star^{\rand}) < 1, \quad x\in [-2,2], \qquad 2\gamma m_\star^{\rand} + \gamma^2 (m_\star^{\rand})^2 \leq \frac{9}{16}.
\end{align}
The proof proceeds by induction  on the following two hypotheses:
\begin{itemize}
\item $0\leq m_t^{\rand} \leq m_\star^{\rand}$;
\item $x \mapsto 1 \wedge \frac{v_t^{\rand}(x)}{v_\star^{\rand}(x)}$ is non-increasing on $[-2,2]$.
\end{itemize}

\noindent\textbf{Base case.}
For the first hypothesis, we have $m_0^{\rand} = 1 < 2 < m_\star^{\rand}$. The base case of the second hypothesis follows from the fact that
\begin{align*}
\frac{\d}{\d x} \frac{v_0^{\rand}(x)}{v_\star^{\rand}(x)} = \frac{\d}{\d x}\beta(m_\star^{\rand}-x)\big(2-\gamma(m_\star^{\rand}-x)\big) = -2\beta\big(1+\gamma(x-m_\star^{\rand})\big)<0
\end{align*}
for sufficiently small $\gamma$.

\noindent\textbf{Inductive step.} Suppose both hypotheses hold at time $t$. To prove the first hypothesis at time $t+1$, apply (\ref{eq:v_recursion}) to obtain
\begin{align*}
m_{t+1}^{\rand} &= \int \big(1+\gamma(x-m_t^{\rand})\big)^2 v_t^{\rand}(x)\mu_{\smc}(\d x) + \frac{\gamma}{\beta}\\
&= \underbrace{\int \big(1+\gamma(x-m_\star^{\rand})\big)^2v_\star^{\rand}(x) \mu_{\smc}(\d x) + \frac{\gamma}{\beta}}_{(I)}\\
&\quad + \underbrace{\int\left[\big(1+\gamma(x-m_t^{\rand})\big)^2-\big(1+\gamma(x-m_\star^{\rand})\big)^2\right]v_t^{\rand}(x)\mu_{\smc}(\d x)}_{(\II)}\\
&\quad + \underbrace{\int \big(1+\gamma(x-m_\star^{\rand})\big)^2\left(v_t^{\rand}(x)-v_\star^{\rand}(x)\right)\mu_{\smc}(\d x)}_{(\III)}.
\end{align*}
We bound these three terms separately. To bound the first term, as $v_\star^{\rand}$ is a solution to \eqref{eq:v_fixed_point} at $m_\star^{\rand}$, we have
\begin{align*}
(I) = \int v_\star^{\rand}(x) \mu_{\smc}(\d x) = M_\star.
\end{align*}
We bound the second term by
\begin{align*}
(\II) &= 2\gamma(m_\star^{\rand} - m_t^{\rand})\int \underbrace{\big(1 + \gamma(x-m_\star^{\rand})\big)}_{\leq 1} v_t^{\rand}(x)\mu_{\smc}(\d x) + \gamma^2(m_\star^{\rand} - m_t^{\rand})^2\underbrace{\int  v_t^{\rand}(x) \mu_{\smc}(\d x)}_{m_t^{\rand}}\\
&\leq 2\gamma(m_\star^{\rand} - m_t^{\rand})m_t^{\rand} + \gamma^2(m_\star^{\rand} - m_t^{\rand})^2m_t^{\rand}\\
&\leq (2\gamma m_\star^{\rand} + \gamma^2 (m_\star^{\rand})^2)(m_\star^{\rand} - m_t^{\rand}),
\end{align*}
where in the last step we apply $0\leq m_t^{\rand}\leq m_\star^{\rand}$ via the inductive hypothesis. For $(\III)$, the second inductive hypothesis implies that there exists $c_t\in[-2,2]$ such that
\begin{align*}
v_t^{\rand}(x)-v_\star^{\rand}(x)
\begin{cases}
\geq 0, & x<c_t,\\
\leq 0, & x>c_t.
\end{cases}
\end{align*}
Here $c_t = \pm 2$ includes the case where the difference has a single sign on $[-2,2]$. Since the map $x \mapsto \big(1 + \gamma(x - m_\star^{\rand})\big)^2$ is increasing, we have
\begin{align*}
\Big[\big(1 + \gamma(x - m_\star^{\rand})\big)^2 - \big(1 + \gamma(c_t - m_\star^{\rand})\big)^2\Big] \big(v_t^{\rand}(x) - v_\star^{\rand}(x)\big) \leq 0.
\end{align*}
Integrating this over $\mu_{\smc}(\cdot)$ yields that
\begin{align*}
(\III) \leq \big(1+\gamma(c_t-m_\star^{\rand})\big)^2 \int \big(v_t^{\rand}(x) - v_\star^{\rand}(x)\big) \mu_{\smc}(\d x) = \big(1+\gamma(c_t-m_\star^{\rand})\big)^2 (m_t^{\rand} - M_\star).
\end{align*}
Combining the three bounds yields
\begin{align*}
m_{t+1}^{\rand} &\leq m_\star^{\rand} - \left(1- \big(1+\gamma(c_t - m_\star^{\rand})\big)^2\right)(m_\star^{\rand} - M_\star)\\
&\quad - \left(\big(1 + \gamma(c_t - m_\star^{\rand})\big)^2 - 2\gamma m_\star^{\rand} - \gamma^2 (m_\star^{\rand})^2\right)(m_\star^{\rand} - m_t^{\rand}).
\end{align*}
By (\ref{eq:gamma_small_consequence}), both subtracted terms are non-negative, showing that $m_{t+1}^{\rand} \leq m_\star^{\rand}$, while $m_{t+1}^{\rand} \geq 0$ by the recursion (\ref{eq:v_recursion}).

It remains to verify the second hypothesis at time $t+1$. Define
\begin{align*}
h_t(x) := \left(1 + \frac{\gamma(m_\star^{\rand} - m_t^{\rand})}{1 + \gamma(x - m_\star^{\rand})}\right)^2.
\end{align*}
By the first hypothesis at time $t$, $h_t$ is non-increasing and at least $1$. On the other hand, taking the difference between $v_{t+1}^{\rand}(x)$ in (\ref{eq:v_recursion}) and $v_\star^{\rand}(x)$ of (\ref{eq:v_fixed_point}) and dividing by $v_\star^{\rand}(x)$ yields
\begin{align*}
\frac{v_{t+1}^{\rand}(x)}{v_\star^{\rand}(x)} -1 = \big(1+\gamma(x-m_\star^{\rand})\big)^2\left[h_t(x)\frac{v_t^{\rand}(x)}{v_\star^{\rand}(x)}-1\right].
\end{align*}
Since $h_t \geq 1$, taking the negative parts of both sides yields
\begin{align*}
1 \wedge \frac{v_{t+1}^{\rand}(x)}{v_\star^{\rand}(x)} = 1 - \big(1 + \gamma(x - m_\star^{\rand})\big)^2\left[1 - h_t(x)\left(1 \wedge \frac{v_t^{\rand}(x)}{v_\star^{\rand}(x)}\right)\right]_+.
\end{align*}
By the induction hypothesis at time $t$, $x \mapsto \big[1 - h_t(x)\big(1 \wedge \frac{v_t^{\rand}(x)}{v_\star^{\rand}(x)}\big)\big]_+$ is non-negative and non-decreasing, and so is $x \mapsto \big(1 + \gamma(x - m_\star^{\rand})\big)^2$, hence $1 \wedge \frac{v_{t+1}^{\rand}(x)}{v_\star^{\rand}(x)}$ is non-increasing, concluding the induction.
\end{proof}

Lemma \ref{lem:threshold} shows that the propagator at $\tilde\lambda$ grows exponentially. In contrast, the next lemma shows that on the interval $[-r_N,r_N]$ with $r_N:=2+N^{-1/2}$, which contains the spectrum of $\W$ with high probability, the propagator grows only polynomially in $t-s$. 

\begin{lemma}\label{lem:products}
Let $r_N := 2+N^{-1/2}$. There exists a constant $C=C(\lambda,\beta,\gamma)>0$ such that the following hold for all sufficiently large $N$.
\begin{enumerate}[(i)]
\item For every $-1\leq s<t\leq\log^2N$, the polynomial $P^{\rand}_{t,s}$ is positive and non-decreasing on $[-r_N,r_N]$, and
\begin{align}\label{eq:P_sharp}
\max_{|x|\leq r_N}P^{\rand}_{t,s}(x) = P^{\rand}_{t,s}(r_N) \leq C\Big(1+\gamma(t-s-1)\Big)^{3/4}.
\end{align}
\item For every $0\leq s<t\leq\log^2N$,
\begin{align}\label{eq:R_sums}
0\leq R^{\rand}(t,s)\leq C,\qquad \sum_{s=0}^{t-1}R^{\rand}(t,s)\leq C(1+\gamma t)^{1/4}.
\end{align}
\item For every $0\leq t\leq\log^2N$,
\begin{align}\label{eq:null_product_sum}
\gamma\sum_{s=0}^{t-1}P^{\rand}_{t,s}(r_N)\leq C\log^{7/2}N.
\end{align}
\item For every $0\leq t\leq\log^2N$, the null variance function $v_t^{\rand}$ of \eqref{eq:null_dmft_recursion} satisfies
\begin{align}\label{eq:null_variance_bound}
\max_{|x|\leq r_N}v_t^{\rand}(x) = v_t^{\rand}(r_N) \leq C\log^5N.
\end{align}
\end{enumerate}
\end{lemma}
\begin{proof}
See Appendix \ref{subsec:proof_products}.
\end{proof}

\subsection{Auxiliary dynamic and approximation error}\label{subsec:aux_dynamic}

Recall the original dynamic in (\ref{eq:dynamic_split}) and the auxiliary dynamic in (\ref{eq:aux_def}), replicated here for the reader's convenience: 
\begin{align*}
\btheta^{t+1} &= \Big(\I+\gamma(\W-m_{N,t}\I)\Big)\btheta^t + \gamma\lambda\rho_{N,t}\btheta^\star + \sqrt{\frac{\gamma}{\beta}}\b^t,\\
\btheta^{t+1,\rand} &= \Big(\I + \gamma(\W-m_t^{\rand}\I)\Big)\btheta^{t,\rand} + \gamma\lambda\rho_{N,t}\btheta^\star + \sqrt{\frac{\gamma}{\beta}}\b^t.
\end{align*}
Define the auxiliary second moment and approximation error by
\begin{align}\label{eq:error_def}
m_{N,t}^{\rand}:=\frac{\pnorm{\btheta^{t,\rand}}{}^2}{N},\qquad
\e_t:=\btheta^t-\btheta^{t,\rand},\qquad
\eps_t:=\frac{\pnorm{\e_t}{}}{\sqrt N}.
\end{align}

\begin{lemma}\label{lem:confinement}
With probability $1-O(N^{-10})$, it holds for every $0\leq t\leq \log^2 N$ that
\begin{align}\label{eq:error_step}
\eps_{t+1}
\leq\big(1+\gamma(r_N-m_t^{\rand})\big)\eps_t
+C\gamma\big(|m_{N,t}^{\rand}-m_t^{\rand}|+\eps_t^2\big),
\end{align}
where $r_N = 2+N^{-1/2}$. On the same event, uniformly for $0\leq t\leq\tau_I\wedge\log^2N$,
\begin{align}\label{eq:confinement_bounds}
\eps_t\leq\frac{C\log^{12}N}{\sqrt N},\qquad
|m_{N,t}-m_t^{\rand}|\leq\frac{C\log^{12}N}{\sqrt N}.
\end{align}
\end{lemma}

The goal of this subsection is to prove this approximation error bound. The following decomposition of $\btheta^{t,\rand}$ will be useful in the proofs. Iterating \eqref{eq:aux_def} gives $\btheta^{t,\rand}=\tilde\btheta^{t,\rand}+\h^t$, where
\begin{align}\label{eq:theta_null_decomposition}
\tilde\btheta^{t,\rand} :=P^{\rand}_{t,-1}(\W)\btheta^0+\sqrt{\frac{\gamma}{\beta}}\sum_{s=0}^{t-1}P^{\rand}_{t,s}(\W)\b^s, \qquad \h^t:=\gamma\lambda\sum_{s=0}^{t-1}\rho_{N,s}P^{\rand}_{t,s}(\W)\btheta^\star.
\end{align}
Conditionally on $\W$, the vector $\tilde\btheta^{t,\rand}$ is centered Gaussian with covariance $v_t^{\rand}(\W)$ by \eqref{eq:v_explicit}, while the signal contribution is isolated in the term $\h^t$.

Let $\mu_N:=N^{-1}\sum_{i=1}^N \delta_{\sigma_i}$ be the empirical spectral measure of $\W$, where $\sigma_1,\ldots,\sigma_N$ are the eigenvalues of $\W$. Throughout the proofs, we fix $0<\eps < 1/2$ and work on the spectral event
\begin{align}\label{eq:spectral_event}
\cE_{\mathrm{sp}} := \Big\{\pnorm{\W}{\op}\leq r_N,\quad W_1(\mu_N,\mu_{\smc})\leq C_\eps N^{-1+\eps}\Big\}.
\end{align}
By Lemma \ref{lem:wigner_spectral_cdfs} of Appendix \ref{subsec:proof_spec_concentration} with $D=10$, $\P(\cE_{\mathrm{sp}}^c) = O(N^{-10})$ for $C_\eps$ and $N$ sufficiently large depending on $\eps$. We start by giving a rough upper bound on the empirical second moment $m_{N,t}$.

\begin{lemma}\label{lem:m_rough_bound}
There exists a constant $M=M(\lambda)>0$ such that, for sufficiently small $\gamma$ and sufficiently large $N$, with probability $1-O(N^{-10})$,
\begin{align*}
\max_{0\leq t\leq\log^2N}m_{N,t}\leq M.
\end{align*}
\end{lemma}
\begin{proof}
See Appendix \ref{subsec:proof_rough_bound}.
\end{proof}

The next lemma shows that the second moment $m_{N,t}^{\rand}$ of the auxiliary dynamic concentrates around the null DMFT value $m_t^{\rand}$.
\begin{lemma}\label{lem:m_null_concentration}
With probability $1-O(N^{-10})$, uniformly for $0\leq t\leq \log^2N$,
\begin{align}\label{eq:aux_moment}
\big|m_{N,t}^{\rand}-m_t^{\rand}\big|
&\leq C\Big(\gamma\sum_{s=\tau_I}^{t-1}P^{\rand}_{t,s}(r_N)|\rho_{N,s}|\Big)^2+\frac{C\log^7N}{\sqrt N},
\end{align}
where the sum is empty if $t\leq\tau_I$. 
\end{lemma}
\begin{proof}
See Appendix \ref{subsec:proof_m_null_concentration}.
\end{proof}

We are now ready to prove the main lemma.

\begin{proof}[Proof of Lemma \ref{lem:confinement}]
We work on the intersection of $\cE_{\mathrm{sp}}$ of (\ref{eq:spectral_event}) and the events of Lemmas \ref{lem:m_rough_bound} and \ref{lem:m_null_concentration}. Subtracting \eqref{eq:aux_def} from \eqref{eq:dynamic_split} gives
\begin{align}\label{eq:diff_recursion}
\e_{t+1}=\big(\I+\gamma(\W-m_t^{\rand}\I)\big)\e_t-\gamma(m_{N,t}-m_t^{\rand})\btheta^t.
\end{align}
Using $m_{N,t}-m_{N,t}^{\rand}=2\iprod{\btheta^t}{\e_t}/N-\eps_t^2$, we can rewrite this as
\begin{align}\label{eq:error_rec_b}
\e_{t+1}=\Big(\I+\gamma(\W-m_t^{\rand}\I)-\frac{2\gamma}{N}\btheta^t\btheta^{t\top}\Big)\e_t-\gamma(m_{N,t}^{\rand}-m_t^{\rand})\btheta^t+\gamma\eps_t^2\btheta^t.
\end{align}
Since $\pnorm{\W}{\mathrm{op}}\leq r_N\leq3$, $0\leq m_t^{\rand}\leq m_\star^{\rand}<\tilde\lambda\leq M$ by \eqref{eq:m_star_null}, and $m_{N,t}\leq M$ by Lemma \ref{lem:m_rough_bound}, for sufficiently small $\gamma$ we have
\begin{align*}
0\preceq\I+\gamma(\W-m_t^{\rand}\I)-\frac{2\gamma}{N}\btheta^t\btheta^{t\top}\preceq\big(1+\gamma(r_N-m_t^{\rand})\big)\I.
\end{align*}
Taking norms in \eqref{eq:error_rec_b} and using $\pnorm{\btheta^t}{}/\sqrt N=\sqrt{m_{N,t}}\leq\sqrt M$ proves \eqref{eq:error_step} with $C=\sqrt M$.

For $t\leq\tau_I\wedge\log^2N$, the sum in \eqref{eq:aux_moment} is empty, so $|m_{N,t}^{\rand}-m_t^{\rand}|\leq C\log^7N/\sqrt N$. Then iterating \eqref{eq:error_step} with $\eps_0=0$, we have, for $1\leq t\leq\tau_I\wedge\log^2N$,
\begin{align*}
\eps_t \leq\gamma\sqrt M\sum_{s=0}^{t-1}P^{\rand}_{t,s}(r_N)\Big(\frac{C\log^7N}{\sqrt N}+\eps_s^2\Big) \leq\frac{C\log^{21/2}N}{\sqrt N}+C\log^{7/2}N\max_{0\leq s<t}\eps_s^2,
\end{align*}
where the last inequality uses \eqref{eq:null_product_sum}. Choose a fixed $K\geq2C$. If $\eps_s\leq K\log^{12}N/\sqrt N$ for every $s<t$, then
\begin{align*}
\eps_t\leq\frac{C\log^{21/2}N}{\sqrt N} +\frac{CK^2\log^{55/2}N}{N}\leq\frac{K\log^{12}N}{\sqrt N}
\end{align*}
for sufficiently large $N$. Induction from $\eps_0=0$ proves the first bound in \eqref{eq:confinement_bounds}, including $t=\tau_I$ whenever $\tau_I\leq\log^2N$.

Finally, by Lemma \ref{lem:m_null_concentration} and the bound on $\eps_t$ just proved, 
\begin{align*}
|m_{N,t}-m_t^{\rand}| \leq |m_{N,t}^{\rand}-m_t^{\rand}|+\frac{2}{N}\big|\iprod{\btheta^t}{\e_t}\big|+\eps_t^2 \leq\frac{C\log^7N}{\sqrt N}+2\sqrt M\eps_t+\eps_t^2\leq\frac{C\log^{12}N}{\sqrt N},
\end{align*}
which proves the second bound in \eqref{eq:confinement_bounds}.
\end{proof}

\subsection{Signal recursion}\label{subsec:signal_recursion}

The empirical overlap $\rho_{N,t+1}$ admits the following general recursion through Phases I and II, which is the main result of this subsection.

\begin{proposition}\label{prop:null_signal_general_recursion}
Fix $0<\eps<1/2$. With probability $1-O(N^{-10})$, it holds for all $0\leq t\leq \log^2 N$ that
\begin{align}\label{eq:phase_12_memory_replaced}
\rho_{N,t+1} &=\big(1+\gamma(\tilde\lambda-m_{N,t})\big)\rho_{N,t}+\sqrt{\frac{\gamma}{\beta N}}Z_t\notag\\
&\quad+\frac{\gamma}{N}\iprod{\btheta^\star}{(\W-\lambda^{-1}\I)(\tilde\btheta^{t,\rand}+\e_t)-\sum_{s=0}^{t-1}R^{\rand}(t,s)(\tilde\btheta^{s,\rand}+\e_s)}\notag\\
&\quad+O_\eps\Big(N^{-1/2+\eps}\log^4 N\max_{0\leq s<t}|\rho_{N,s}|\Big),
\end{align}
where $Z_t = \frac{1}{\sqrt N}\iprod{\btheta^\star}{\b^t} \sim \N(0,1)$, and $\tilde\btheta^{t,\rand}, \e_t$ are given by (\ref{eq:theta_null_decomposition}) and (\ref{eq:error_def}) respectively.
\end{proposition}

The proof relies on the following concentration lemma for bilinear forms in functions of $\W$, which is also applied in Phase III. We defer its proof to Appendix \ref{subsec:proof_spec_concentration}.

\begin{lemma}\label{lem:spec_concentration}
Fix $0<\eps<1/2$. With probability $1-O(N^{-10})$, simultaneously for all \begin{align*}
\u,\v \in \{\btheta^\star,\btheta^0\}\cup\{\b^r:0\leq r< N^{10}\},
\end{align*}
and every non-negative, non-decreasing $f\in C^1([-r_N,r_N])$, it holds that
\begin{align}\label{eq:monotone_gram}
\bigg|\frac{\u^\top f(\W)\v}{N} - \bm{1}_{\{\u=\v\}}\int f(x)\mu_{\smc}(\d x)\bigg| \leq C_\eps N^{-1/2+\eps}f(r_N).
\end{align}
In particular, with
\begin{align}\label{eq:xi_def}
\xi_{t,s}^{(j)}:=\frac{1}{N}\iprod{\btheta^\star}{\W^jP^{\rand}_{t,s}(\W)\btheta^\star}-\int x^jP^{\rand}_{t,s}(x)\mu_{\smc}(\d x),\qquad j\in\{0,1\},
\end{align}
on the same event, it holds uniformly over $s<t\leq\log^2N$ that
\begin{align}\label{eq:xi_bound}
|\xi_{t,s}^{(j)}|\leq C_\eps N^{-1/2+\eps}P^{\rand}_{t,s}(r_N).
\end{align}
\end{lemma}

\begin{proof}[Proof of Proposition \ref{prop:null_signal_general_recursion}]
We work on the event of Lemma \ref{lem:spec_concentration}. Using \eqref{eq:dynamic_split} and $\tilde\lambda=\lambda+\lambda^{-1}$ gives the exact identity
\begin{align*}
\rho_{N,t+1}= \frac{1}{N}\iprod{\btheta^{t+1}}{\btheta^\star}=\big(1+\gamma(\tilde\lambda-m_{N,t})\big)\rho_{N,t}+\frac{\gamma}{N}\iprod{\btheta^\star}{(\W-\lambda^{-1}\I)\btheta^t}+\sqrt{\frac{\gamma}{\beta N}}Z_t.
\end{align*}
We further analyze the middle term. Writing $\btheta^t=\tilde\btheta^{t,\rand}+\h^t+\e_t$ as in \eqref{eq:theta_null_decomposition} and \eqref{eq:error_def}, we have
\begin{align*}
\frac{\gamma}{N}\iprod{\btheta^\star}{(\W-\lambda^{-1}\I)\btheta^t}
=\underbrace{\frac{\gamma}{N}\iprod{\btheta^\star}{(\W-\lambda^{-1}\I)(\tilde\btheta^{t,\rand}+\e_t)}}_{(I)}
+\underbrace{\frac{\gamma}{N}\iprod{\btheta^\star}{(\W-\lambda^{-1}\I)\h^t}}_{(\II)}.
\end{align*}
The term $(I)$ appears as it is in \eqref{eq:phase_12_memory_replaced}. For term $(\II)$, we prove below that
\begin{align}\label{eq:signal_II}
(\II) = -\frac{\gamma}{N}\sum_{\ell=0}^{t-1}R^{\rand}(t,\ell)\iprod{\btheta^\star}{\tilde\btheta^{\ell,\rand}+\e_\ell} + O_\eps\bigg(N^{-1/2+\eps}\log^{4}N\max_{0\leq s<t}|\rho_{N,s}|\bigg),
\end{align}
which completes the proof of \eqref{eq:phase_12_memory_replaced}. 

By the definition of $\h^t$ in \eqref{eq:theta_null_decomposition} and of $\xi_{t,s}^{(j)}$ in \eqref{eq:xi_def},
\begin{align}\label{eq:term_II_expression_1}
(\II) &=\gamma^2\lambda\sum_{s=0}^{t-1}\rho_{N,s}\cdot\frac{1}{N}\iprod{\btheta^\star}{(\W-\lambda^{-1}\I)P^{\rand}_{t,s}(\W)\btheta^\star} \notag\\
&=\gamma^2\lambda\sum_{s=0}^{t-1}\rho_{N,s}\int(x-\lambda^{-1})P^{\rand}_{t,s}(x)\mu_{\smc}(\d x)+\Delta_t,
\end{align}
where $\Delta_t:=\gamma^2\lambda\sum_{s=0}^{t-1}\rho_{N,s}\big(\xi_{t,s}^{(1)}-\lambda^{-1}\xi_{t,s}^{(0)}\big)$, and by \eqref{eq:xi_bound} and \eqref{eq:null_product_sum}, it satisfies
\begin{align*}
|\Delta_t|
\leq C_\eps N^{-1/2+\eps}\cdot\gamma\sum_{s=0}^{t-1}P^{\rand}_{t,s}(r_N)\cdot\max_{0\leq s<t}|\rho_{N,s}|
\leq C_\eps N^{-1/2+\eps}\log^{7/2}N\max_{0\leq s<t}|\rho_{N,s}|.
\end{align*}

Next we rewrite the main term of (\ref{eq:term_II_expression_1}) through the null response functions $R^{\rand}(t,s)$. By Lemma \ref{lem:null_spectral}(ii) for the term with $x$, the definition \eqref{eq:R_rand_spectral} for the term with $\lambda^{-1}$, and exchanging the order of summation, we have
\begin{align}\label{eq:term_II_expression_2}
&\gamma^2\lambda\sum_{s=0}^{t-1}\rho_{N,s}\int(x-\lambda^{-1})P^{\rand}_{t,s}(x)\mu_{\smc}(\d x)\notag\\
&\qquad=\gamma\lambda\sum_{s=0}^{t-1}\rho_{N,s}\sum_{\ell=s+1}^{t-1}R^{\rand}(t,\ell)R^{\rand}(\ell,s)-\gamma\sum_{s=0}^{t-1}R^{\rand}(t,s)\rho_{N,s}\notag\\
&\qquad=\gamma\sum_{\ell=0}^{t-1}R^{\rand}(t,\ell)\bigg[\lambda\sum_{s=0}^{\ell-1}R^{\rand}(\ell,s)\rho_{N,s}-\rho_{N,\ell}\bigg].
\end{align}

To further simplify the term in the bracket, note that the decomposition $\btheta^\ell=\tilde\btheta^{\ell,\rand}+\h^\ell+\e_\ell$ entails that
\begin{align*}
\rho_{N,\ell}=\frac{1}{N}\iprod{\btheta^\star}{\tilde\btheta^{\ell,\rand}+\e_\ell}+\frac{1}{N}\iprod{\btheta^\star}{\h^\ell},
\end{align*}
where by the definition of $\h^\ell$, \eqref{eq:xi_def} with $j=0$, and \eqref{eq:R_rand_spectral},
\begin{align*}
\frac{1}{N}\iprod{\btheta^\star}{\h^\ell} =\gamma\lambda\sum_{s=0}^{\ell-1}\rho_{N,s}\Big(\int P^{\rand}_{\ell,s}(x)\mu_{\smc}(\d x)+\xi_{\ell,s}^{(0)}\Big) =\lambda\sum_{s=0}^{\ell-1}R^{\rand}(\ell,s)\rho_{N,s} + \gamma\lambda\sum_{s=0}^{\ell-1}\rho_{N,s}\xi_{\ell,s}^{(0)}.
\end{align*}
Bounding the last term $\gamma\lambda\sum_{s=0}^{\ell-1}\rho_{N,s}\xi_{\ell,s}^{(0)}$ by \eqref{eq:xi_bound} and \eqref{eq:null_product_sum} as $\Delta_t$ above, we obtain
\begin{align}\label{eq:term_II_expression_3}
\lambda\sum_{s=0}^{\ell-1}R^{\rand}(\ell,s)\rho_{N,s}-\rho_{N,\ell} &= -\frac{1}{N}\iprod{\btheta^\star}{\tilde\btheta^{\ell,\rand}+\e_\ell}+O_\eps\bigg(N^{-1/2+\eps}\log^{7/2}N\max_{0\leq s<\ell}|\rho_{N,s}|\bigg).
\end{align}

Plugging (\ref{eq:term_II_expression_3}) into (\ref{eq:term_II_expression_2}) and combining with (\ref{eq:term_II_expression_1}),  we have
\begin{align*}
(\II) &=-\frac{\gamma}{N}\sum_{\ell=0}^{t-1}R^{\rand}(t,\ell)\iprod{\btheta^\star}{\tilde\btheta^{\ell,\rand}+\e_\ell}\\
&\quad+\gamma\sum_{\ell=0}^{t-1}R^{\rand}(t,\ell)\cdot O_\eps\bigg(N^{-1/2+\eps}\log^{7/2}N\max_{0\leq s<t}|\rho_{N,s}|\bigg)+\Delta_t.
\end{align*}
Since \eqref{eq:R_sums} gives $\sum_{\ell<t}R^{\rand}(t,\ell)\leq C\sqrt{\log N}$, the second line is of the order of the remainder in \eqref{eq:signal_II}. This proves \eqref{eq:signal_II}.
\end{proof}

\subsection{Proof of Proposition \ref{prop:phase_I_main}}
\label{subsec:phase_I_proof}
With these pieces, we can now prove the main Phase I result.

\begin{proof}
Fix $0<\eps<1/20$. Let $\cE_{\W}$ be the intersection of the spectral event $\cE_{\mathrm{sp}}$ of \eqref{eq:spectral_event} with the event that \eqref{eq:xi_bound} holds for all $0\leq s<t\leq\log^2N$ and $j\in\{0,1\}$. This event is determined by $\W$, and $\P(\cE_{\W}^c)=O(N^{-10})$ by Lemma \ref{lem:spec_concentration}.

\medskip
\noindent\textbf{Step 1: refined signal recursion.} Let $\v$ be either $\btheta^\star$ or $\W\btheta^\star$, so that $\pnorm{\v}{}\leq3\sqrt N$ on $\cE_{\W}$. Conditional on $\W$, the variable $N^{-1}\iprod{\v}{P^{\rand}_{t,s}(\W)\tilde\btheta^{s,\rand}}$ is centered Gaussian, and by \eqref{eq:null_variance_bound} its variance is at most $CN^{-1}\log^5N\,P^{\rand}_{t,s}(r_N)^2$ on $\cE_{\W}$. Gaussian tails and a union bound over $s<t\leq\log^2N$ and the two choices of $\v$ give, with probability $1-O(N^{-10})$,
\begin{align}
\label{eq:phase_I_gaussian_bound}
\frac{1}{N}\Big|\iprod{\v}{P^{\rand}_{t,s}(\W)\tilde\btheta^{s,\rand}}\Big|
\leq \frac{C\log^3N}{\sqrt N}P^{\rand}_{t,s}(r_N).
\end{align}
Let $\cE$ be the intersection of $\cE_{\W}$, the event where \eqref{eq:phase_I_gaussian_bound} holds, the events of Lemma \ref{lem:confinement} and Proposition \ref{prop:null_signal_general_recursion}, and the event $\{|\rho_{N,0}|<N^{-1/4}\}$. Then $\P(\cE^c)=O(N^{-10})$, where we used $\rho_{N,0}\sim\N(0,1/N)$.

On $\cE$, for $s\leq\tau_I\wedge\log^2N$, the decomposition \eqref{eq:theta_null_decomposition} entails that 
\begin{align*}
\frac{\pnorm{\h^s}{}}{\sqrt N} + \eps_s \overset{(a)}{\leq} \frac{\gamma\lambda}{N^{1/4}}\sum_{r=0}^{s-1}P^{\rand}_{s,r}(r_N) + \frac{C\log^{12}N}{\sqrt N} \overset{(b)}{\leq}\frac{C\log^{7/2}N}{N^{1/4}},
\end{align*}
where (a) is by \eqref{eq:confinement_bounds}, and (b) is by \eqref{eq:null_product_sum}. Since $\btheta^s=\tilde\btheta^{s,\rand}+\h^s+\e_s$, this bound and the Gaussian bound above give
\begin{align*}
\frac{1}{N}\Big|\iprod{\v}{P^{\rand}_{t,s}(\W)\btheta^s}\Big| &\leq \frac{1}{N}\Big|\iprod{\v}{P^{\rand}_{t,s}(\W)\tilde\btheta^{s,\rand}}\Big| + \frac{\pnorm{P_{t,s}^{\rand}(\W)\v}{}}{\sqrt N}\Big(\frac{\pnorm{\h^s}{}}{\sqrt N} + \eps_s\Big)\\
&\leq\frac{C\log^{7/2}N}{N^{1/4}}P^{\rand}_{t,s}(r_N)
\end{align*}
for $s<t\leq\tau_I\wedge\log^2N$. On the other hand, iterating \eqref{eq:diff_recursion} from $\e_0=0$ gives
\begin{align*}
\e_t=-\gamma\sum_{s=0}^{t-1}(m_{N,s}-m_s^{\rand})P^{\rand}_{t,s}(\W)\btheta^s.
\end{align*}
Combining the last two displays and applying again \eqref{eq:confinement_bounds} and \eqref{eq:null_product_sum}, we obtain
\begin{align}\label{eq:phase_I_directional_from_general}
\frac{|\iprod{\btheta^\star}{\e_t}|+|\iprod{\W\btheta^\star}{\e_t}|}{N}
\leq\frac{C\log^{12}N}{\sqrt N}\cdot\frac{\log^{7/2}N}{N^{1/4}}\cdot\gamma\sum_{s=0}^{t-1}P^{\rand}_{t,s}(r_N)
\leq\frac{C\log^{19}N}{N^{3/4}},
\end{align}
uniformly for $0\leq t\leq\tau_I\wedge\log^2N$.

We now return to the signal recursion \eqref{eq:phase_12_memory_replaced}, and define
\begin{align}\label{eq:phase_I_gaussian_forcing}
\varphi_t := \sqrt{\frac{\gamma}{\beta N}} Z_t + \frac{\gamma}{N}\iprod{\btheta^\star}{(\W-\lambda^{-1}\I)\tilde\btheta^{t,\rand} - \sum_{s=0}^{t-1}R^{\rand}(t,s)\tilde\btheta^{s,\rand}}.
\end{align}
We claim that, on $\cE$ and uniformly for $t<\tau_I\wedge\log^2N$,
\begin{align}\label{eq:phase_I_ref_one_step}
\rho_{N,t+1} = \big(1+\gamma(\tilde\lambda-m_t^{\rand})\big)\rho_{N,t} + \varphi_t + O_\eps\Big(N^{-3/4+\eps}\log^{20}N\Big).
\end{align}
Indeed, \eqref{eq:phase_I_ref_one_step} differs from \eqref{eq:phase_12_memory_replaced} by three terms. The first is $\gamma(m_{N,t}-m_t^{\rand})\rho_{N,t}$, which is at most $C\log^{12}N/N^{3/4}$ by \eqref{eq:confinement_bounds} and $|\rho_{N,t}|<N^{-1/4}$. The second collects the terms of \eqref{eq:phase_12_memory_replaced} that contain $\e_t$ and $(\e_s)_{s<t}$, and is at most $C\log^{39/2}N/N^{3/4}$ by \eqref{eq:phase_I_directional_from_general} and \eqref{eq:R_sums}. The third is the last line of \eqref{eq:phase_12_memory_replaced}, which is at most $C_\eps N^{-3/4+\eps}\log^4N$.

\medskip
\noindent\textbf{Step 2: a Gaussian comparison on each time block.} We use the natural filtration $\cF_k:=\sigma(\W,\btheta^0,\b^0,\ldots,\b^{k-1})$. For deterministic integers $0\leq k<t\leq\log^2N$, define
\begin{align}\label{eq:phase_I_block_gaussian}
G_{t,k}:=P^{\rand}_{t,k-1}(\tilde\lambda)\rho_{N,k}+\sum_{u=k}^{t-1}P^{\rand}_{t,u}(\tilde\lambda)\varphi_u.
\end{align}
Conditional on $\cF_k$, this variable is Gaussian: each $\varphi_u$ is linear in the Gaussian inputs $\btheta^0,\b^0,\ldots,\b^u$ with coefficients determined by $\W$, and all inputs before time $k$ are fixed. Let $a:=1+\gamma(\tilde\lambda-m_\star^{\rand})>1$ with $m_\star^{\rand}$ given by Lemma \ref{lem:threshold}. By \eqref{eq:P_spike},
\begin{align*}
\sum_{u=k}^{t-1}P^{\rand}_{t,u}(\tilde\lambda)
\leq P^{\rand}_{t,k}(\tilde\lambda)\sum_{j\geq0}a^{-j}
=\frac{a}{a-1}P^{\rand}_{t,k}(\tilde\lambda).
\end{align*}
Iterating \eqref{eq:phase_I_ref_one_step} from $k$ to $t$ therefore yields, on $\cE$,
\begin{align}\label{eq:phase_I_block_approximation}
|\rho_{N,t}-G_{t,k}|
\leq C_\eps N^{-3/4+\eps}\log^{20}N\,P^{\rand}_{t,k}(\tilde\lambda),
\qquad k<t\leq\tau_I\wedge\log^2N.
\end{align}

It remains to bound the conditional variance of $G_{t,k}$ from below, after which we can apply Gaussian anti-concentration arguments. Since $Z_k$ has conditional variance one given $\cF_k$, the Cauchy--Schwarz inequality gives $\Var(G_{t,k}\mid\cF_k)\geq\Cov(G_{t,k},Z_k\mid\cF_k)^2$, so it suffices to compute this covariance. For $u>k$, \eqref{eq:theta_null_decomposition} gives
\begin{align*}
\Cov\big(\tilde\btheta^{u,\rand},Z_k\,\big|\,\cF_k\big) = \sqrt{\frac{\gamma}{\beta N}} P^{\rand}_{u,k}(\W)\btheta^\star,
\end{align*}
while $\tilde\btheta^{u,\rand}$ is $\cF_k$-measurable for $u\leq k$. Substituting into \eqref{eq:phase_I_gaussian_forcing} and using \eqref{eq:xi_def}, for $u>k$,
\begin{align*}
\Big(\gamma\sqrt{\frac{\gamma}{\beta N}} \Big)^{-1} \Cov(\varphi_u,Z_k\mid\cF_k) &=\int(x-\lambda^{-1})P^{\rand}_{u,k}(x)\mu_{\smc}(\d x)-\sum_{s=k+1}^{u-1}R^{\rand}(u,s)\int P^{\rand}_{s,k}(x)\mu_{\smc}(\d x)\\
&\quad+\xi_{u,k}^{(1)}-\lambda^{-1}\xi_{u,k}^{(0)}-\sum_{s=k+1}^{u-1}R^{\rand}(u,s)\xi_{s,k}^{(0)}.
\end{align*}
By \eqref{eq:R_rand_spectral} and Lemma \ref{lem:null_spectral}(ii), $\int xP^{\rand}_{u,k}\,\d\mu_{\smc}=\sum_{s=k+1}^{u-1}R^{\rand}(u,s)R^{\rand}(s,k)/\gamma$, so the first line equals $-(\lambda\gamma)^{-1}R^{\rand}(u,k)$. On $\cE_{\W}$, the second line is $O_\eps(N^{-1/2+\eps}\log^2N)$ by \eqref{eq:xi_bound}, \eqref{eq:P_sharp}, and \eqref{eq:R_sums}. Also $\Cov(\varphi_k,Z_k\mid\cF_k) = \sqrt{\gamma/(\beta N)}$. Substituting into \eqref{eq:phase_I_block_gaussian} gives, on $\cE_{\W}$,
\begin{align*}
\Cov(G_{t,k},Z_k\mid\cF_k) &=\sqrt{\frac{\gamma}{\beta N}}\bigg[P^{\rand}_{t,k}(\tilde\lambda)-\frac{1}{\lambda}\sum_{u=k+1}^{t-1}P^{\rand}_{t,u}(\tilde\lambda)R^{\rand}(u,k)\\
&\qquad\qquad\quad+O_\eps\Big(N^{-1/2+\eps}\log^2N\,P^{\rand}_{t,k}(\tilde\lambda)\Big)\bigg].
\end{align*}
The first term in the bracket has a positive lower bound since by Lemma \ref{lem:null_spectral}(i) and \eqref{eq:R_rand_spectral} we have
\begin{align*}
P^{\rand}_{t,k}(\tilde\lambda)-\frac{1}{\lambda}\sum_{u=k+1}^{t-1}P^{\rand}_{t,u}(\tilde\lambda)R^{\rand}(u,k)
&=P^{\rand}_{t,k}(\tilde\lambda)-\frac{1}{\lambda}\int\frac{P^{\rand}_{t,k}(\tilde\lambda)-P^{\rand}_{t,k}(x)}{\tilde\lambda-x}\mu_{\smc}(\d x)\\
&\overset{(a)}{=}(1-\lambda^{-2})P^{\rand}_{t,k}(\tilde\lambda)+\frac1\lambda\int\frac{P^{\rand}_{t,k}(x)}{\tilde\lambda-x}\mu_{\smc}(\d x)\\
&\overset{(b)}{\geq}(1-\lambda^{-2})P^{\rand}_{t,k}(\tilde\lambda),
\end{align*}
where (a) uses $\int (\tilde\lambda - x)^{-1}\mu_{\smc}(\d x) = S(\tilde \lambda) = \lambda^{-1}$, and in (b) the integral is non-negative because $P^{\rand}_{t,k}>0$ on $[-2,2]$ by \eqref{eq:factor_bounds}. Hence, for sufficiently large $N$, on $\cE_{\W}$ and uniformly over $0\leq k<t\leq\log^2N$,
\begin{align}\label{eq:phase_I_block_variance}
\Var(G_{t,k}\mid\cF_k)
\geq\Cov(G_{t,k},Z_k\mid\cF_k)^2
\geq\frac{\gamma(1-\lambda^{-2})^2}{4\beta N}P^{\rand}_{t,k}(\tilde\lambda)^2.
\end{align}

\medskip
\noindent\textbf{Step 3: Gaussian anti-concentration over a fixed number of blocks.} With $ a=1+\gamma(\tilde\lambda-m_\star^{\rand})$ defined above, take
\begin{align*}
T:=1+\ceil{\frac{\log N}{2\log a}},\qquad
k_i:=(i-1)T,\qquad t_i:=iT,\qquad 1\leq i\leq50.
\end{align*}
Then $50T\leq\log^2N$ for sufficiently large $N$, and $P^{\rand}_{t_i,k_i}(\tilde\lambda)\geq a^{T-1}\geq N^{1/2}$ by \eqref{eq:P_spike}. Define the $\cF_{t_i}$-measurable event
\begin{align}\label{eq:phase_I_block_small_ball_event}
\cB_i:=\Big\{|G_{t_i,k_i}|\leq N^{-1/4}+C_\eps N^{-3/4+\eps}\log^{20}N\,P^{\rand}_{t_i,k_i}(\tilde\lambda)\Big\},
\end{align}
with the constant $C_\eps$ from \eqref{eq:phase_I_block_approximation}. On $\cE_{\W}$, the Gaussian density bound $\P(|X|\leq u)\leq2u/(\sqrt{2\pi}\sigma)$ for $X\sim\N(\mu,\sigma^2)$ and \eqref{eq:phase_I_block_variance} imply
\begin{align*}
\P(\cB_i\mid\cF_{k_i})
\leq C_\eps\bigg(\frac{N^{1/4}}{P^{\rand}_{t_i,k_i}(\tilde\lambda)}+N^{-1/4+\eps}\log^{20}N\bigg)
\leq N^{-1/5}
\end{align*}
for sufficiently large $N$, since $\eps<1/20$. The event $\cE_{\W}$ is $\cF_0$-measurable, and $\cB_1,\ldots,\cB_{i-1}$ are $\cF_{k_i}$-measurable. Successive conditioning therefore gives
\begin{align*}
\P\bigg(\cE_{\W}\cap\bigcap_{i=1}^{50}\cB_i\bigg)\leq N^{-10}.
\end{align*}
On $\cE\cap\{\tau_I>50T\}$, we have $|\rho_{N,t_i}|<N^{-1/4}$ for every $1\leq i\leq50$, so \eqref{eq:phase_I_block_approximation} shows that every $\cB_i$ occurs. Therefore
\begin{align*}
\P(\tau_I>50T)\leq\P(\cE^c)+\P\bigg(\cE_{\W}\cap\bigcap_{i=1}^{50}\cB_i\bigg)=O(N^{-10}),
\end{align*}
which proves the proposition since $50T=O(\log N)$. 
\end{proof}

\section{Analysis of Phase II}\label{sec:phase_II}

Phase II runs from the time $\tau_I$ of \eqref{eq:tau_I} to the weak recovery time $\tau_{\wk}$ of \eqref{eq:weak_recover_def}, where $c_{\wk}>0$ is a small constant, independent of $N$, to be chosen below. Since $\rho_{N,0}\sim\N(0,1/N)$, we have $|\rho_{N,0}|<c_{\wk}$ with probability at least $1-2e^{-c_{\wk}^2N/2}$. On this event, and for $N$ large enough that $N^{-1/4}\leq c_{\wk}$, we have $\tau_{\wk}\geq1$ and $|\rho_{N,\tau_{\wk}}|\geq c_{\wk}\geq N^{-1/4}$, hence $\tau_I\leq\tau_{\wk}$ and
\begin{align}\label{eq:tau_II}
\tau_{\wk} =\inf \big\{t\geq\tau_I:\ |\rho_{N,t}|\geq c_{\wk}\big\}.
\end{align}
We work on this event throughout Phases II and III. The following is the main result of Phase II.

\begin{proposition}\label{prop:phase_2_escape}
Suppose that $\lambda>1$, $\beta>\beta_c(\gamma,\lambda)$ and that $\gamma>0$ is sufficiently small. Then, for sufficiently small $c_{\wk}=c_{\wk}(\lambda,\beta,\gamma)>0$ and sufficiently large $N$, with probability $1-O(N^{-10})$, $\tau_{\wk}=O(\log N)$.
\end{proposition}

The proof has two parts. In Section \ref{subsec:signal} we specialize the general signal recursion of Proposition \ref{prop:null_signal_general_recursion} to Phase II. In Section \ref{subsec:phase_II_proof} we show by induction that the overlap grows exponentially between $\tau_I$ and $\tau_{\wk}$, which proves Proposition \ref{prop:phase_2_escape}.

\subsection{Signal recursion}\label{subsec:signal}

The following result specializes the general signal recursion in Proposition \ref{prop:null_signal_general_recursion} to Phase II analysis.

\begin{lemma}\label{lem:signal_recursion_phase2}
Fix $0<\eps<1/2$. With probability $1-O(N^{-10})$, it holds for all $0\leq t\leq\log^2N$ that
\begin{align}
\Big|\rho_{N,t+1}-\big(1+\gamma(\tilde\lambda-m_t^{\rand})\big)\rho_{N,t}\Big| &\leq \gamma|m_{N,t}-m_t^{\rand}||\rho_{N,t}|\notag\\
&\quad+ C\gamma\bigg(\eps_t + \sum_{s=0}^{t-1}R^{\rand}(t,s)\eps_s+ N^{-1/2+\eps}\log^{9/2}N\bigg), \label{eq:phase_2_reduction}
\end{align}
where $\eps_t$ is defined by (\ref{eq:error_def}).
\end{lemma}
\begin{proof}
We work on the intersection of $\cE_{\mathrm{sp}}$ of \eqref{eq:spectral_event} and the events of Lemma \ref{lem:m_rough_bound} and Proposition \ref{prop:null_signal_general_recursion}. Rearranging the general signal recursion \eqref{eq:phase_12_memory_replaced}, we have
\begin{align*}
&\rho_{N,t+1}-\big(1+\gamma(\tilde\lambda-m_t^{\rand})\big)\rho_{N,t} =\underbrace{-\gamma(m_{N,t}-m_t^{\rand})\rho_{N,t}}_{(I)}
+\underbrace{\sqrt{\frac{\gamma}{\beta N}}Z_t}_{(\II)} +\underbrace{O_\eps\Big(N^{-1/2+\eps}\log^4 N\max_{s<t}|\rho_{N,s}|\Big)}_{(\III)}\\
&\quad+\underbrace{\frac{\gamma}{N}\Big\langle\btheta^\star,(\W-\lambda^{-1}\I)\tilde\btheta^{t,\rand}-\sum_{s=0}^{t-1}R^{\rand}(t,s)\tilde\btheta^{s,\rand}\Big\rangle}_{(I\!V)} + \underbrace{\frac{\gamma}{N}\Big\langle\btheta^\star,(\W-\lambda^{-1}\I)\e_t-\sum_{s=0}^{t-1}R^{\rand}(t,s)\e_s\Big\rangle}_{(V)}.
\end{align*}
The term $(I)$ is the first term on the right side of \eqref{eq:phase_2_reduction}, and we bound the other four one by one. For $(\II)$, we have $|Z_t|\leq C\sqrt{\log N}$ for all $t\leq\log^2N$ with probability $1-O(N^{-10})$, so $|(\II)|\leq C\sqrt{\log N/N}$. For $(\III)$, Lemma \ref{lem:m_rough_bound} gives $|\rho_{N,s}|\leq\sqrt{m_{N,s}}\leq\sqrt M$, so $|(\III)|\leq C_\eps N^{-1/2+\eps}\log^4N$. For $(I\!V)$, conditional on $\W$, the variable $N^{-1}\iprod{\W^j\btheta^\star}{\tilde\btheta^{s,\rand}}$ is centered Gaussian with variance at most $C\log^5N/N$ by \eqref{eq:null_variance_bound}, for $j\in\{0,1\}$ and $s\leq\log^2N$. Gaussian tails and a union bound show that, with probability $1-O(N^{-10})$, all these variables are at most $C\log^3N/\sqrt N$ in absolute value. Together with \eqref{eq:R_sums}, we have
\begin{align*}
|(I\!V)|&\leq C\gamma\frac{\log^3N}{\sqrt N}\Big(1+\sum_{s=0}^{t-1}R^{\rand}(t,s)\Big)\leq C\gamma\frac{\log^{7/2}N}{\sqrt N}.
\end{align*}
Next, by the Cauchy--Schwarz inequality and $\pnorm{\W}{\op}\leq r_N\leq3$, we have
\begin{align*}
|(V)| \leq\gamma\Big((3+\lambda^{-1})\eps_t+\sum_{s=0}^{t-1}R^{\rand}(t,s)\eps_s\Big).
\end{align*}
Combining these bounds proves \eqref{eq:phase_2_reduction}.
\end{proof}

\subsection{Proof of Proposition \ref{prop:phase_2_escape}}\label{subsec:phase_II_proof}
In view of Lemma \ref{lem:signal_recursion_phase2}, we only need to control $\eps_s$ and $|m_{N,s}-m_s^{\rand}|$. The following lemma proves such control inductively.

\begin{lemma}\label{lem:control}
There exists a constant $C>0$, independent of $c_{\wk}$ and $N$,
such that, for sufficiently small $c_{\wk}>0$ and sufficiently
large $N$, with probability $1-O(N^{-10})$, the following
inequalities hold for all $\tau_I\leq s<\tau_{\wk}\wedge\log^2N$:
\begin{align}
\eps_s &\leq Cc_{\wk}|\rho_{N,s}|, \label{eq:eps_control}\\
|m_{N,s}-m_s^{\rand}| &\leq Cc_{\wk}|\rho_{N,s}|, \label{eq:empirical-moment}\\
\frac{\rho_{N,s+1}}{\rho_{N,s}} &\geq 1+\frac{\gamma}{2}(\tilde\lambda-m_\star^{\rand}). \label{eq:past-signal-growth}
\end{align}
Moreover, \eqref{eq:eps_control} also holds at
$s=\tau_{\wk}\wedge\log^2N$.
\end{lemma}
\begin{proof}
We fix $0<\eps<1/4$ and work on the intersection of the events of Lemmas \ref{lem:confinement}, \ref{lem:m_rough_bound}, \ref{lem:m_null_concentration}, Lemma \ref{lem:signal_recursion_phase2} applied with this $\eps$, and Proposition \ref{prop:phase_I_main}, so that in particular $\tau_I\leq\log^2N$. Let
\begin{align*}
\kappa:=\frac{\tilde\lambda-m_\star^{\rand}}{2}>0.
\end{align*}
Below, $C_0,C_1,C_2$ denote constants that do not depend on $c_{\wk}$, $N$, or the constant $K$ chosen at the end (see \eqref{eq:K_choice}). For a constant $K>0$, we prove by induction on $t\in[\tau_I,\tau_{\wk}\wedge\log^2N]$ the statement
\begin{itemize}
\item[$(\mathrm{S}_t)$] $\eps_s\leq Kc_{\wk}|\rho_{N,s}|$ for every $s\in[\tau_I,t]$, and $\rho_{N,s+1}/\rho_{N,s}\geq 1+\gamma\kappa$ for every $s\in[\tau_I,t)$.
\end{itemize}
This directly covers (\ref{eq:eps_control}) and (\ref{eq:past-signal-growth}), and \eqref{eq:empirical-moment} will be proved along the way.

\medskip
\noindent\textbf{Base case $t=\tau_I$.} Lemma \ref{lem:confinement} and $|\rho_{N,\tau_I}|\geq N^{-1/4}$ give
\begin{align*}
\frac{\eps_{\tau_I}}{|\rho_{N,\tau_I}|}\leq\frac{C\log^{12}N}{N^{1/4}}\leq Kc_{\wk}
\end{align*}
for sufficiently large $N$.

\medskip
\noindent\textbf{Inductive step.} Assume $(\mathrm S_t)$ for some $\tau_I\leq t<\tau_{\wk}\wedge\log^2N$. The condition $\rho_{N,s+1}/\rho_{N,s}\geq 1+\gamma\kappa$ in $(\mathrm S_t)$ and the definitions of $\tau_I$ and $\tau_{\wk}$ give
\begin{align*}
|\rho_{N,s}|\leq (1+\gamma\kappa)^{-(t-s)}|\rho_{N,t}|\quad\text{for }\tau_I\leq s\leq t,\qquad N^{-1/4}\leq|\rho_{N,t}|<c_{\wk}.
\end{align*}

\smallskip
\noindent\emph{Proof of \eqref{eq:empirical-moment} at time $t$.} By the first bound and \eqref{eq:P_sharp},
\begin{align*}
\gamma\sum_{s=\tau_I}^{t-1}P^{\rand}_{t,s}(r_N)|\rho_{N,s}| \leq C\gamma|\rho_{N,t}|\sum_{j\geq1}\frac{(1+\gamma(j-1))^{3/4}}{(1+\gamma\kappa)^j} \leq C_0|\rho_{N,t}|.
\end{align*}
Therefore \eqref{eq:aux_moment} gives
\begin{align}\label{eq:aux_moment_phaseII}
|m_{N,t}^{\rand}-m_t^{\rand}|\leq C_1\Big(\rho_{N,t}^2+\frac{\log^7N}{\sqrt N}\Big).
\end{align}
Take $c_{\wk}\leq1/K$, so that $\eps_t\leq|\rho_{N,t}|$ by $(\mathrm S_t)$. Since $N^{-1/4}\leq|\rho_{N,t}|<c_{\wk}$, for sufficiently large $N$,
\begin{align}\label{eq:phase_II_forcing}
|m_{N,t}^{\rand}-m_t^{\rand}|+\eps_t^2\leq(C_1+1)\rho_{N,t}^2+\frac{C_1\log^7N}{\sqrt N}\leq(C_1+2)c_{\wk}|\rho_{N,t}|.
\end{align}
Next, since $\btheta^{t,\rand}=\btheta^t-\e_t$, the definitions in \eqref{eq:error_def} give $m_{N,t}-m_{N,t}^{\rand}=2\iprod{\btheta^t}{\e_t}/N-\eps_t^2$, and $|\iprod{\btheta^t}{\e_t}|/N\leq\sqrt M\eps_t$ by the Cauchy--Schwarz inequality and Lemma \ref{lem:m_rough_bound}. Hence
\begin{align*}
|m_{N,t}-m_t^{\rand}|
\leq|m_{N,t}^{\rand}-m_t^{\rand}|+2\sqrt M\eps_t+\eps_t^2
\leq\big(C_1+2+2\sqrt MK\big)c_{\wk}|\rho_{N,t}|,
\end{align*}
which is \eqref{eq:empirical-moment} at time $t$.

\smallskip
\noindent\emph{Proof of \eqref{eq:past-signal-growth} at time $t$.} We bound the right side of \eqref{eq:phase_2_reduction}. Lemma \ref{lem:confinement} and \eqref{eq:R_sums} give
\begin{align*}
\sum_{s=0}^{\tau_I-1}R^{\rand}(t,s)\eps_s\leq\frac{C\log^{25/2}N}{\sqrt N}\leq\frac{C\log^{25/2}N}{N^{1/4}}|\rho_{N,t}|.
\end{align*}
For the remaining terms of the sum, $(\mathrm S_t)$ and the bound $R^{\rand}(t,s)\leq C$ from \eqref{eq:R_sums} give
\begin{align*}
\sum_{s=\tau_I}^{t-1}R^{\rand}(t,s)\eps_s
\leq CKc_{\wk}|\rho_{N,t}|\sum_{j\geq1}(1+\gamma\kappa)^{-j}
=\frac{CKc_{\wk}}{\gamma\kappa}|\rho_{N,t}|.
\end{align*}
Moreover, since $|\rho_{N,t}|\geq N^{-1/4}$ and $\eps<1/4$, we have, for sufficiently large $N$,
\begin{align*}
N^{-1/2+\eps}\log^{9/2}N\leq N^{-1/4+\eps}\log^{9/2}N\,|\rho_{N,t}|\leq c_{\wk}|\rho_{N,t}|.
\end{align*}
Substituting these estimates, the bound on $|m_{N,t}-m_t^{\rand}|$ above, and $\eps_t\leq Kc_{\wk}|\rho_{N,t}|$ into \eqref{eq:phase_2_reduction} gives, for sufficiently large $N$,
\begin{align}\label{eq:phase_II_relative_signal_error}
\Big|\rho_{N,t+1}-\big(1+\gamma(\tilde\lambda-m_t^{\rand})\big)\rho_{N,t}\Big|
\leq C_2\gamma(1+K)c_{\wk}|\rho_{N,t}|
\leq\gamma\kappa|\rho_{N,t}|,
\end{align}
where the last inequality holds once $c_{\wk}\leq\kappa/(C_2(1+K))$. Since $m_t^{\rand}\leq m_\star^{\rand}$ by \eqref{eq:m_star_null}, it follows that
\begin{align}\label{eq:signed_signal_growth}
\frac{\rho_{N,t+1}}{\rho_{N,t}}\geq1+\gamma(\tilde\lambda-m_t^{\rand})-\gamma\kappa\geq1+\gamma\kappa.
\end{align}
This is the second claim in $(\mathrm S_{t+1})$ at time $t$, and \eqref{eq:past-signal-growth} at time $t$.

\smallskip
\noindent\emph{Proof of \eqref{eq:eps_control} at time $t+1$.} It remains to bound $\eps_{t+1}$. By the first inequality in \eqref{eq:signed_signal_growth}, $m_\star^{\rand}>2$ and $\gamma\tilde\lambda\leq1$, for sufficiently large $N$,
\begin{align}\label{eq:contraction_ratio}
\frac{1+\gamma(r_N-m_t^{\rand})}{|\rho_{N,t+1}|/|\rho_{N,t}|}
\leq\frac{1+\gamma(r_N-m_t^{\rand})}{1+\gamma(\tilde\lambda-m_t^{\rand})-\gamma\kappa}
\leq1-\frac{\gamma}{8}(\tilde\lambda-2).
\end{align}
Indeed, the denominator minus the numerator equals $\gamma\big((\tilde\lambda+m_\star^{\rand})/2-r_N\big)\geq\gamma(\tilde\lambda-2)/4$, and the denominator is at most $1+\gamma\tilde\lambda\leq2$. Dividing \eqref{eq:error_step}, in which $C=\sqrt M$, by $|\rho_{N,t+1}|\geq|\rho_{N,t}|$, and applying \eqref{eq:contraction_ratio}, \eqref{eq:phase_II_forcing} and $(\mathrm S_t)$, we conclude that
\begin{align*}
\frac{\eps_{t+1}}{|\rho_{N,t+1}|} &\leq\Big(1-\frac{\gamma}{8}(\tilde\lambda-2)\Big)\frac{\eps_t}{|\rho_{N,t}|} + \gamma\sqrt M\,\frac{|m_{N,t}^{\rand}-m_t^{\rand}|+\eps_t^2}{|\rho_{N,t}|}\\
&\leq\Big(1-\frac{\gamma}{8}(\tilde\lambda-2)\Big)Kc_{\wk}+\gamma\sqrt M(C_1+2)c_{\wk} = Kc_{\wk},
\end{align*}
where the last equality is the choice
\begin{align}\label{eq:K_choice}
K:=\frac{8\sqrt M(C_1+2)}{\tilde\lambda-2}.
\end{align}
This proves $(\mathrm S_{t+1})$ and completes the induction. With this $K$ and with $c_{\wk}\leq\min\{1/K,\kappa/(C_2(1+K))\}$, the statement $(\mathrm S_t)$ at $t=\tau_{\wk}\wedge\log^2N$ gives \eqref{eq:eps_control} and \eqref{eq:past-signal-growth}, and \eqref{eq:empirical-moment} was shown in the inductive step.
\end{proof}

\begin{proof}[Proof of Proposition \ref{prop:phase_2_escape}]
We work on the events of Lemma \ref{lem:control} and Proposition \ref{prop:phase_I_main}, and write $\kappa=(\tilde\lambda-m_\star^{\rand})/2>0$ as in the proof of Lemma \ref{lem:control}, so that the right side of \eqref{eq:past-signal-growth} is $1+\gamma\kappa$. Iterating \eqref{eq:past-signal-growth} from $\tau_I$ and using $|\rho_{N,\tau_I}|\geq N^{-1/4}$ gives
\begin{align*}
|\rho_{N,t}|\geq N^{-1/4}(1+\gamma\kappa)^{t-\tau_I},\qquad\tau_I\leq t\leq\tau_{\wk}\wedge\log^2N.
\end{align*}
Let $L:=\ceil{\log(c_{\wk}N^{1/4})/\log(1+\gamma\kappa)}+1$ and $t_\star:=\tau_I+L$. Since $\tau_I\leq C_I\log N$ by Proposition \ref{prop:phase_I_main}, we have $t_\star=O(\log N)$, and in particular $t_\star<\log^2N$ for sufficiently large $N$. If $\tau_{\wk}>t_\star$, then the display applies at $t=t_\star$ and gives $|\rho_{N,t_\star}|\geq N^{-1/4}(1+\gamma\kappa)^L>c_{\wk}$, which contradicts $t_\star<\tau_{\wk}$. Hence $\tau_{\wk}\leq t_\star=O(\log N)$.
\end{proof}

\section{Analysis of Phase III}\label{sec:phase_III}

Throughout this section, write $\tau:=\tau_{\wk}$ and fix $0<\eps<1/20$. Recall the mean and variance functions $(\mu_t,v_t)$ of the system \eqref{eq:mean_update}--\eqref{eq:variance_update} and their explicit forms in \eqref{eq:profile_explicit}, the informative overlap and second moment $(\rho_t^{\info},m_t^{\info})$ from \eqref{eq:rho_m_empirical}--\eqref{eq:rho_m_informative}, and the propagator $P^{\info}_{t,s}$ from \eqref{eq:P_info_def}.

The map $(\btheta^0,\{\b^t\})\mapsto(-\btheta^0,\{-\b^t\})$ preserves the law of the inputs and sends $\btheta^t$ to $-\btheta^t$ for every $t$, so it flips the sign of $\rho_{N,t}$ and leaves $m_{N,t}$ and $\tau_{\wk}$ unchanged. Since the bound \eqref{eq:phase_3_convergence} of Proposition \ref{prop:phase_3_main} below is invariant under this map, it suffices to control the probability that it fails on the event
\begin{align}\label{eq:positive_sign}
\rho_{N,\tau_{\wk}}>0.
\end{align}
Accordingly, all statements in the rest of this section are made on the event \eqref{eq:positive_sign}, i.e., ``with probability $1-O(N^{-10})$'' means that the statement fails on \eqref{eq:positive_sign} with probability $O(N^{-10})$.

Denote the informative limit (see Lemma \ref{prop:fixed_point}) of $m_t^{\info}$ and $\rho_t^{\info}$ by
\begin{align}\label{eq:phase_3_constants}
m_\star:=\tilde\lambda,\qquad
\rho_\star:=\sqrt{\tilde\lambda\Big(1-\frac{1}{\lambda^2}\Big)\Big(1-\frac{\beta_c(\gamma,\lambda)}{\beta}\Big)}.
\end{align}
The following is the main result of Phase III.

\begin{proposition}\label{prop:phase_3_main}
Suppose that $\lambda>1$, $\beta>\beta_c(\gamma,\lambda)$ and that $\gamma>0$ is sufficiently small. Then there exist constants $C,C_\eps,c>0$, independent of $N$, such that with probability $1-O(N^{-10})$, uniformly over $\tau_{\wk}\leq t\leq N^{10}$,
\begin{align}\label{eq:phase_3_convergence}
\Big||\rho_{N,t}|-\rho_\star\Big|+|m_{N,t}-\tilde\lambda| \leq Ce^{-c\gamma(t-\tau_{\wk})}+C_\eps N^{-1/2+\eps}\log^8N.
\end{align}
\end{proposition}

The proof consists of two main components. First, we prove that the informative DMFT converges to its fixed point in Section \ref{subsec:info_dmft}. Next, we show in Section \ref{subsec:aux_dynamic_info} that, over a polynomial time horizon,
the Langevin iterates are well approximated by an auxiliary dynamic which replaces $\rho_{N,t}$ and $m_{N,t}$ by the informative DMFT values $\rho_t^{\info}$ and $m_t^{\info}$. Combining these two components, we finish the proof of the main result in Section \ref{subsec:phase_III_proof}.

\subsection{Long-time analysis of informative DMFT}\label{subsec:info_dmft}

The following result computes the fixed points $(\mu, v, \rho, m)$ of the spectral system \eqref{eq:spectral_dmft}, that is, the solutions of
\begin{gather}
\mu(x) = \big(1 + \gamma (x - m)\big)\mu(x) + \gamma \lambda \rho, \label{eq:fix_point_1}\\
v(x) = \big(1 + \gamma (x - m)\big)^2 v(x) + \frac{\gamma}{\beta}, \label{eq:fix_point_2}\\
\rho = \int \mu(x) \mu_{\smc}(\d x), \quad m = \int \big(\mu^2(x) + v(x)\big) \mu_{\smc}(\d x) \label{eq:fix_point_3}.
\end{gather}

\begin{lemma}\label{prop:fixed_point}
The closed system \eqref{eq:fix_point_1}--\eqref{eq:fix_point_3} has exactly two fixed points with $m>2$ and $\rho \neq 0$, namely $(\mu_\star, v_\star, m_\star, \rho_\star)$ and $(-\mu_\star, v_\star, m_\star, -\rho_\star)$, where $\rho_\star$ is given by (\ref{eq:phase_3_constants}) and
\begin{align}\label{eq:fixed_profiles}
\mu_\star(x) = \frac{\lambda\rho_\star}{\tilde\lambda-x}, \quad
v_\star(x) = \frac{1}{\beta(\tilde\lambda-x)\big(2-\gamma(\tilde\lambda-x)\big)}, \quad
m_\star = \tilde\lambda.
\end{align}
\end{lemma}
\begin{proof}
At a fixed point with $m>2$ and $\rho\neq0$, \eqref{eq:fix_point_1} gives $(m-x)\mu(x)=\lambda\rho$. Dividing by $m-x$ and integrating over $\mu_{\smc}$ gives $\rho=\lambda\rho S(m)$, so $\lambda S(m)=1$. Since $S$ is strictly decreasing on $(2,\infty)$ with $S(\tilde\lambda)=1/\lambda$, we obtain $m=\tilde\lambda$ and $\mu(x)=\lambda\rho/(\tilde\lambda-x)$. The variance recursion \eqref{eq:fix_point_2} gives $v_\star\big(1-(1-\gamma(\tilde\lambda-x))^2\big) = \gamma/\beta$, which is \eqref{eq:fixed_profiles}. Using $S(z)=(z-\sqrt{z^2-4})/2$ for $z>2$ and (\ref{eq:v_integral}), we have
\begin{align}\label{eq:stieltjes_identities}
\int\frac{\mu_{\smc}(\d x)}{(\tilde\lambda-x)^2} = -S'(\tilde\lambda)=\frac{1}{\lambda^2-1}, \quad \int v_\star\d\mu_{\smc} = \frac{S(\tilde\lambda)-S(\tilde\lambda-2/\gamma)}{2\beta} = \tilde\lambda\frac{\beta_c}{\beta}.
\end{align}
Hence
\begin{align*}
\tilde\lambda = m_\star = \int(\mu_\star^2 + v_\star)\d\mu_{\smc} = \frac{\lambda^2\rho_\star^2}{\lambda^2-1} + \tilde\lambda \frac{\beta_c}{\beta},
\end{align*}
which matches the expression of $\rho_\star^2$ in (\ref{eq:phase_3_constants}). 
\end{proof}

The following is the main result of this subsection, which shows that the informative DMFT quantities $(\rho_t^{\info}, m_t^{\info})$ in (\ref{eq:rho_m_informative}) converge exponentially to the fixed point of Lemma \ref{prop:fixed_point} under a proper initial condition.

\begin{proposition}\label{lem:coercive}
Let $(\mu_\tau,v_\tau)$ be any initial pair with $v_\tau\geq 0$, and fix a sign $\sigma\in\{\pm1\}$. Define
\begin{align}\label{eq:def_z_seq}
z_t:=\sigma\sqrt{\lambda^2-1} \int\frac{\mu_t(x)}{\tilde\lambda-x}\mu_{\smc}(\d x), \qquad t\geq\tau.
\end{align}
Suppose that for some constants $M_0,z_0>0$,
\begin{align}\label{eq:admissible_profile}
\int(\mu_\tau^2+v_\tau)\d\mu_{\smc}\leq M_0, \qquad z_\tau\geq z_0>0.
\end{align}
Then, for all sufficiently small $\gamma$ (depending only on $\lambda$, $M_0$), the informative DMFT system started from $(\mu_\tau,v_\tau)$ at time $\tau$ satisfies the following properties, where the constant $M^{\info}>0$ depends only on $\lambda$, $M_0$, and the constants $z_{\min},C,c>0$ depend only on $\lambda$, $\beta$, $\gamma$, $M_0$, $z_0$.

\begin{enumerate}[(i)]
\item For all $t\geq\tau$, $m_t^{\info}\leq M^{\info}$.
\item For all $t\geq\tau$, we have
\begin{align*}
\int\Big((\mu_t-\sigma\mu_\star)^2 + (\sqrt{v_t}-\sqrt{v_\star})^2\Big)\d\mu_{\smc} \leq Ce^{-c\gamma(t-\tau)}.
\end{align*}
In particular, $|m_t^{\info}-\tilde\lambda| + |\rho_t^{\info}-\sigma\rho_\star| \leq Ce^{-c\gamma(t-\tau)}$.
\item For all $\tau\le s<t$ and $0\le b\le\tilde\lambda$,
\begin{align}\label{eq:stable_products}
0\le P_{t,s-1}^{\info}(b)
\le C\exp\big(-\gamma(\tilde\lambda-b)(t-s)\big).
\end{align}
\item For all $t\geq\tau$, $z_t\geq z_{\min}>0$.
\end{enumerate}
\end{proposition}
\begin{proof}
All norms in this proof are those of the space $\cH:=L^2(\mu_{\smc})\oplus L^2(\mu_{\smc})$, i.e., for $(f_1,h_1),(f_2,h_2)\in\cH$, $\iprod{(f_1,h_1)}{(f_2,h_2)} = \int f_1f_2 \d\mu_{\smc} + \int h_1h_2 \d\mu_{\smc}$ and $\pnorm{(f,h)}{}^2 = \pnorm{f}{}^2 + \pnorm{h}{}^2$. Define the map
\begin{align*}
\cA(f,h) := \Big(xf + \lambda\int f \d\mu_{\smc}, xh\Big).
\end{align*}
We establish the following three properties of $\cA$:
\begin{enumerate}
\item The operator $\cA$ is self-adjoint on $\cH$ and satisfies $-2 I \preceq \cA \preceq \tilde \lambda I$;
\item $\cA$ has leading eigenvalue $\tilde\lambda$ and unit-norm eigenfunction $e_\lambda = (\varphi_\lambda, 0)$, where 
\begin{align}\label{eq:eigenfunction}
\varphi_\lambda(x) = \frac{\mu_\star(x)}{\sqrt{\tilde\lambda(1-\beta_c/\beta)}} =   \frac{\sqrt{\lambda^2-1}}{(\tilde\lambda - x)}.
\end{align}
\item $\cA$ admits a spectral gap of $\tilde\lambda - 2$, that is, 
\begin{align}\label{eq:operator_gap}
J(D) := \iprod{D}{(\tilde\lambda I-\cA)D} \geq (\tilde\lambda - 2)\pnorm{D^\perp}{}^2,\qquad D^\perp := D - \iprod{e_\lambda}{D} e_\lambda.
\end{align}
\end{enumerate}
For (1), self-adjointness of $\cA$ is straightforward, and for any $(f,h)\in\cH$, we have
\begin{align}\label{eq:A_inner_product}
\iprod{(f,h)}{\cA (f,h)} = \int x f^2 \d\mu_{\smc} + \lambda \Big(\int f\d\mu_{\smc} \Big)^2 + \int x h^2 \d\mu_{\smc}.
\end{align}
By Cauchy--Schwarz, we have $\lambda(\int f\d\mu_{\smc})^2 \leq \lambda S(\tilde\lambda) \int(\tilde\lambda-x)f^2\d\mu_{\smc} = \int(\tilde\lambda-x)f^2\d\mu_{\smc}$, hence
\begin{align*}
-2(\pnorm{f}{}^2 + \pnorm{h}{}^2) \leq \iprod{(f,h)}{\cA (f,h)} \leq \int x f^2 \d\mu_{\smc} + \int(\tilde\lambda-x)f^2\d\mu_{\smc} + 2\pnorm{h}{}^2 \leq \tilde\lambda (\pnorm{f}{}^2 + \pnorm{h}{}^2),
\end{align*}
proving (1). For (2), we have $\|e_\lambda\|=1$ by \eqref{eq:stieltjes_identities}, and direct verification shows that $\cA e_\lambda = \tilde\lambda e_\lambda$. To see (3), write $D = \iprod{e_\lambda}{D}e_\lambda + D^{\perp}$, and then
\begin{align*}
J(D) = \iprod{D^\perp}{(\tilde\lambda I - \cA)D^\perp} = \tilde\lambda\pnorm{D^\perp}{}^2 - \iprod{D^\perp}{\cA D^\perp}. 
\end{align*}
It suffices to show that $\iprod{D^\perp}{\cA D^\perp} \leq 2\pnorm{D^\perp}{}^2$. Suppose this is not true, and write $D^\perp = (f,h)$. Since $\int \varphi_\lambda \d\mu_{\smc} = \sqrt{\lambda^2-1}/\lambda \neq 0$, we may define
\begin{align*}
w := D^\perp - \frac{\int f\d\mu_{\smc}}{\int \varphi_\lambda \d\mu_{\smc}}\,e_\lambda =: (f_w,h_w),
\end{align*}
so that $\int f_w \d\mu_{\smc} = 0$. Since $\iprod{e_\lambda}{D^\perp} = 0$, $\cA e_\lambda = \tilde\lambda e_\lambda$ and $\tilde\lambda > 2$, we have
\begin{align*}
\iprod{w}{\cA w} = \iprod{D^\perp}{\cA D^\perp} + \tilde\lambda\bigg(\frac{\int f\d\mu_{\smc}}{\int \varphi_\lambda \d\mu_{\smc}}\bigg)^2 > 2\pnorm{D^\perp}{}^2 + 2\bigg(\frac{\int f\d\mu_{\smc}}{\int \varphi_\lambda \d\mu_{\smc}}\bigg)^2 = 2\pnorm{w}{}^2.
\end{align*}
On the other hand, since $\int f_w \d\mu_{\smc} = 0$, (\ref{eq:A_inner_product}) entails that
\begin{align*}
\iprod{w}{\cA w} = \int x f_w^2 \d\mu_{\smc} + \int x h_w^2 \d\mu_{\smc} \leq 2\pnorm{w}{}^2,
\end{align*}
a contradiction. This completes the proof of the above three properties.

Let $X_t:=(\mu_t,\sqrt{v_t})$ and $q = \sqrt{\gamma/\beta}$. Define the map
\begin{align*}
\Psi_q(f,h) :=(f,\sqrt{h^2+q^2}).
\end{align*}
It can be readily verified that
\begin{align}\label{eq:profile_vector_update}
X_{t+1} = \sF(X_t), \quad \text{ where } \quad
\sF(X) = \Psi_q\Big(\big(I+\gamma(\cA-\pnorm{X}{}^2I)\big)X\Big),
\end{align}
and, by the second property of $\cA$, $\sF$ admits the fixed point $X_\star:=(\sigma a_\star\varphi_\lambda,\sqrt{v_\star}) = (\sigma\mu_\star, \sqrt{v_\star})$ with $\sigma \in \{\pm 1\}$, $a_\star := \sqrt{\tilde\lambda(1-\beta_c/\beta)}>0$, and $\varphi_\lambda$ defined in (\ref{eq:eigenfunction}). Recall that $m_t^{\info} = \pnorm{X_t}{}^2$ and $\pnorm{X_\star}{}^2 = m_\star = \tilde\lambda$ by Lemma \ref{prop:fixed_point}. 

\medskip
\noindent \textbf{Proof of (i).} Let $M^{\info}$ be large enough such that $M^{\info} \geq \max\{M_0,\tilde\lambda+1\}$ and $M^{\info}(M^{\info} - \tilde\lambda)\geq 2(\lambda^2+1)$, so that $M^{\info}(M^{\info} - \tilde\lambda)\geq\beta^{-1}$ by $\beta>\beta_c(\gamma,\lambda)>1/[2(\lambda^2+1)]$, and suppose that $\gamma(3M^{\info} + \tilde\lambda + 2) \leq 1/4$. Define the map $G(u) := u\big(1 + \gamma(\tilde\lambda - u)\big)^2$. Then $u\mapsto G(u)$ is increasing on $[0,M^{\info}]$ and satisfies $G(M^{\info}) + \gamma/\beta \leq M^{\info}$. We show by induction that $m_t^{\info} \leq M^{\info}$ for all $t\geq\tau$. The base case holds since $m_\tau^{\info} = \int (\mu_\tau^2 + v_\tau) \d\mu_{\smc} \leq M_0 \leq M^{\info}$. If $m_t^{\info} \leq M^{\info}$, then $0 \preceq I + \gamma(\cA - m_t^{\info}I) \preceq \big(1+\gamma(\tilde\lambda - m_t^{\info})\big)I$ by the first property of $\cA$, so (\ref{eq:profile_vector_update}) gives
\begin{align}\label{eq:population_bound}
m_{t+1}^{\info} \leq m_t^{\info}\big(1+\gamma(\tilde\lambda-m_t^{\info})\big)^2 + q^2 = G(m_t^{\info}) + \frac{\gamma}{\beta} \leq G(M^{\info}) + \frac{\gamma}{\beta} \leq M^{\info}.
\end{align}

\medskip
\noindent \textbf{Proof of (ii).} We first note that the map $X \mapsto \Psi_q(X)$ is non-expansive in $\cH$, i.e.,
\begin{align*}
\pnorm{\Psi_q(f_1,h_1) - \Psi_q(f_2,h_2)}{}^2 \leq \pnorm{(f_1,h_1) - (f_2,h_2)}{}^2 = \pnorm{f_1-f_2}{}^2 + \pnorm{h_1-h_2}{}^2,
\end{align*}
due to the fact that $|\sqrt{a^2+q^2} - \sqrt{b^2+q^2}|\leq|a-b|$ for $a,b\in \R$. Write 
\begin{align*}
D_t := X_t - X_\star, \qquad E_t := \pnorm{D_t}{}^2, \qquad d_t := \pnorm{X_t}{}^2 - \pnorm{X_\star}{}^2 = m_t^{\info} - \tilde\lambda,
\end{align*}
and recall $J(\cdot)$ as defined by (\ref{eq:operator_gap}). Then using $\sF(X_\star) = X_\star$, we have
\begin{align*}
E_{t+1} &= \pnorm{\Psi_q\big((I + \gamma (\cA - m_t^{\info}I))X_t\big) - \Psi_q\big((I + \gamma (\cA - \tilde\lambda I))X_\star\big)}{}^2\\
&\leq \pnorm{\big(I + \gamma (\cA - m_t^{\info}I)\big)X_t - \big(I + \gamma (\cA - \tilde\lambda I)\big)X_\star}{}^2\\
&= \pnorm{D_t + \gamma \big((\cA - \tilde\lambda I)D_t - d_tX_t\big)}{}^2\\
&= E_t + \gamma^2\pnorm{(\cA - \tilde\lambda I)D_t - d_tX_t}{}^2 + 2\gamma \iprod{D_t}{(\cA-\tilde\lambda I) D_t - d_tX_t}\\
&\overset{(\star)}= E_t + \gamma^2\pnorm{(\cA - \tilde\lambda I)D_t - d_tX_t}{}^2 - 2\gamma J(D_t) - \gamma d_t(d_t + E_t)\\
&= (1-\gamma d_t)E_t - \gamma\big(d_t^2 + 2J(D_t)\big) + \gamma^2\pnorm{(\cA - \tilde\lambda I)D_t - d_tX_t}{}^2,
\end{align*}
where in $(\star)$ we apply the fact $2\iprod{D_t}{X_t} = d_t + E_t$, which results from
\begin{align*}
d_t = m_t^{\info} - \tilde\lambda = \pnorm{X_\star + D_t}{}^2 - \tilde\lambda = E_t + 2\iprod{D_t}{X_\star} = 2\iprod{D_t}{X_t} - E_t.
\end{align*}
Since $0 \preceq \tilde\lambda I- \cA \preceq (\tilde \lambda + 2) I$ by the first property of $\cA$ and $\cA$ is self-adjoint, we have
\begin{align*}
\pnorm{(\cA - \tilde\lambda I)D_t}{}^2 \leq (\tilde\lambda + 2) \iprod{D_t}{(\tilde\lambda I- \cA)D_t} = (\tilde\lambda + 2) J(D_t).
\end{align*}
On the other hand, $\pnorm{X_t}{}^2 = m_t^{\info}\leq M^{\info}$, so we conclude that
\begin{align}\label{eq:E_bound_1}
E_{t+1} \leq (1-\gamma d_t)E_t - \gamma(d_t^2 + 2J(D_t)) + C\gamma^2\big(d_t^2 + 2J(D_t)\big) \leq (1-\gamma d_t)E_t - \frac{\gamma}{2}(d_t^2 + 2J(D_t)),
\end{align}
for small enough $\gamma$.

Next, recall the sequence $z_t$ defined in (\ref{eq:def_z_seq}). Since $e_\lambda = (\varphi_\lambda, 0)$ with $\varphi_\lambda$ given in (\ref{eq:eigenfunction}), we have
\begin{align*}
z_t = \sigma\iprod{X_t}{e_\lambda}, \quad t\geq \tau,
\end{align*}
and $z_\tau \geq z_0 > 0$ by (\ref{eq:admissible_profile}). Using the recursion of $X_t$ in (\ref{eq:profile_vector_update}), we have
\begin{align}\label{eq:z_recursion}
z_{t+1} = \sigma\iprod{\big(I + \gamma(\cA - m_t^{\info}I)\big)X_t}{e_\lambda} = z_t + \sigma\gamma \iprod{X_t}{(\tilde\lambda - m_t^{\info})e_\lambda} = (1 - \gamma d_t) z_t.  
\end{align}
By part (i), $\gamma|d_t| \leq 1/2$ for small enough $\gamma$, so $1-\gamma d_t \in [1/2,2]$. Since $z_\tau > 0$, this implies that $z_t > 0$ for all $t\geq \tau$. We claim that
\begin{align}\label{eq:E_bound_2}
E_t \leq C\big(d_t^2 + 2J(D_t)\big). 
\end{align}
To see this, decompose $X_t = \sigma z_te_\lambda + X_t^\perp$ where $\iprod{e_\lambda}{X_t^\perp} = 0$, and similarly $X_\star = \sigma a_\star e_\lambda + X_\star^\perp$. Then we have
\begin{align*}
d_t = m_t^{\info} - \tilde\lambda = (z_t^2 - a_\star^2) + \pnorm{X_t^\perp}{}^2 - \pnorm{X_\star^\perp}{}^2,
\end{align*}
which, together with $\pnorm{X_t}{}^2 = m_t^{\info} \leq M^{\info}$, further implies that
\begin{align*}
|z_t - a_\star| = \frac{\big|d_t - (\pnorm{X_t^\perp}{}^2 - \pnorm{X_\star^\perp}{}^2)\big|}{z_t + a_\star} \leq C(|d_t| + \pnorm{D_t^\perp}{}).
\end{align*}
Therefore, we have
\begin{align*}
E_t = \pnorm{D_t}{}^2 = (z_t - a_\star)^2 + \pnorm{D_t^\perp}{}^2 \leq C(d_t^2 + \pnorm{D_t^\perp}{}^2) \leq C'\big(d_t^2 + 2J(D_t)\big), 
\end{align*}
applying the spectral gap of $\cA$ in the last step. This proves (\ref{eq:E_bound_2}).

Combining (\ref{eq:E_bound_1}) and (\ref{eq:E_bound_2}), we have
\begin{align*}
E_{t+1} \leq (1-\gamma d_t)E_t - \frac{\gamma}{2C}E_t = \Big(1- \gamma d_t - \frac{\gamma}{2C}\Big)E_t.
\end{align*}
Since $1-\gamma d_t \in [1/2,2]$ and $z_t > 0$, dividing by the recursion of $z_t$ in (\ref{eq:z_recursion}) gives
\begin{align*}
\frac{E_{t+1}}{z_{t+1}} \leq \Big(1-\frac{\gamma}{2C(1-\gamma d_t)}\Big)\frac{E_t}{z_t} \leq \Big(1-\frac{\gamma}{4C}\Big)\frac{E_t}{z_t}.
\end{align*}
Iterating this bound from $\tau$ and using $z_t \leq \pnorm{X_t}{} \leq \sqrt{M^{\info}}$, we obtain
\begin{align*}
E_t \leq e^{-c\gamma(t-\tau)} \frac{z_t}{z_\tau} E_\tau \leq Ce^{-c\gamma(t-\tau)} E_\tau,
\end{align*}
using the lower bound $z_\tau \geq z_0$ from (\ref{eq:admissible_profile}) in the last step.  Since $E_\tau\leq2(\pnorm{X_\tau}{}^2+\pnorm{X_\star}{}^2)\leq 2(M_0+\tilde\lambda)$, this gives $E_t\leq Ce^{-c\gamma(t-\tau)}$. Finally, 
\begin{align*}
|\rho_t^{\info}-\sigma\rho_\star| = \Big|\int(\mu_t-\sigma\mu_\star)\d\mu_{\smc}\Big|\leq\sqrt{E_t}
\end{align*}
by Cauchy--Schwarz, and 
\begin{align*}
|m_t^{\info}-\tilde\lambda|=|d_t|=|E_t+2\iprod{D_t}{X_\star}|\leq E_t+2\sqrt{\tilde\lambda E_t},
\end{align*}
which completes the proof after adjusting $c$.

\medskip
\noindent \textbf{Proof of (iii).} By part (ii), we have $|m_r^{\info}-\tilde\lambda| \le C e^{-c\gamma(r-\tau)}$ for $r\ge\tau$. Fix $\tau\le s<t$ and $0\le b\le\tilde\lambda$. Since $m_r^{\info}\le M^{\info}$ by part (i), all factors $1+\gamma(b-m_r^{\info})$ are positive for sufficiently small $\gamma$.
Using $1+u\le e^u$, we obtain
\begin{align*}
P_{t,s-1}^{\info}(b) &=\prod_{r=s}^{t-1} \big(1+\gamma(b-m_r^{\info})\big)\\
&\leq \exp\Big(-\gamma(\tilde\lambda-b)(t-s) + \gamma\sum_{r=s}^{t-1} (\tilde\lambda-m_r^{\info})\Big)\\
&\leq \exp\Big(-\gamma(\tilde\lambda-b)(t-s) + C\gamma\sum_{r=\tau}^{\infty}e^{-c\gamma(r-\tau)}\Big)\\
&\leq C\exp\big(-\gamma(\tilde\lambda-b)(t-s)\big),
\end{align*}
where the last inequality follows from $\gamma\sum_{r=\tau}^{\infty} e^{-c\gamma(r-\tau)} = \frac{\gamma}{1-e^{-c\gamma}}\le C$. This proves \eqref{eq:stable_products}.

\medskip
\noindent \textbf{Proof of (iv).}
By part (i), $\gamma|\tilde\lambda-m_r^{\info}|\leq 1/2$ for all $r\geq\tau$ for sufficiently small $\gamma$. Hence \eqref{eq:z_recursion} and the inequality $1+u\geq e^{-2|u|}$ for $|u|\leq 1/2$ give
\begin{align*}
z_t &= z_\tau\prod_{r=\tau}^{t-1}\big(1+\gamma(\tilde\lambda-m_r^{\info})\big) \geq z_0\exp\Big(-2\gamma\sum_{r=\tau}^{t-1}|m_r^{\info}-\tilde\lambda|\Big)\\
&\geq z_0\exp\Big(-2C\gamma\sum_{r=\tau}^{\infty}e^{-c\gamma(r-\tau)}\Big) \geq z_{\min}>0,
\end{align*}
where the second inequality uses part (ii), and the last holds with $z_{\min}:=z_0\exp\big(-2C\gamma/(1-e^{-c\gamma})\big)$.
\end{proof}

\subsection{Auxiliary dynamic and approximation error}\label{subsec:aux_dynamic_info}
Analogous to \eqref{eq:aux_def}, define the informative auxiliary dynamic by $\btheta^{t,\info}:=\btheta^t$ for $t\leq\tau$, and
\begin{align}\label{eq:bar_theta_def}
\btheta^{t+1,\info} = \big(\I+\gamma(\W-m_t^{\info}\I)\big)\btheta^{t,\info} + \gamma\lambda\rho_t^{\info}\btheta^\star + \sqrt{\frac{\gamma}{\beta}}\b^t, \quad t\geq\tau.
\end{align}
The auxiliary dynamic uses the same noise matrix $\W$, initialization $\btheta^0$, and noise vectors $\{\b^t\}$ as (\ref{eq:dynamic_split}), but replaces $\rho_{N,t}$ and $m_{N,t}$ by the informative DMFT coefficients $\rho_t^{\info}$ and $m_t^{\info}$ of (\ref{eq:rho_m_informative}) for $t\geq \tau$. In particular, $\btheta^{\tau,\info} = \btheta^\tau$, so the initial comparison error is zero. Iterating the update and using \eqref{eq:profile_explicit} gives, for all $t\geq0$,
\begin{align}\label{eq:bar_representation}
\btheta^{t,\info} &= P^{\info}_{t,-1}(\W)\btheta^0 + \sum_{s=0}^{t-1}P^{\info}_{t,s}(\W)
\Big(\gamma\lambda\rho_s^{\info}\btheta^\star + \sqrt{\frac{\gamma}{\beta}}\b^s\Big)\notag\\
&= P^{\info}_{t,-1}(\W)\btheta^0 + \mu_t(\W)\btheta^\star + \sqrt{\frac{\gamma}{\beta}}\sum_{s=0}^{t-1} P^{\info}_{t,s}(\W)\b^s.
\end{align}
Define the empirical overlap and second moment of this auxiliary dynamic by
\begin{align}\label{eq:bar_scalars}
\rho_{N,t}^{\info} := \frac{\iprod{\btheta^\star}{\btheta^{t,\info}}}{N},\qquad m_{N,t}^{\info} := \frac{\pnorm{\btheta^{t,\info}}{}^2}{N}.
\end{align}

We first reduce the comparison between the auxiliary dynamic and the informative DMFT to a scalar quantity that depends only on the coefficient sequences $(\rho_r^{\info},m_r^{\info})$.
For $t\geq0$, define
\begin{align}\label{eq:L_def}
L_t := P^{\info}_{t,-1}(r_N)+\sum_{r=0}^{t-1}\Big(\gamma\lambda|\rho_r^{\info}|+\sqrt{\frac{\gamma}{\beta}}\Big)P^{\info}_{t,r}(r_N),
\end{align}
where $r_N = 2 + N^{-1/2}$ is as in Lemma \ref{lem:spec_concentration}.

\begin{lemma}\label{lem:aux_reduction}
Fix $K>0$ and suppose that $\gamma(K+3)\leq1$. With probability $1-O(N^{-10})$, the following holds for all sufficiently large $N$: if $\tau\leq t\leq N^{10}$ and $m_r^{\info}\leq K$ for all $0\leq r<t$, then
\begin{align}\label{eq:aux_from_size}
|\rho_{N,t}^{\info}-\rho_t^{\info}|  \leq C_\eps N^{-1/2+\eps}L_t, \qquad |m_{N,t}^{\info}-m_t^{\info}| \leq C_\eps N^{-1/2+\eps}L_t^2.
\end{align}
\end{lemma}
\begin{proof}
See Appendix \ref{subsec:proof_aux_reduction}.
\end{proof}

The next lemma collects what the analysis of Phases I and II provides at the time $\tau_{\wk}$. In particular, it verifies that, with high probability, the functions $(\mu_{\tau_{\wk}},v_{\tau_{\wk}})$ satisfy the initial condition \eqref{eq:admissible_profile}. Since Proposition \ref{lem:coercive} is a deterministic statement about the recursions \eqref{eq:mean_update}--\eqref{eq:rho_m_informative}, it then applies on this event, realization by realization, from time $\tau_{\wk}$ onward.

\begin{lemma}\label{lem:handoff}
With probability $1-O(N^{-10})$, the following hold for all sufficiently large $N$.
\begin{enumerate}[(i)]
\item With $L_t$ defined in (\ref{eq:L_def}), we have $L_\tau\leq C\log^{7/2}N$.
\item The pair $(\mu_\tau,v_\tau)$ satisfies \eqref{eq:admissible_profile} with $\sigma=1$ and constants $M_0,z_0>0$ that do not depend on $N$.
\end{enumerate}
\end{lemma}
\begin{proof}
We work on the intersection of the events of Lemmas \ref{lem:confinement}, \ref{lem:m_rough_bound}, \ref{lem:spec_concentration}, \ref{lem:control} and Propositions \ref{prop:phase_I_main}, \ref{prop:phase_2_escape}, which has probability $1-O(N^{-10})$. On this event $\tau_I\leq\tau=O(\log N)$, so $\tau\leq\log^2N$ for large $N$, and $m_{N,t}\leq M$ (with $M$ defined in Lemma \ref{lem:m_rough_bound}) for all $t\leq\log^2N$. Recall also that $\rho_r^{\info}=\rho_{N,r}$ and $m_r^{\info}=m_{N,r}$ for $r<\tau$.

\medskip
\noindent\textbf{Proof of (i).} We first compare the propagators before time $\tau$ with those of the null DMFT, for which we need to control the cumulative difference between $m_{N,j}$ and $m_j^{\rand}$. By \eqref{eq:confinement_bounds} and $\tau_I=O(\log N)$, we have $\sum_{j=0}^{\tau_I}|m_{N,j}-m_j^{\rand}|\leq C\log^{13}N/\sqrt N$. For $\tau_I\leq j<\tau$ (a range which is empty if $\tau=\tau_I$), iterating \eqref{eq:past-signal-growth} and using $|\rho_{N,\tau-1}|<c_{\wk}$ gives
\begin{align*}
|\rho_{N,j}|\leq c_{\wk}\Big(1+\frac{\gamma}{2}(\tilde\lambda-m_\star^{\rand})\Big)^{-(\tau-1-j)},
\end{align*}
so \eqref{eq:empirical-moment} and a geometric sum give $\sum_{j=\tau_I}^{\tau-1}|m_{N,j}-m_j^{\rand}|\leq Cc_{\wk}^2/\gamma$. Combining the two estimates,
\begin{align}\label{eq:cumulative_moment_error}
\gamma\sum_{j<\tau}|m_{N,j}-m_j^{\rand}|\leq C\frac{\log^{13}N}{\sqrt N}+Cc_{\wk}^2\leq C'c_{\wk}^2
\end{align}
for sufficiently large $N$. Now let $-1\leq s<t\leq\tau$. Since $1+\gamma(r_N-m_j^{\rand})\geq1/2$ for sufficiently small $\gamma$,
\begin{align}\label{eq:prehandoff_propagator}
P_{t,s}^{\info}(r_N) &= \prod_{j=s+1}^{t-1}\big(1+\gamma(r_N-m_{N,j})\big) = P_{t,s}^{\rand}(r_N)\prod_{j=s+1}^{t-1}\frac{1+\gamma(r_N-m_{N,j})}{1+\gamma(r_N-m_j^{\rand})}\notag\\
&\leq \exp\Big(2\gamma\sum_{j<\tau}|m_{N,j}-m_j^{\rand}|\Big)P^{\rand}_{t,s}(r_N) \overset{(a)}{\leq} CP^{\rand}_{t,s}(r_N) \overset{(b)}{\leq} C\big(1+\gamma(t-s-1)\big)^{3/4},
\end{align}
where (a) uses \eqref{eq:cumulative_moment_error} and (b) applies \eqref{eq:P_sharp} of Lemma \ref{lem:products}. Finally, we have $|\rho_{N,s}|\leq\sqrt{m_{N,s}}\leq\sqrt M$ for $s<\tau$ by Cauchy--Schwarz. Hence applying \eqref{eq:prehandoff_propagator} with $t=\tau\leq\log^2N$ followed by \eqref{eq:null_product_sum} gives
\begin{align*}
L_\tau\leq C\big(1+\gamma\tau\big)^{3/4}+C\Big(\gamma\lambda\sqrt M+\sqrt{\frac{\gamma}{\beta}}\Big)\sum_{s=0}^{\tau-1}P^{\rand}_{\tau,s}(r_N)\leq C\log^{7/2}N.
\end{align*}

\medskip
\noindent\textbf{Proof of (ii).} Since $m_r^{\info}=m_{N,r}\leq M$ for all $r<\tau$, Lemma \ref{lem:aux_reduction} applies at $t=\tau$ with $K=M$. Since $\btheta^{\tau,\info}=\btheta^\tau$, we have $\rho^{\info}_{N,\tau}=\rho_{N,\tau}$ and $m^{\info}_{N,\tau}=m_{N,\tau}$, and therefore by part (i),
\begin{equation}\label{eq:handoff_moment_comparison}
\begin{aligned}
|\rho_{N,\tau}-\rho_\tau^{\info}|&\leq C_\eps N^{-1/2+\eps} L_\tau\leq C_\eps N^{-1/2+\eps}\log^{7/2}N,\\
|m_{N,\tau}-m_\tau^{\info}|&\leq C_\eps N^{-1/2+\eps} L_\tau^2\leq C_\eps N^{-1/2+\eps}\log^7 N.
\end{aligned}
\end{equation}
In particular, since $m_{N,\tau}\leq M$, and $\rho_{N,\tau}\geq c_{\wk}$ by \eqref{eq:positive_sign} and the definition of $\tau_{\wk}$, for sufficiently large $N$,
\begin{align}\label{eq:handoff_rho_m}
m_\tau^{\info}\leq M+1,\qquad \rho_\tau^{\info}\geq\frac{c_{\wk}}{2}.
\end{align}

We now verify \eqref{eq:admissible_profile}. We have $v_\tau\geq0$ by \eqref{eq:profile_explicit}, and $\int(\mu_\tau^2+v_\tau)\d\mu_{\smc}=m_\tau^{\info}\leq M+1$ by \eqref{eq:handoff_rho_m}, which is the first condition in \eqref{eq:admissible_profile}. For the second condition, we first bound $\mu_\tau$ from below. By (\ref{eq:past-signal-growth}), we have $\rho_{N,s+1}/\rho_{N,s}>1$ for $\tau_I\leq s<\tau$, so $\rho_{N,r}$ has the same sign as $\rho_{N,\tau}>0$ for all $\tau_I\leq r<\tau$. On the other hand, $|\rho_{N,r}|<N^{-1/4}$ for $0<r<\tau_I$ by the definition of $\tau_I$, and also for $r=0$ with probability $1-O(N^{-10})$, since $\rho_{N,0}\sim\N(0,1/N)$. As each $P^{\info}_{\tau,r}$ is non-negative and non-decreasing on $[-r_N,r_N]$, \eqref{eq:profile_explicit} gives, for $|x|\leq2$,
\begin{align*}
\mu_\tau(x) =\gamma\lambda\sum_{r=0}^{\tau_I-1}\rho_{N,r}P_{\tau,r}^{\info}(x)+\gamma\lambda\sum_{r=\tau_I}^{\tau-1}\rho_{N,r}P_{\tau,r}^{\info}(x) \geq-\gamma\lambda N^{-1/4}\sum_{r=0}^{\tau_I-1}P_{\tau,r}^{\info}(r_N)\geq-C\frac{\log^{7/2}N}{N^{1/4}},
\end{align*}
where the last step uses $\sqrt{\gamma/\beta}\sum_{r<\tau}P^{\info}_{\tau,r}(r_N)\leq L_\tau$ and part (i). Next, for $|x|\leq2$, we have $0\leq\frac{1}{\tilde\lambda-x}-\frac{1}{\tilde\lambda+2}\leq\frac{1}{\tilde\lambda-2}$. Hence, using $\int\mu_\tau\,\d\mu_{\smc}=\rho_\tau^{\info}\geq c_{\wk}/2$ from \eqref{eq:handoff_rho_m},
\begin{align*}
\sqrt{\lambda^2-1}\int\frac{\mu_\tau(x)}{\tilde\lambda-x}\mu_{\smc}(\d x)
&=\sqrt{\lambda^2-1}\,\Bigg[\frac{\rho_\tau^{\info}}{\tilde\lambda+2}+\int\mu_\tau(x)\Big(\frac{1}{\tilde\lambda-x}-\frac{1}{\tilde\lambda+2}\Big)\mu_{\smc}(\d x)\Bigg]\\
&\geq\frac{c_{\wk}\sqrt{\lambda^2-1}}{2(\tilde\lambda+2)}-C\frac{\log^{7/2}N}{N^{1/4}} \geq\frac{c_{\wk}\sqrt{\lambda^2-1}}{4(\tilde\lambda+2)}
\end{align*}
for sufficiently large $N$. This is the second condition in \eqref{eq:admissible_profile} with $\sigma=1$ and $z_0 = c_{\wk}\sqrt{\lambda^2-1}/\big(4(\tilde\lambda+2)\big)$, which depends on $(\lambda,\beta,\gamma)$ through $c_{\wk}$. This completes the proof of part (ii).
\end{proof}

The following lemma is the first main estimate of this subsection. 

\begin{lemma}\label{lem:bar_concentration}
With probability $1-O(N^{-10})$, uniformly for $\tau_{\wk}\leq t\leq N^{10}$,
\begin{align}\label{eq:bar_concentration}
|\rho_{N,t}^{\info}-\rho_t^{\info}|+|m_{N,t}^{\info}-m_t^{\info}|\leq C_\eps N^{-1/2+\eps} \log^8 N.
\end{align}
\end{lemma}
\begin{proof}
We work on the events of Lemmas \ref{lem:aux_reduction} and \ref{lem:handoff}, and recall $\tau=\tau_{\wk}$. By Lemma \ref{lem:handoff}, Proposition \ref{lem:coercive} applies from time $\tau$ onward. In particular, $m_r^{\info}\leq M^{\info}$ and hence $|\rho_r^{\info}|\leq\sqrt{M^{\info}}$ for all $r\geq\tau$ by Proposition \ref{lem:coercive}(i), while $m_r^{\info}=m_{N,r}\leq M$ for $r<\tau$. Lemma \ref{lem:aux_reduction} therefore applies with $K=\max\{M,M^{\info}\}$ for every $\tau\leq t\leq N^{10}$, and it remains to bound $L_t$ for $t\geq\tau$.

For $r<\tau\leq t$, the definition \eqref{eq:P_info_def} gives $P^{\info}_{t,r}=P^{\info}_{t,\tau-1}P^{\info}_{\tau,r}$, so splitting the sum in \eqref{eq:L_def} at $\tau$ yields
\begin{align*}
L_t = P^{\info}_{t,\tau-1}(r_N)\,L_\tau + \sum_{r=\tau}^{t-1}\Big(\gamma\lambda|\rho_r^{\info}|+\sqrt{\frac{\gamma}{\beta}}\Big)P^{\info}_{t,r}(r_N).
\end{align*}
Since $\tilde\lambda-r_N\geq(\tilde\lambda-2)/2$ for sufficiently large $N$, Proposition \ref{lem:coercive}(iii) with $b=r_N$ gives $P^{\info}_{t,r}(r_N)\leq Ce^{-c\gamma(t-r-1)}$ for all $\tau-1\leq r<t$. Combining this with the bound on $L_\tau$ in Lemma \ref{lem:handoff}(i), we obtain
\begin{align}\label{eq:bar_size}
L_t \leq C\log^{7/2}N\,e^{-c\gamma(t-\tau)}+C\Big(\gamma\lambda\sqrt{M^{\info}}+\sqrt{\frac{\gamma}{\beta}}\Big)\sum_{j=0}^{\infty}e^{-c\gamma j} \leq C\log^{7/2}N,\qquad t\geq\tau.
\end{align}
Plugging \eqref{eq:bar_size} into Lemma \ref{lem:aux_reduction} completes the proof.
\end{proof}

We now turn to the comparison between the original dynamic $\btheta^t$ of \eqref{eq:dynamic_split} and auxiliary dynamic $\btheta^{t,\info}$ of \eqref{eq:bar_theta_def}. We first present two preliminary results in Lemmas \ref{lem:outlier} and \ref{lem:leading_projection}, and then state the main quantitative estimate in Lemma \ref{lem:phaseIII_vector_tracking}.

\begin{lemma}\label{lem:outlier}
With probability $1-O(N^{-10})$, the eigenvalues of $\Y$ satisfy
\begin{align}
\label{eq:outlier_eigenvalue_bounds}
\lambda_1(\Y) =  \tilde\lambda + O_\eps\big(N^{-1/2+\eps}\big),\qquad \lambda_2(\Y)\leq r_N = 2 + N^{-1/2}.
\end{align}
Moreover, with the same probability, the unit eigenvector $\v_N$ of $\Y$ associated with $\lambda_1(\Y)$, oriented so that $\iprod{\btheta^\star}{\v_N}>0$, satisfies
\begin{align}\label{eq:outlier_bounds}
\Bigpnorm{\v_N-\sqrt{\frac{\lambda^2-1}{N}}\,(\tilde\lambda\I-\W)^{-1}\btheta^\star}{} \leq C_\eps N^{-1/2+\eps}.
\end{align}
\end{lemma}
\begin{proof}
See Appendix \ref{subsec:proof_rmt}.
\end{proof}

\begin{lemma}\label{lem:leading_projection}
There exists a constant $c>0$, independent of $N$, such that with probability $1-O(N^{-10})$,
\begin{align}\label{eq:leading_projection}
\frac{\big|\iprod{\v_N}{\btheta^{t,\info}}\big|}{\sqrt N}\geq c \qquad \text{for all }\tau_{\wk}\leq t\leq N^{10}.
\end{align}
\end{lemma}
\begin{proof}
See Appendix \ref{subsec:proof_leading_projection}.
\end{proof}

The following lemma is the second main estimate of this subsection.

\begin{lemma}\label{lem:phaseIII_vector_tracking}
With probability $1-O(N^{-10})$,
\begin{align}\label{eq:phaseIII_vector_tracking}
\sup_{\tau_{\wk}\leq t\leq N^{10}}\frac{\pnorm{\btheta^t-\btheta^{t,\info}}{}}{\sqrt N}\leq C_\eps N^{-1/2+\eps}\log^8N.
\end{align}
\end{lemma}
\begin{proof}
Subtracting $\btheta^{t,\info}$ in \eqref{eq:bar_theta_def} from $\btheta^t$ in \eqref{eq:dynamic_split}, and applying the identity
\begin{align*}
m_{N,t}-m_t^{\info} &= \frac{1}{N}\pnorm{\btheta^t - \btheta^{t,\info} + \btheta^{t,\info}}{}^2 - m_t^{\info}\\
&= m_{N,t}^{\info}-m_t^{\info}+\frac{2}{N}\iprod{\btheta^t}{\btheta^t-\btheta^{t,\info}}-\frac{\pnorm{\btheta^t-\btheta^{t,\info}}{}^2}{N},
\end{align*}
we have
\begin{align}\label{eq:phaseIII_difference_update}
\frac{\btheta^{t+1}-\btheta^{t+1,\info}}{\sqrt N}
&=\Big(\I+\gamma(\Y-m_t^{\info}\I)-\frac{2\gamma}{N}\btheta^t\btheta^{t\top}\Big)\frac{\btheta^t-\btheta^{t,\info}}{\sqrt N} \notag\\
&\quad-\gamma\Big(m_{N,t}^{\info}-m_t^{\info}-\frac{\pnorm{\btheta^t-\btheta^{t,\info}}{}^2}{N}\Big)\frac{\btheta^t}{\sqrt N} + \gamma\lambda(\rho_{N,t}^{\info} -\rho_t^{\info})\frac{\btheta^\star}{\sqrt N}.
\end{align}

Next we use induction to show that for some sufficiently small $\delta > 0$, 
\begin{align}\label{eq:info_induction_hypo}
\frac{1}{\sqrt N}\pnorm{\btheta^s - \btheta^{s,\info}}{} \leq \delta, \quad \tau_{\wk} \leq s\leq N^{10}, 
\end{align}
where the base case $s = \tau_{\wk}$ holds since $\btheta^{\tau_{\wk}} = \btheta^{\tau_{\wk},\info}$. Suppose that (\ref{eq:info_induction_hypo}) holds for all $\tau_{\wk}\leq s\leq t$, for some $\tau_{\wk}\leq t< N^{10}$. For small enough $\delta > 0$, Lemmas \ref{lem:bar_concentration} and \ref{lem:leading_projection} imply
\begin{align*}
\frac{\pnorm{\btheta^t}{}}{\sqrt N}\leq C,\qquad \frac{\big|\iprod{\v_N}{\btheta^t}\big|}{\sqrt N}\geq \frac{c}{2} > 0,
\end{align*}
where $\v_N$ is the leading eigenvector of $\Y$ as given by Lemma \ref{lem:outlier}. Since the same lemma gives $\lambda_1(\Y)-\lambda_2(\Y)\geq c>0$, by decomposing each test vector along the direction of $\v_N$ and its orthogonal complement, it follows that
\begin{align*}
\big(\lambda_1(\Y)\I - \Y\big) + \frac{2}{N}\btheta^t\btheta^{t\top}\succeq c'\I.
\end{align*}
Using $\lambda_1(\Y) = \tilde\lambda+O_\eps(N^{-1/2+\eps})$, we therefore obtain for sufficiently large $N$ that
\begin{align*}
0 &\preceq\I+\gamma(\Y-m_t^{\info}\I)-\frac{2\gamma}{N}\btheta^t\btheta^{t\top}\\
&= \big(1 + \gamma (\lambda_1(\Y) - m_t^{\info})\big)\I - \gamma\Big(\lambda_1(\Y)\I - \Y + \frac{2}{N}\btheta^t\btheta^{t\top}\Big)  \\
&\preceq \big(1+\gamma(\tilde\lambda-m_t^{\info})-c''\gamma\big)\I,
\end{align*}
where the positive semidefiniteness in the first line holds for sufficiently small fixed $\gamma$, because $\pnorm{\Y}{\op}$, $m_t^{\info}$, and $\pnorm{\btheta^t}{}^2/N$ are uniformly bounded.

Taking the norm on both sides of \eqref{eq:phaseIII_difference_update}, and applying Lemma \ref{lem:bar_concentration}, we have
\begin{align}\label{eq:phaseIII_comparison_step}
\notag\frac{\pnorm{\btheta^{t+1}-\btheta^{t+1,\info}}{}}{\sqrt N} &\leq \big(1+\gamma(\tilde\lambda-m_t^{\info})-c''\gamma\big)\frac{\pnorm{\btheta^t-\btheta^{t,\info}}{}}{\sqrt N} + C_\eps\gamma N^{-1/2+\eps}\log^8N+C\gamma\frac{\pnorm{\btheta^t-\btheta^{t,\info}}{}^2}{N}\\
&\leq\big(1+\gamma(\tilde\lambda-m_t^{\info})-c'''\gamma\big)\frac{\pnorm{\btheta^t-\btheta^{t,\info}}{}}{\sqrt N}+C_\eps\gamma N^{-1/2+\eps}\log^8N,
\end{align}
where the second step applies the induction hypothesis (\ref{eq:info_induction_hypo}) at time $t$. Since (\ref{eq:info_induction_hypo}) holds at all times $\tau_{\wk}\leq s\leq t$, the same argument shows that \eqref{eq:phaseIII_comparison_step} holds with $t$ replaced by any such $s$. Next, we note that $P^{\info}_{t,s}(\tilde\lambda) \leq C$ for $\tau_{\wk} \leq s < t$ by Proposition \ref{lem:coercive}(iii). Moreover, for sufficiently small $\gamma$, boundedness of $m_t^{\info}$ gives $1+\gamma(\tilde\lambda-m_t^{\info})\in[1/2,2]$. Consequently,
\begin{align*}
\prod_{u=s+1}^{t-1}\big(1+\gamma(\tilde\lambda-m_u^{\info})-c'''\gamma\big)
&\leq P^{\info}_{t,s}(\tilde\lambda)\big(1-c'''\gamma/2\big)^{t-s-1} \leq C\big(1-c'''\gamma/2\big)^{t-s-1}.
\end{align*}
Starting from $\btheta^{\tau_{\wk}}=\btheta^{\tau_{\wk},\info}$ and iterating \eqref{eq:phaseIII_comparison_step}, we obtain
\begin{align*}
\frac{\pnorm{\btheta^{t+1}-\btheta^{t+1,\info}}{}}{\sqrt N}
\leq C_\eps\gamma N^{-1/2+\eps}\log^8N\sum_{s=\tau_{\wk}}^t\big(1-c'''\gamma/2\big)^{t-s}
\leq C_\eps N^{-1/2+\eps}\log^8N.
\end{align*}
For sufficiently large $N$ the right side is at most $\delta$, which proves (\ref{eq:info_induction_hypo}) and the desired claim at time $t+1$.
\end{proof}

\subsection{Proof of Proposition \ref{prop:phase_3_main}}\label{subsec:phase_III_proof}
\begin{proof}
Recall that $\tau=\tau_{\wk}$ and we work on the branch $\rho_{N,\tau}>0$ from \eqref{eq:positive_sign}. We work on the intersection of the events of Lemmas \ref{lem:handoff}, \ref{lem:bar_concentration} and \ref{lem:phaseIII_vector_tracking}, which has probability $1-O(N^{-10})$, and all estimates below hold uniformly over $\tau\leq t\leq N^{10}$. By Lemma \ref{lem:handoff}(ii), Proposition \ref{lem:coercive} applies from time $\tau$ onward with $\sigma=1$.

We first show that the empirical overlap and second moment are close to their informative counterparts, i.e., 
\begin{align}\label{eq:phase_3_tracking}
|\rho_{N,t}-\rho_t^{\info}|+|m_{N,t}-m_t^{\info}|\leq C_\eps N^{-1/2+\eps}\log^8N.
\end{align}
We have $m_t^{\info}\leq M^{\info}$ by Proposition \ref{lem:coercive}(i), so \eqref{eq:bar_concentration} gives $\pnorm{\btheta^{t,\info}}{}^2/N=m_{N,t}^{\info}\leq M^{\info}+1$, and then \eqref{eq:phaseIII_vector_tracking} gives $\pnorm{\btheta^t}{}/\sqrt N\leq C$. By the definitions \eqref{eq:bar_scalars}, $\pnorm{\btheta^\star}{}=\sqrt N$ and Cauchy--Schwarz,
\begin{align*}
|\rho_{N,t}-\rho_{N,t}^{\info}|\leq\frac{\pnorm{\btheta^t-\btheta^{t,\info}}{}}{\sqrt N},\qquad
|m_{N,t}-m_{N,t}^{\info}|\leq\frac{\pnorm{\btheta^t}{}+\pnorm{\btheta^{t,\info}}{}}{\sqrt N}\cdot\frac{\pnorm{\btheta^t-\btheta^{t,\info}}{}}{\sqrt N},
\end{align*}
and both are at most $C_\eps N^{-1/2+\eps}\log^8N$ by \eqref{eq:phaseIII_vector_tracking}. Combining this with \eqref{eq:bar_concentration} proves \eqref{eq:phase_3_tracking}.

Next, Proposition \ref{lem:coercive}(ii) with $\sigma=1$ gives $|\rho_t^{\info}-\rho_\star|+|m_t^{\info}-\tilde\lambda|\leq Ce^{-c\gamma(t-\tau)}$. Since $\rho_\star>0$, we have $\big||\rho_{N,t}|-\rho_\star\big|\leq|\rho_{N,t}-\rho_\star|$, and therefore by \eqref{eq:phase_3_tracking},
\begin{align*}
\Big||\rho_{N,t}|-\rho_\star\Big|+|m_{N,t}-\tilde\lambda|
&\leq|\rho_{N,t}-\rho_t^{\info}|+|m_{N,t}-m_t^{\info}|+|\rho_t^{\info}-\rho_\star|+|m_t^{\info}-\tilde\lambda|\\
&\leq Ce^{-c\gamma(t-\tau)}+C_\eps N^{-1/2+\eps}\log^8N,
\end{align*}
which is \eqref{eq:phase_3_convergence}.
\end{proof}

\subsection{Proof of Theorem \ref{thm:main}}\label{subsec:proof_main}
\begin{proof}
Let $\gamma_0=\gamma_0(\lambda)$ be as stated at the beginning of Section \ref{sec:phase_I}. Fix $0<\gamma\leq\gamma_0$ and $\beta>\beta_c(\gamma,\lambda)$, and let $c_{\wk}=c_{\wk}(\lambda,\beta,\gamma)$ be as in Proposition \ref{prop:phase_2_escape}. The weak recovery claim is Proposition \ref{prop:phase_2_escape}.

For the long-time recovery claim, fix $0<\eps<1/20$ and consider the event that \eqref{eq:phase_3_convergence} fails for some $\tau_{\wk}\leq t\leq N^{10}$. By Proposition \ref{prop:phase_3_main}, the intersection of this event with $\{\rho_{N,\tau_{\wk}}>0\}$ has probability $O(N^{-10})$, and the same bound applies to its intersection with $\{\rho_{N,\tau_{\wk}}<0\}$ as explained before \eqref{eq:positive_sign}. Finally, $\tau_{\wk}<\infty$ with probability $1-O(N^{-10})$ by Proposition \ref{prop:phase_2_escape}, in which case $|\rho_{N,\tau_{\wk}}|\geq c_{\wk}>0$ by \eqref{eq:weak_recover_def}. A union bound completes the proof.
\end{proof}

\appendix

\section{Auxiliary proofs}\label{sec:auxiliary_proof}

\subsection{Proof of Lemma \ref{lem:null_spectral}}\label{subsec:null_spec_proof}

\begin{proof}
(i) Telescoping the product gives
\begin{align*}
P^{\rand}_{t,s}(x)-P^{\rand}_{t,s}(y) &=\gamma(x-y)\sum_{\ell=s+1}^{t-1}\prod_{r=s+1}^{\ell-1}\big(1+\gamma(y-m_r^{\rand})\big)\prod_{r=\ell+1}^{t-1}\big(1+\gamma(x-m_r^{\rand})\big)\\
&=\gamma(x-y)\sum_{\ell=s+1}^{t-1}P^{\rand}_{t,\ell}(x)P^{\rand}_{\ell,s}(y),
\end{align*}
which proves \eqref{eq:ibp1} for $x\neq y$ and, by continuity, for $x=y$.

\noindent (ii) We claim the following semicircle identity:
for any polynomial $p$,
\begin{align}\label{eq:ibp2}
\int xp(x)\mu_{\smc}(\d x) = \iint \frac{p(x)-p(y)}{x-y}\mu_{\smc}(\d x)\mu_{\smc}(\d y),
\end{align}
which we prove at the end. Applying \eqref{eq:ibp2} with $p=P^{\rand}_{t,s}$ and then \eqref{eq:ibp1}, we obtain, for every $0\leq s<t$,
\begin{align}\label{eq:xP_product}
\int xP^{\rand}_{t,s}(x)\mu_{\smc}(\d x) &=\iint\frac{P^{\rand}_{t,s}(x)-P^{\rand}_{t,s}(y)}{x-y}\mu_{\smc}(\d x)\mu_{\smc}(\d y)\notag\\
&=\gamma\sum_{\ell=s+1}^{t-1}\Big(\int P^{\rand}_{t,\ell}(x)\mu_{\smc}(\d x)\Big)\Big(\int P^{\rand}_{\ell,s}(y)\mu_{\smc}(\d y)\Big).
\end{align}
Multiplying \eqref{eq:xP_product} by $\gamma$ and applying \eqref{eq:R_rand_spectral} proves (ii).

Finally, we prove \eqref{eq:ibp2}. Let $m_k(\mu_{\smc}):=\int x^k\mu_{\smc}(\d x)$. By linearity it suffices to take $p(x)=x^k$ with $k\geq0$. Since $\frac{x^k-y^k}{x-y}=\sum_{j=0}^{k-1}x^{k-1-j}y^j$, the identity \eqref{eq:ibp2} for this $p$ reads
\begin{align}\label{eq:sc_moment}
m_{k+1}(\mu_{\smc})=\sum_{j=0}^{k-1}m_{k-1-j}(\mu_{\smc})\,m_j(\mu_{\smc}),\qquad k\geq0.
\end{align}
For $z>2$, expanding $(z-x)^{-1}$ as a geometric series gives $S(z)=\sum_{k\geq0}m_k(\mu_{\smc})z^{-k-1}$, and the explicit formula $S(z)=(z-\sqrt{z^2-4})/2$ gives $zS(z)=1+S(z)^2$. Both sides of the latter are convergent power series in $1/z$, and comparing the coefficients of $z^{-(k+1)}$ gives \eqref{eq:sc_moment}.
\end{proof}

\subsection{Proof of Lemma \ref{lem:products}}\label{subsec:proof_products}
\begin{proof}
We first record two preliminary facts. By Lemma \ref{lem:threshold}, $0\leq m_r^{\rand}\leq m_\star^{\rand}<\tilde\lambda$ for every $r\geq0$. For sufficiently small $\gamma$, we therefore have
\begin{align}\label{eq:factor_bounds}
1+\gamma(x-m_r^{\rand})\geq\frac12\quad\text{for }x\in[-3,3], \qquad \frac12\leq1+\gamma(2-m_r^{\rand})\leq2.
\end{align}
Next, we claim that, for $\ell\in\{1,2\}$ and $-1\leq s<t$,
\begin{align}\label{eq:P_average}
c\big(1+\gamma(t-s-1)\big)^{-3/2} \leq\int\bigg(\frac{P^{\rand}_{t,s}(x)}{P^{\rand}_{t,s}(2)}\bigg)^\ell\mu_{\smc}(\d x) \leq C\big(1+\gamma(t-s-1)\big)^{-3/2}.
\end{align}
To prove this, write
\begin{align*}
\frac{P^{\rand}_{t,s}(x)}{P^{\rand}_{t,s}(2)} = \prod_{r=s+1}^{t-1}\bigg(1-\frac{\gamma(2-x)}{1+\gamma(2-m_r^{\rand})}\bigg).
\end{align*}
For the upper bound, \eqref{eq:factor_bounds} shows that each factor lies in $(0,1]$ for $x\in[-2,2]$, and $\log(1-u)\leq-u$ shows that it is at most $e^{-\gamma(2-x)/2}$. Since the semicircle density is at most $\pi^{-1}\sqrt{2-x}$,
\begin{align*}
\int\bigg(\frac{P^{\rand}_{t,s}(x)}{P^{\rand}_{t,s}(2)}\bigg)^\ell\mu_{\smc}(\d x) &\leq\int_{-2}^2e^{-\ell\gamma(t-s-1)(2-x)/2}\mu_{\smc}(\d x)\\
&\leq\frac1\pi\int_0^4e^{-\ell\gamma(t-s-1)y/2}\sqrt y\d y \leq C\big(1+\gamma(t-s-1)\big)^{-3/2}.
\end{align*}
For the lower bound, we restrict to the interval
\begin{align*}
2-\frac{1}{4\big(1+\gamma(t-s-1)\big)}\leq x\leq2,
\end{align*}
on which \eqref{eq:factor_bounds} gives
\begin{align*}
\sum_{r=s+1}^{t-1}\frac{\gamma(2-x)}{1+\gamma(2-m_r^{\rand})} \leq\frac{\gamma(t-s-1)}{2\big(1+\gamma(t-s-1)\big)} \leq \frac12.
\end{align*}
Using $\prod_r(1-u_r)\geq1-\sum_r u_r$ for non-negative $u_r$ with $\sum_r u_r\leq1$, we conclude that $P^{\rand}_{t,s}(x)/P^{\rand}_{t,s}(2) \geq 1/2$ on this interval. Since the semicircle mass of this interval is at least $c\big(1+\gamma(t-s-1)\big)^{-3/2}$, we have \eqref{eq:P_average}.

\medskip
\noindent\textbf{Proof of (i).} By \eqref{eq:factor_bounds} and $r_N\leq3$, each factor of $P^{\rand}_{t,s}$ is positive and increasing on $[-r_N,r_N]$. Hence $P^{\rand}_{t,s}$ is positive and non-decreasing on this interval, and its maximum there is $P^{\rand}_{t,s}(r_N)$. We first bound $P^{\rand}_{t,s}(2)$. Integrating the identity \eqref{eq:v_explicit} against $\mu_{\smc}$ and using \eqref{eq:m_star_null}, we get
\begin{align*}
\int P^{\rand}_{t,-1}(x)^2\mu_{\smc}(\d x) + \frac{\gamma}{\beta}\sum_{s=0}^{t-1}\int P^{\rand}_{t,s}(x)^2\mu_{\smc}(\d x) = m_t^{\rand} \leq m_\star^{\rand}.
\end{align*}
Every summand is non-negative, so $\int P^{\rand}_{t,s}(x)^2\mu_{\smc}(\d x) \leq Cm_\star^{\rand}$ for $-1 \leq s < t$. Applying the lower bound in \eqref{eq:P_average} with $\ell=2$, we then have
\begin{align}\label{eq:P_at_two}
P^{\rand}_{t,s}(2)\leq C\big(1+\gamma(t-s-1)\big)^{3/4},\qquad -1\leq s<t.
\end{align}
Finally, by \eqref{eq:factor_bounds} and $1+u\leq e^u$, we have for $t\leq\log^2N$ that
\begin{align*}
P^{\rand}_{t,s}(r_N) =P^{\rand}_{t,s}(2)\prod_{r=s+1}^{t-1}\bigg(1+\frac{\gamma(r_N-2)}{1+\gamma(2-m_r^{\rand})}\bigg) \leq P^{\rand}_{t,s}(2)e^{2\gamma(r_N-2)(t-s-1)} \leq e^2P^{\rand}_{t,s}(2),
\end{align*}
where the last step uses $\gamma(r_N-2)\log^2N=\gamma N^{-1/2}\log^2N\leq1$ for sufficiently large $N$. Together with \eqref{eq:P_at_two}, this proves \eqref{eq:P_sharp}.

\medskip
\noindent\textbf{Proof of (ii).} For every $0\leq s<t$,
\begin{align*}
R^{\rand}(t,s) &\overset{(a)}{=}\gamma\int P^{\rand}_{t,s}(x)\mu_{\smc}(\d x) = \gamma P^{\rand}_{t,s}(2)\int\frac{P^{\rand}_{t,s}(x)}{P^{\rand}_{t,s}(2)}\mu_{\smc}(\d x)\\
&\overset{(b)}{\leq}C\gamma P^{\rand}_{t,s}(2)\big(1+\gamma(t-s-1)\big)^{-3/2} \overset{(c)}{\leq}C\gamma\big(1+\gamma(t-s-1)\big)^{-3/4}.
\end{align*}
Here (a) is \eqref{eq:R_rand_spectral}, (b) is the upper bound in \eqref{eq:P_average} with $\ell=1$, and (c) is \eqref{eq:P_at_two}. Moreover, $R^{\rand}(t,s)\geq0$ by (a), since $P^{\rand}_{t,s}$ is positive on $[-2,2]$ by \eqref{eq:factor_bounds}. This gives the first bound in \eqref{eq:R_sums}. For the second, we use the elementary bound
\begin{align}\label{eq:power_sums}
\gamma\sum_{j=0}^{t-1}(1+\gamma j)^{a}\leq C(1+\gamma t)^{a+1},\qquad a\in\{-3/4,\,3/4,\,3/2\},
\end{align}
which follows by comparing the sum with $\int_0^t\gamma(1+\gamma u)^a\,\d u$. Summing the preceding bound on $R^{\rand}(t,s)$ over $0\leq s<t$ and applying \eqref{eq:power_sums} with $a=-3/4$ gives the second bound in \eqref{eq:R_sums}.

\medskip
\noindent\textbf{Proof of (iii).} By \eqref{eq:P_sharp} and \eqref{eq:power_sums} with $a=3/4$, for $t\leq\log^2N$,
\begin{align*}
\gamma\sum_{s=0}^{t-1}P^{\rand}_{t,s}(r_N)
\leq C\gamma\sum_{s=0}^{t-1}\big(1+\gamma(t-s-1)\big)^{3/4}
\leq C(1+\gamma t)^{7/4}
\leq C\log^{7/2}N,
\end{align*}
which proves \eqref{eq:null_product_sum}.

\medskip
\noindent\textbf{Proof of (iv).} By part (i), each $(P^{\rand}_{t,s})^2$ is non-decreasing on $[-r_N,r_N]$, so by \eqref{eq:v_explicit}, $v_t^{\rand}$ attains its maximum over this interval at $r_N$. By \eqref{eq:P_sharp} and \eqref{eq:power_sums} with $a=3/2$, for $t\leq\log^2N$,
\begin{align*}
\max_{|x|\leq r_N}v_t^{\rand}(x)
&=P^{\rand}_{t,-1}(r_N)^2+\frac{\gamma}{\beta}\sum_{s=0}^{t-1}P^{\rand}_{t,s}(r_N)^2\\
&\leq C(1+\gamma t)^{3/2}+C\gamma\sum_{s=0}^{t-1}\big(1+\gamma(t-s-1)\big)^{3/2}\\
&\leq C(1+\gamma t)^{5/2}
\leq C\log^5N,
\end{align*}
which proves \eqref{eq:null_variance_bound}.
\end{proof}

\subsection{Proof of Lemma \ref{lem:m_rough_bound}}\label{subsec:proof_rough_bound}
\begin{proof}
Choose $M:=\max\big\{4(\lambda+4),32(\lambda^2+1)\big\}$, so that $M \geq 16/\beta$ by $\beta>\beta_c(\gamma,\lambda) > 1/[2(\lambda^2+1)]$. Let $\cF_t:=\sigma(\Y,\btheta^0,\b^0,\ldots,\b^{t-1})$ and $\v^t:=\big(\I+\gamma(\Y-m_{N,t}\I)\big)\btheta^t$. Then
\begin{align*}
m_{N,t+1}=\frac{\pnorm{\v^t}{}^2}{N}+\frac{2}{N}\sqrt{\frac{\gamma}{\beta}}\iprod{\v^t}{\b^t} + \frac{\gamma}{\beta N}\pnorm{\b^t}{}^2.
\end{align*}
Conditional on $\cF_t$, the inner product $\iprod{\v^t}{\b^t}$ is Gaussian with variance $\pnorm{\v^t}{}^2$. Standard Gaussian concentration and a union bound give, with probability $1-O(N^{-10})$,
\begin{align*}
\big|\iprod{\v^t}{\b^t}\big|\leq C\pnorm{\v^t}{}\sqrt{\log N},\qquad \frac{\pnorm{\b^t}{}^2}{N}\leq1+C\sqrt{\frac{\log N}{N}},\qquad 0\leq t<\log^2N.
\end{align*}
We work on the intersection of this event and $\cE_{\rm sp}$. On $\cE_{\rm sp}$, $\pnorm{\Y}{\op} \leq \lambda + 3$. Whenever $m_{N,t}\leq M$, the matrix $\I+\gamma(\Y-m_{N,t}\I)$ is positive semidefinite for sufficiently small $\gamma$, and hence
\begin{align*}
\frac{\pnorm{\v^t}{}}{\sqrt N}\leq\big(1+\gamma(\lambda+3-m_{N,t})\big)\sqrt{m_{N,t}}.
\end{align*}
Consequently, we have
\begin{align*}
m_{N,t+1}\leq\big(1+\gamma(\lambda+3-m_{N,t})\big)^2m_{N,t} + \frac{\gamma}{\beta} + C\sqrt{\frac{\log N}{N}}.
\end{align*}
For sufficiently small $\gamma$, the map $u\mapsto u\big(1+\gamma(\lambda+3-u)\big)^2$ is increasing on $[0,M]$. Since $M\geq16/\beta$, for sufficiently large $N$ the last two terms are at most $\gamma M/2$. Since $M-\lambda-3\geq1$ and $0\leq\gamma(M-\lambda-3)\leq1$, we obtain
\begin{align*}
m_{N,t+1}\leq M\big(1-\gamma(M-\lambda-3)\big)^2+\frac{\gamma M}{2}\leq M-\frac{\gamma M}{2}\leq M.
\end{align*}
Finally, $m_{N,0}=\pnorm{\btheta^0}{}^2/N\leq2\leq M$ with probability $1-O(N^{-10})$. Induction from $m_{N,0}\leq M$ proves the claim.
\end{proof}

\subsection{Proof of Lemma \ref{lem:m_null_concentration}}\label{subsec:proof_m_null_concentration}
\begin{proof}
We work on $\cE_{\mathrm{sp}}$ of (\ref{eq:spectral_event}). By the decomposition $\btheta^{t,\rand}=\tilde\btheta^{t,\rand}+\h^t$ in \eqref{eq:theta_null_decomposition}, expanding the square gives
\begin{align*}
m_{N,t}^{\rand}-m_t^{\rand}
=\underbrace{\frac{\pnorm{\tilde\btheta^{t,\rand}}{}^2}{N}-m_t^{\rand}}_{(I)}
+\underbrace{\frac{2}{N}\iprod{\tilde\btheta^{t,\rand}}{\h^t}}_{(\II)}
+\underbrace{\frac{\pnorm{\h^t}{}^2}{N}}_{(\III)}.
\end{align*}
We bound the three terms in turn. Recall that, conditional on $\W$, we have $\tilde\btheta^{t,\rand}\mid\W\sim\N\big(0,v_t^{\rand}(\W)\big)$, with $\pnorm{v_t^{\rand}(\W)}{\mathrm{op}}\leq C\log^5N$ by \eqref{eq:null_variance_bound}.

\medskip
\noindent\textbf{Bound of $(I)$.} We compare $\pnorm{\tilde\btheta^{t,\rand}}{}^2/N$ first with $\operatorname{Tr}v_t^{\rand}(\W)/N$, and then with $m_t^{\rand}$. By the Hanson--Wright inequality \cite[Theorem 6.2.1]{vershynin2018high}, applied conditionally on $\W$ to the matrix $v_t^{\rand}(\W)$, and a union bound over $t\leq\log^2N$,
\begin{align*}
\bigg|\frac{\pnorm{\tilde\btheta^{t,\rand}}{}^2}{N}-\frac{\operatorname{Tr}v_t^{\rand}(\W)}{N}\bigg| \leq C\pnorm{v_t^{\rand}(\W)}{\op}\Big(\sqrt{\frac{\log N}{N}}+\frac{\log N}{N}\Big) \leq \frac{C\log^{11/2}N}{\sqrt N}.
\end{align*}
Next, by \eqref{eq:factor_bounds}, each factor of $P^{\rand}_{t,s}$ is at least $1/2$ on $[-r_N,r_N]$. Differentiating the formula for $v_t^{\rand}$ in \eqref{eq:v_explicit} consequently gives
\begin{align*}
0\leq (v_t^{\rand})'(x)\leq 4\gamma t\,v_t^{\rand}(x)\leq C\log^7N,\qquad |x|\leq r_N.
\end{align*}
Since $m_t^{\rand}=\int v_t^{\rand}(x)\mu_{\smc}(\d x)$, the spectral-measure bound in \eqref{eq:spectral_event} implies
\begin{align*}
\bigg|\frac{\operatorname{Tr}v_t^{\rand}(\W)}{N}-m_t^{\rand}\bigg| \leq \sup_{|x|\leq r_N}|(v_t^{\rand})'(x)|\cdot W_1(\mu_N,\mu_{\smc}) \leq C_\eps N^{-1+\eps}\log^7 N.
\end{align*}
Combining these two estimates, we have for sufficiently large $N$ that
\begin{align}\label{eq:free_null_norm}
|(I)| = \bigg|\frac{\pnorm{\tilde\btheta^{t,\rand}}{}^2}{N}-m_t^{\rand}\bigg|
\leq \frac{C\log^{11/2}N}{\sqrt N}.
\end{align}

\medskip
\noindent\textbf{Bound of $(\II)$.} By the definition of $\h^t$ in \eqref{eq:theta_null_decomposition},
\begin{align*}
(\II)=2\gamma\lambda\sum_{s=0}^{t-1}\rho_{N,s}\cdot\frac{1}{N}\iprod{P^{\rand}_{t,s}(\W)\btheta^\star}{\tilde\btheta^{t,\rand}}.
\end{align*}
For $0\leq s<t$, conditional on $\W$, the term $N^{-1}\iprod{P^{\rand}_{t,s}(\W)\btheta^\star}{\tilde\btheta^{t,\rand}}$ is centered Gaussian with variance at most
\begin{align*}
\frac{\pnorm{v_t^{\rand}(\W)}{\op}}{N^2}\pnorm{P^{\rand}_{t,s}(\W)\btheta^\star}{}^2 \leq \frac{C\log^5 N}{N}P^{\rand}_{t,s}(r_N)^2,
\end{align*}
where we used \eqref{eq:P_sharp} and $\pnorm{\btheta^\star}{}^2=N$. Hence Gaussian tail bounds and a union bound over $s<t\leq\log^2N$ give, with additional failure probability $O(N^{-10})$,
\begin{align}\label{eq:free_null_projection}
\frac{1}{N}\Big|\iprod{P^{\rand}_{t,s}(\W)\btheta^\star}{\tilde\btheta^{t,\rand}}\Big| \leq \frac{C\log^3N}{\sqrt N}P^{\rand}_{t,s}(r_N).
\end{align}
Consequently,
\begin{align*}
|(\II)| \leq \frac{C\log^3N}{\sqrt N}\cdot\gamma\sum_{s=0}^{t-1}P^{\rand}_{t,s}(r_N)|\rho_{N,s}| \leq C\Big(\gamma\sum_{s=0}^{t-1}P^{\rand}_{t,s}(r_N)|\rho_{N,s}|\Big)^2+\frac{C\log^6N}{N},
\end{align*}
where the last step uses $2ab\leq a^2+b^2$.

\medskip
\noindent\textbf{Bound of $(\III)$.} By the definition \eqref{eq:theta_null_decomposition} and \eqref{eq:P_sharp}, we have $\pnorm{\h^t}{}/\sqrt N \leq \gamma\lambda\sum_{s=0}^{t-1}P^{\rand}_{t,s}(r_N)|\rho_{N,s}|$, and hence
\begin{align*}
(\III)\leq\lambda^2\Big(\gamma\sum_{s=0}^{t-1}P^{\rand}_{t,s}(r_N)|\rho_{N,s}|\Big)^2.
\end{align*}
Combining the bounds of $(I)$, $(\II)$ and $(\III)$ gives
\begin{align}\label{eq:aux_moment_general}
\big|m_{N,t}^{\rand}-m_t^{\rand}\big|
\leq C\Big(\gamma\sum_{s=0}^{t-1}P^{\rand}_{t,s}(r_N)|\rho_{N,s}|\Big)^2+\frac{C\log^7N}{\sqrt N}.
\end{align}

It remains to remove the overlaps before $\tau_I$ from the sum. The definition of $\tau_I$ gives $|\rho_{N,s}|<N^{-1/4}$ for every $0<s<\tau_I$. The same bound holds for $s=0$ with probability $1-O(N^{-10})$, since $\rho_{N,0}\sim\N(0,1/N)$. Hence, \eqref{eq:null_product_sum} yields
\begin{align*}
\gamma\sum_{s=0}^{(\tau_I\wedge t)-1}P^{\rand}_{t,s}(r_N)|\rho_{N,s}|
\leq N^{-1/4}\gamma\sum_{s=0}^{t-1}P^{\rand}_{t,s}(r_N)
\leq \frac{C\log^{7/2}N}{N^{1/4}}.
\end{align*}
Splitting the sum in \eqref{eq:aux_moment_general} at $\tau_I\wedge t$ and using $(a+b)^2\leq2a^2+2b^2$ proves \eqref{eq:aux_moment}. 
\end{proof}

\subsection{Proof of Lemma \ref{lem:spec_concentration}}\label{subsec:proof_spec_concentration}
\begin{proof}
Let $\mathcal U:=\{\btheta^\star,\btheta^0\}\cup\{\b^r:0\leq r<N^{10}\}$. We first establish two preliminary bounds, and then prove \eqref{eq:monotone_gram} and \eqref{eq:xi_bound}.

First note that Gaussian concentration and a union bound over the $O(N^{20})$ pairs give, with probability $1-O(N^{-10})$,
\begin{align}\label{eq:input_gram}
\max_{\u,\v\in\mathcal U} \Big|\frac{\u^\top\v}{N}-\bm{1}_{\{\u=\v\}}\Big| \leq C\sqrt{\frac{\log N}{N}}.
\end{align}
We denote this event by $\cE_1$, on which $\pnorm{\u}{}^2\leq 2N$ for every $\u\in\mathcal U$. Next, let $\mathcal X$ be the set of nonzero vectors of the form $\u+\v$ or $\u-\v$ with $\u,\v\in\mathcal U$, so that $|\mathcal X|=O(N^{20})$. Conditioning on the vectors in $\mathcal U$, which are independent of $\W$, we apply \eqref{eq:wigner_signal_cdf} in Lemma \ref{lem:wigner_spectral_cdfs} with $D=40$ to each normalized vector $\sqrt N\,\x/\pnorm{\x}{}$ for $\x\in\mathcal X$. A union bound over $\mathcal X$ yields, with conditional (and hence unconditional) probability $1-O(N^{-20})$, that $\pnorm{\W}{\op}\leq r_N$ and
\begin{align}\label{eq:projection_quadratic}
\Big|\x^\top\mathbf 1_{[a,\infty)}(\W)\x -\pnorm{\x}{}^2\mu_{\smc}([a,\infty))\Big| \leq C_\eps N^{-1/2+\eps}\pnorm{\x}{}^2 \qquad\text{for all }\x\in\mathcal X\text{ and }a\in\R.
\end{align}
We denote this event by $\cE_2$. From now on we work on $\cE_1\cap\cE_2$, which has probability $1-O(N^{-10})$.

\medskip
\noindent\textbf{Proof of \eqref{eq:monotone_gram}.} Let $f\in C^1([-r_N,r_N])$ be non-negative and non-decreasing. For every $y\in[-r_N,r_N]$,
\begin{align*}
f(y)=f(-r_N)+\int_{-r_N}^{r_N}f'(a)\mathbf 1_{\{y\geq a\}}\,\d a.
\end{align*}
On $\cE_2$ the eigenvalues of $\W$ lie in $[-r_N,r_N]$, and so does the support of $\mu_{\smc}$. Applying the identity to each eigenvalue of $\W$, and integrating it against $\mu_{\smc}$, gives for every $\x\in\mathcal X$,
\begin{align*}
\x^\top f(\W)\x &= f(-r_N)\pnorm{\x}{}^2+\int_{-r_N}^{r_N}f'(a)\,\x^\top\mathbf 1_{[a,\infty)}(\W)\x\,\d a,\\
\pnorm{\x}{}^2\int f\,\d\mu_{\smc} &= f(-r_N)\pnorm{\x}{}^2+\int_{-r_N}^{r_N}f'(a)\,\pnorm{\x}{}^2\mu_{\smc}([a,\infty))\,\d a.
\end{align*}
Taking the difference and applying \eqref{eq:projection_quadratic}, we have
\begin{align}\label{eq:monotone_quadratic}
\Big|\x^\top f(\W)\x-\pnorm{\x}{}^2\int f\,\d\mu_{\smc}\Big| \leq C_\eps N^{-1/2+\eps}\pnorm{\x}{}^2\int_{-r_N}^{r_N}f'(a)\,\d a \leq C_\eps N^{-1/2+\eps}\pnorm{\x}{}^2f(r_N),
\end{align}
where we apply $f'\geq 0$ and the last step uses $\int_{-r_N}^{r_N}f'(a)\,\d a=f(r_N)-f(-r_N)\leq f(r_N)$.

To extend to bilinear forms, note that since $f(\W)$ is symmetric, for each fixed $\u,\v\in\mathcal U$, we have
\begin{align*}
\u^\top f(\W)\v &= \frac14\Big[(\u+\v)^\top f(\W)(\u+\v)-(\u-\v)^\top f(\W)(\u-\v)\Big],\\
\u^\top\v &= \frac14\Big[\pnorm{\u+\v}{}^2-\pnorm{\u-\v}{}^2\Big].
\end{align*}
Applying \eqref{eq:monotone_quadratic} to $\x=\u+\v$ and to $\x=\u-\v$ (the bound is trivial if the vector is zero), we have
\begin{align*}
\bigg|\frac{\u^\top f(\W)\v}{N}-\frac{\u^\top\v}{N}\int f\,\d\mu_{\smc}\bigg| \leq \frac{C_\eps N^{-1/2+\eps}}{4N}\big(\pnorm{\u+\v}{}^2+\pnorm{\u-\v}{}^2\big)f(r_N) \leq 2C_\eps N^{-1/2+\eps}f(r_N),
\end{align*}
where the last step uses $\pnorm{\u+\v}{}^2+\pnorm{\u-\v}{}^2=2\pnorm{\u}{}^2+2\pnorm{\v}{}^2\leq8N$ on $\cE_1$. On the other hand, since $0\leq\int f\,\d\mu_{\smc}\leq f(r_N)$, \eqref{eq:input_gram} gives
\begin{align*}
\bigg|\frac{\u^\top\v}{N}-\bm{1}_{\{\u=\v\}}\bigg|\int f\,\d\mu_{\smc}\leq C\sqrt{\frac{\log N}{N}}\,f(r_N).
\end{align*}
Combining the last two displays proves \eqref{eq:monotone_gram} (note that the event $\cE_1\cap\cE_2$ does not depend on $f$, so \eqref{eq:monotone_gram} holds simultaneously for all such $f$).

\medskip
\noindent\textbf{Proof of \eqref{eq:xi_bound}.} Let $s<t\leq\log^2N$. By Lemma \ref{lem:products}(i), $P^{\rand}_{t,s}$ is positive and non-decreasing on $[-r_N,r_N]$. Taking $\u=\v=\btheta^\star$ and $f=P^{\rand}_{t,s}$ in \eqref{eq:monotone_gram} proves \eqref{eq:xi_bound} for $j=0$. For $j=1$, write
\begin{align*}
xP^{\rand}_{t,s}(x)=(x+r_N)P^{\rand}_{t,s}(x)-r_NP^{\rand}_{t,s}(x).
\end{align*}
Both functions on the right are non-negative and non-decreasing on $[-r_N,r_N]$, and at the point $r_N$ they take the values $2r_NP^{\rand}_{t,s}(r_N)$ and $r_NP^{\rand}_{t,s}(r_N)$. Applying \eqref{eq:monotone_gram} with $\u=\v=\btheta^\star$ to each of them, and using the triangle inequality, gives
\begin{align*}
 \big|\xi_{t,s}^{(1)}\big|\leq 3r_NC_\eps N^{-1/2+\eps}P^{\rand}_{t,s}(r_N).
\end{align*}
Since $r_N\leq3$, this proves \eqref{eq:xi_bound} for $j=1$.
\end{proof}

\begin{lemma}\label{lem:wigner_spectral_cdfs}
Suppose $\W$ satisfies \eqref{eq:W_wigner}. Let $\mu_N$ be the empirical spectral measure of $\W$, $r_N=2+N^{-1/2}$ and let $\x$ be a deterministic vector with $\pnorm{\x}{} = \sqrt N$. For every fixed $0<\eps<1/2$ and $D>0$, there is a constant $C_{\eps,D}>0$ such that for sufficiently large $N$, with probability $1-O(N^{-D})$, $\pnorm{\W}{\op}\leq r_N$, and
\begin{align}
\sup_{a\in\R}\Big|\mu_N([a,\infty))-\mu_{\smc}([a,\infty))\Big| &\leq C_{\eps,D}N^{-1+\eps},\label{eq:wigner_trace_cdf}\\
W_1(\mu_N,\mu_{\smc}) &\leq C_{\eps,D}N^{-1+\eps}, \label{eq:wigner_W1}\\
\sup_{a\in\R}\Big|\frac{\x^\top\mathbf 1_{[a,\infty)}(\W)\x}{N}-\mu_{\smc}([a,\infty))\Big| &\leq C_{\eps,D}N^{-1/2+\eps}. \label{eq:wigner_signal_cdf}
\end{align}
Here for any Borel set $A\subseteq\R$, $\bm{1}_A(\W)$ denotes the orthogonal projection onto the eigenspaces of $\W$ corresponding to eigenvalues in $A$.
\end{lemma}

\begin{proof}
Write $F_\omega(E):=\omega((-\infty,E])$ for the distribution function of a probability measure $\omega$. By \cite[Theorems 1.2.8 and 1.2.9]{benaych2016lectures},
with probability $1-O(N^{-D})$,
\begin{align*}
\pnorm{\W}{\op}\leq r_N,\qquad \sup_{E\in\R}|F_{\mu_N}(E)-F_{\mu_{\smc}}(E)| \leq C_{\eps,D}N^{-1+\eps}.
\end{align*}
This proves \eqref{eq:wigner_trace_cdf}. On the same event, both measures are supported on $[-r_N,r_N]$, so
\begin{align*}
W_1(\mu_N,\mu_{\smc}) = \int_{-r_N}^{r_N}|F_{\mu_N}(E)-F_{\mu_{\smc}}(E)|\d E \leq 2r_NC_{\eps,D}N^{-1+\eps},
\end{align*}
which proves \eqref{eq:wigner_W1}.

To prove \eqref{eq:wigner_signal_cdf}, define a random probability measure $\nu$ on $\R$ by
\begin{align*}
\nu(A):=\frac{\x^\top\bm{1}_A(\W)\x}{N}, \qquad A\subseteq\R\text{ Borel},
\end{align*}
which is a probability measure since $\pnorm{\x}{}^2=N$. For a probability measure $\omega$, write $S_\omega(z):=\int\frac{\omega(\d x)}{z-x}$ for its Stieltjes transform. By the spectral decomposition of $\W$, we have
\begin{align*}
S_\nu(z) = \frac{\x^{\top}(z\I-\W)^{-1}\x}{N}.
\end{align*}
Set $\Delta(z):=S_\nu(z)-S(z)$ and $\eta_0:=N^{-1/2}$, where $S(z)$ is the Stieltjes transform of the semicircle law $\mu_{\smc}(\cdot)$. The isotropic local semicircle law \cite[Theorem 2.2(B) and Remark 2.4]{knowles2013isotropic} implies, with probability $1-O(N^{-D})$, that
\begin{align}\label{eq:wigner_iso_law}
B(\eta):=\sup_{|E|\leq4}|\Delta(E+\mathrm i\eta)| \leq\frac{C_{\eps,D}N^\eps}{\sqrt{N\eta}}, \qquad \eta_0\leq\eta\leq1,
\end{align}
where we used $|S(z)|\leq1$ and $(N\eta)^{-1}\leq(N\eta)^{-1/2}$ for $\eta\geq\eta_0$.

To translate this bound on Stieltjes transforms into a bound on interval probabilities, we use Pleijel's formula~\cite[equation (3.2)]{erdHos2016fluctuations}. For any compactly supported probability measure $\omega$ and $a<b$, it gives
\begin{align*}
\omega([a,b]) &= -\frac1\pi\int_a^b \Im S_\omega(x+\mathrm i)\,\d x +\frac1\pi\int_{\eta_0}^1 \Re\big(S_\omega(b+\mathrm i\eta) - S_\omega(a+\mathrm i\eta)\big)\,\d\eta\\
&\qquad +O\Big(\eta_0\big(|S_\omega(a+\mathrm i\eta_0)| + |S_\omega(b+\mathrm i\eta_0)|\big)\Big).
\end{align*}
Applying this formula to $\nu$ and $\mu_{\smc}$ and taking the difference, we obtain
\begin{align*}
|\nu([a,b])-\mu_{\smc}([a,b])| \leq C\left(\eta_0(1+B(\eta_0)) +B(1)+\int_{\eta_0}^1 B(\eta)\,\d\eta\right) \leq C_{\eps,D}N^{-1/2+\eps},
\end{align*}
uniformly for $-3\leq a<b\leq3$, where the last inequality follows from \eqref{eq:wigner_iso_law} and $\int_{\eta_0}^1\eta^{-1/2}\,\d\eta\leq2$. On the event $\pnorm{\W}{\op}\leq r_N<3$, both $\nu$ and $\mu_{\smc}$ are supported on $(-3,3)$, hence taking $b=3$ proves \eqref{eq:wigner_signal_cdf}.
\end{proof}

\subsection{Proof of Lemma \ref{lem:aux_reduction}}\label{subsec:proof_aux_reduction}
\begin{proof}
We work on the event of Lemma \ref{lem:spec_concentration}, and fix $t$ as in the statement. Since $r_N\leq3$ for large $N$, every factor $1+\gamma(x-m_r^{\info})$ of $P^{\info}_{t,r}$ is at least $1-\gamma(3+K)\geq0$ on $[-r_N,r_N]$, so each $P^{\info}_{t,r}$ with $-1\leq r<t$, and each product $P^{\info}_{t,r}P^{\info}_{t,s}$, is non-negative and non-decreasing there. Setting $\w^{-1}:=\btheta^0$ and $\w^r:=\gamma\lambda\rho_r^{\info}\btheta^\star+\sqrt{\gamma/\beta}\,\b^r$ for $0\leq r<t$, the representation \eqref{eq:bar_representation} reads $\btheta^{t,\info}=\sum_{r=-1}^{t-1}P^{\info}_{t,r}(\W)\w^r$, and therefore
\begin{align*}
\rho_{N,t}^{\info}=\sum_{r=-1}^{t-1}\frac{\iprod{\btheta^\star}{P^{\info}_{t,r}(\W)\w^r}}{N},\qquad
m_{N,t}^{\info}=\sum_{r,s=-1}^{t-1}\frac{\iprod{\w^r}{P^{\info}_{t,r}(\W)P^{\info}_{t,s}(\W)\w^s}}{N}.
\end{align*}
Expanding $\w^r$, both quantities are linear combinations of bilinear forms $\iprod{\u}{f(\W)\v}/N$, where $\u,\v\in\{\btheta^\star,\btheta^0,\b^0,\ldots,\b^{t-1}\}$ and $f$ is either a propagator $P^{\info}_{t,r}$ or a product $P^{\info}_{t,r}P^{\info}_{t,s}$. The coefficients of these polynomials are random, since they depend on $(m_r^{\info})$. However, \eqref{eq:monotone_gram} of Lemma \ref{lem:spec_concentration} holds simultaneously for all non-negative, non-decreasing $f$, so it applies to each such form and shows that it is close to its spectral average:
\begin{align}\label{eq:form_equivalent}
\bigg|\frac{\iprod{\u}{f(\W)\v}}{N}-\mathbf 1_{\{\u=\v\}}\int f\,\d\mu_{\smc}\bigg|\leq C_\eps N^{-1/2+\eps}f(r_N).
\end{align}
We claim that substituting these spectral averages for the bilinear forms turns $\rho_{N,t}^{\info}$ into $\rho_t^{\info}$ and $m_{N,t}^{\info}$ into $m_t^{\info}$. Indeed, in the first sum only the forms with $\u=\v=\btheta^\star$ have a nonzero spectral average, and by \eqref{eq:profile_explicit} their contribution is
\begin{align*}
\gamma\lambda\sum_{r=0}^{t-1}\rho_r^{\info}\int P^{\info}_{t,r}\,\d\mu_{\smc}=\int\mu_t\,\d\mu_{\smc}=\rho_t^{\info}.
\end{align*}
In the second sum only the forms with $\u=\v$ contribute, namely $\u=\v=\btheta^0$ (for $r=s=-1$), $\u=\v=\btheta^\star$, and $\u=\v=\b^r$ (for $r=s\geq0$), which gives
\begin{align*}
\int\big(P^{\info}_{t,-1}\big)^2\,\d\mu_{\smc}+\sum_{r,s=0}^{t-1}\Big(\gamma^2\lambda^2\rho_r^{\info}\rho_s^{\info}+\frac{\gamma}{\beta}\mathbf 1_{\{r=s\}}\Big)\int P^{\info}_{t,r}P^{\info}_{t,s}\,\d\mu_{\smc} =\int\big(v_t+\mu_t^2\big)\d\mu_{\smc} = m_t^{\info}.
\end{align*}
Consequently, $\rho_{N,t}^{\info}-\rho_t^{\info}$ and $m_{N,t}^{\info}-m_t^{\info}$ are the sums, over all the bilinear forms, of the differences bounded in \eqref{eq:form_equivalent}, weighted by their coefficients. The absolute values of the coefficients attached to $\w^r$ sum to $1$ for $r=-1$ and to $\gamma\lambda|\rho_r^{\info}|+\sqrt{\gamma/\beta}$ for $r\geq0$, which are exactly the weights in \eqref{eq:L_def}. Summing the bounds therefore gives \eqref{eq:aux_from_size}.
\end{proof}

\subsection{Proof of Lemma \ref{lem:outlier}}\label{subsec:proof_rmt}

\begin{proof}
By \cite[Theorem 2.7]{knowles2013isotropic}, with probability $1-O(N^{-10})$,
\begin{align*}
|\lambda_1(\Y)-\tilde\lambda| \leq C_\eps N^{-1/2+\eps}.
\end{align*}
We work on this event, $\cE_{\mathrm{sp}}$ in \eqref{eq:spectral_event}, and the event of Lemma \ref{lem:spec_concentration}. By rank-one interlacing, we have $\lambda_2(\Y)\leq\lambda_1(\W)\leq r_N$, which proves \eqref{eq:outlier_eigenvalue_bounds}.

Define
\begin{align*}
\q_N :=\frac{(\tilde\lambda\I-\W)^{-1}\btheta^\star}{\sqrt N}, \qquad \widehat{\q}_N :=\frac{(\lambda_1(\Y)\I-\W)^{-1}\btheta^\star}{\sqrt N}.
\end{align*}
Since $\tilde\lambda>2$, both $\tilde\lambda$ and $\lambda_1(\Y)$ are separated from $[-r_N,r_N]$ by a positive constant for sufficiently large $N$. Since $\pnorm{\btheta^\star}{}=\sqrt N$, applying the identity $\A^{-1} - \B^{-1} = \A^{-1}(\B-\A)\B^{-1}$ with $\A = \lambda_1(\Y)\I - \W$ and $\B = \tilde\lambda \I - \W$ then gives
\begin{align*}
\pnorm{\widehat{\q}_N-\q_N}{} \leq C|\lambda_1(\Y)-\tilde\lambda| \leq C_\eps N^{-1/2+\eps}.
\end{align*}
Applying \eqref{eq:monotone_gram} to $f(x)=(\tilde\lambda-x)^{-2}$ and using \eqref{eq:stieltjes_identities}, we obtain
\begin{align}\label{eq:resolvent_concentration}
\pnorm{\q_N}{}^2 =\frac{1}{N} \iprod{\btheta^\star}{(\tilde\lambda\I-\W)^{-2}\btheta^\star} =\frac{1}{\lambda^2-1} + O_\eps\big(N^{-1/2+\eps}\big).
\end{align}
Consequently, we have
\begin{align*}
\pnorm{\widehat{\q}_N}{} = \frac{1}{\sqrt{\lambda^2-1}} + O_\eps\big(N^{-1/2+\eps}\big).
\end{align*}

Since $\lambda_1(\Y)>r_N$, the leading eigenvalue is simple. Moreover, the eigenvalue equation
\begin{align*}
\big(\lambda_1(\Y)\I-\W\big)\v_N = \frac{\lambda}{N} \iprod{\btheta^\star}{\v_N}\btheta^\star
\end{align*}
and the orientation $\iprod{\btheta^\star}{\v_N}>0$ imply $\v_N=\widehat{\q}_N/\pnorm{\widehat{\q}_N}{}$. Hence
\begin{align*}
\pnorm{\v_N-\sqrt{\lambda^2-1}\,\q_N}{} \leq
\frac{\pnorm{\widehat{\q}_N-\q_N}{}}{\pnorm{\widehat{\q}_N}{}} + \Big|\frac{1}{\pnorm{\widehat{\q}_N}{}} -\sqrt{\lambda^2-1} \Big|\pnorm{\q_N}{} \leq C_\eps N^{-1/2+\eps},
\end{align*}
which proves \eqref{eq:outlier_bounds}.
\end{proof}

\subsection{Proof of Lemma \ref{lem:leading_projection}}\label{subsec:proof_leading_projection}
\begin{proof}
Recall $\tau=\tau_{\wk}$. We work on the events of Lemmas \ref{lem:spec_concentration}, \ref{lem:handoff}, \ref{lem:bar_concentration} and \ref{lem:outlier}, and fix $\tau\leq t\leq N^{10}$. By Lemma \ref{lem:handoff}, Proposition \ref{lem:coercive} applies from time $\tau$ onward with $\sigma=1$.

Recall from \eqref{eq:P_info_def} that $P^{\info}_{t,r}(x)=\prod_{j=r+1}^{t-1}\big(1+\gamma(x-m_j^{\info})\big)$. We have $m_j^{\info}\leq\max\{M,M^{\info}\}$ for all $j\geq0$, by Lemma \ref{lem:m_rough_bound} for $j<\tau$ and by Proposition \ref{lem:coercive}(i) for $j\geq\tau$, and $r_N\leq3$ for large $N$. Hence, for sufficiently small $\gamma$, every factor is non-negative on $[-r_N,r_N]$, so each $P^{\info}_{t,r}$ with $-1\leq r<t$ is non-negative and non-decreasing there, and so is $x\mapsto(\tilde\lambda-x)^{-1}P^{\info}_{t,r}(x)$. Its value at $r_N$ is at most $CP^{\info}_{t,r}(r_N)$ since $\tilde\lambda-r_N\geq(\tilde\lambda-2)/2$ for large $N$. By the representation \eqref{eq:bar_representation}, the quantity $\iprod{\btheta^\star}{(\tilde\lambda\I-\W)^{-1}\btheta^{t,\info}}/N$ is a linear combination of the bilinear forms $\iprod{\btheta^\star}{f(\W)\v}/N$ with $f(x)=(\tilde\lambda-x)^{-1}P^{\info}_{t,r}(x)$ and $\v\in\{\btheta^0,\btheta^\star,\b^r\}$. Applying \eqref{eq:monotone_gram} to each of them, and using the formula for $\mu_t$ in \eqref{eq:profile_explicit}, we obtain
\begin{align*}
\bigg|\frac{\iprod{\btheta^\star}{(\tilde\lambda\I-\W)^{-1}\btheta^{t,\info}}}{N}-\int\frac{\mu_t(x)}{\tilde\lambda-x}\mu_{\smc}(\d x)\bigg|\leq C_\eps N^{-1/2+\eps}\,L_t\leq C_\eps N^{-1/2+\eps}\log^4N,
\end{align*}
where $L_t$ is defined in \eqref{eq:L_def} and the last step uses the bound $L_t\leq C\log^{7/2}N$ in \eqref{eq:bar_size}. 

On the other hand, Lemma \ref{lem:bar_concentration} and Proposition \ref{lem:coercive}(i) give 
\begin{align*}
\frac{\pnorm{\btheta^{t,\info}}{}^2}{N}\leq m_t^{\info}+C_\eps N^{-1/2+\eps}\log^8N\leq C,
\end{align*}
so \eqref{eq:outlier_bounds} and Cauchy--Schwarz yield
\begin{align*}
\bigg|\frac{\iprod{\v_N}{\btheta^{t,\info}}}{\sqrt N}-\sqrt{\lambda^2-1}\,\frac{\iprod{\btheta^\star}{(\tilde\lambda\I-\W)^{-1}\btheta^{t,\info}}}{N}\bigg|\leq C_\eps N^{-1/2+\eps}.
\end{align*}
Combining the two displays, and recalling the sequence $z_t=\sqrt{\lambda^2-1}\int\frac{\mu_t(x)}{\tilde\lambda-x}\mu_{\smc}(\d x)$ from \eqref{eq:def_z_seq} with $\sigma=1$, we arrive at
\begin{align}\label{eq:bar_top}
\bigg|\frac{\iprod{\v_N}{\btheta^{t,\info}}}{\sqrt N}-z_t\bigg|\leq C_\eps N^{-1/2+\eps}\log^4N.
\end{align}
By Proposition \ref{lem:coercive}(iv), $z_t\geq z_{\min}>0$ for all $t\geq\tau$. Hence \eqref{eq:bar_top} implies \eqref{eq:leading_projection} with $c=z_{\min}/2$ for sufficiently large $N$.
\end{proof}

\section{Spectral derivation of the DMFT equations}\label{app:spectral_dmft}

We establish the equivalence between the spectral formulation of Section \ref{subsec:dmft_prelim} and the stochastic process formulation of DMFT in discrete time, and derive the continuous-time equations of \cite{liang2022high} from the spectral formulation. Throughout, we consider an initialization satisfying
\eqref{eq:init_general}.

\subsection{Discrete-time equations}\label{sec:DMFT_deriv}

We recall the scalar DMFT and identify its moments and response with the spectral quantities of (\ref{eq:spectral_dmft}). Let $(\theta^0,\theta^\star)$ have finite second moments satisfying
\begin{align*}
\E[(\theta^0)^2]=m_0,\qquad \E[(\theta^\star)^2]=1,\qquad \E[\theta^0\theta^\star]=\rho_0.
\end{align*}
By a reduction to AMP along the lines of \cite{celentano_high-dimensional_2021}, one can derive the following stochastic process formulation of DMFT for the Langevin dynamic \eqref{eq:langevin}. The process $\{\theta^t\}_{t\geq0}$ is defined recursively by
\begin{align}\label{eq:dmft_theta}
\theta^{t+1} = \theta^t + \gamma\Big(\lambda\rho_t\theta^\star+u^t + \sum_{s=0}^{t-1}R(t,s)\theta^s-m_t\theta^t\Big) + \sqrt{\frac{\gamma}{\beta}}b^t,
\end{align}
where $\rho_t:=\E[\theta^t\theta^\star]$ and $m_t:=\E[(\theta^t)^2]$. Here $\{b^t\}_{t\geq0}$ are independent standard Gaussians, independent of $(\theta^0,\theta^\star)$, and $\{u^t\}_{t\geq0}$ is a centered Gaussian process, independent of $(\theta^0,\theta^\star)$ and $\{b^t\}_{t\geq0}$, with covariance
\begin{align}\label{eq:dmft_cor}
\E[u^tu^s] = C(t,s) := \E[\theta^t\theta^s].
\end{align}
The response satisfies, for $0\leq s<t$,
\begin{align}\label{eq:dmft_resp}
R(t+1,s) =(1-\gamma m_t)R(t,s) +\gamma\sum_{r=s+1}^{t-1}R(t,r)R(r,s), \qquad R(s+1,s)=\gamma.
\end{align}

If, in addition to \eqref{eq:init_general}, the initialization satisfies
\begin{align*}
\frac{1}{N}\sum_{j=1}^N \delta_{(\theta_j^0,\theta_j^\star)} \overset{W_2}{\rightarrow} \sP(\theta^0,\theta^\star) \quad\text{in probability},
\end{align*}
then, for general Wigner $\W$, the fixed-time DMFT characterization of \cite{celentano_high-dimensional_2021,gerbelot2024rigorous} reads
\begin{align}\label{eq:fix_time_dmft}
W_2\Big(\frac{1}{N}\sum_{j=1}^N\delta_{(\theta_j^t,\theta_j^\star)},\sP(\theta^t,\theta^\star)\Big)\overset{\Prob}{\to}0 \qquad\text{for each fixed }t.
\end{align}

We next establish the equivalence between the spectral formulation of Section \ref{subsec:dmft_prelim} and the stochastic process formulation \eqref{eq:dmft_theta}--\eqref{eq:dmft_resp} of DMFT.

\begin{lemma}\label{lem:dmft_equiv}
The overlap, second moment, correlation, and response functions $(\rho_t,m_t,C,R)$ of the stochastic process formulation \eqref{eq:dmft_theta}--\eqref{eq:dmft_resp} coincide with their counterparts in the spectral formulation \eqref{eq:spectral_dmft}, \eqref{eq:R_spectral}, and \eqref{eq:C_spectral}, initialized at $\mu_0 :=\rho_0$ and $v_0 := m_0-\rho_0^2$.
\end{lemma}
\begin{proof}
We derive recursions for the spectral quantities $R$, $\rho_t$, and $C$ (recall that $m_t=C(t,t)$), and then show that the quantities in the stochastic process formulation satisfy the same recursions. In the first part of the proof, $(\rho_t,m_t,C,R)$ denote the spectral quantities.

We start with the response $R(t,s)$ of (\ref{eq:R_spectral}). The semicircle identity \eqref{eq:ibp2}, applied as in \eqref{eq:xP_product} with $m_r$ in place of $m_r^{\rand}$, gives (recall the general definition of propagator $P_{t,s}$ in (\ref{eq:P_t_def}))
\begin{align*}
\int xP_{t,s}(x)\mu_{\smc}(\d x) = \gamma\sum_{r=s+1}^{t-1} \Big(\int P_{t,r}(x)\mu_{\smc}(\d x)\Big) \Big(\int P_{r,s}(x)\mu_{\smc}(\d x)\Big).
\end{align*}
Using $P_{t+1,s}(x)=(1+\gamma(x-m_t))P_{t,s}(x)$ and \eqref{eq:R_spectral}, we obtain
\begin{align*}
R(t+1,s) = (1-\gamma m_t)R(t,s) + \gamma\sum_{r=s+1}^{t-1}R(t,r)R(r,s).
\end{align*}
Also $R(s+1,s)=\gamma$, so the spectral response satisfies
\eqref{eq:dmft_resp}.

To derive the recursions for the overlap $\rho_t$ and correlation $C(t,s)$, we represent them as spectral averages of the moments of an auxiliary process $X_t(x)$. Let $(X_0,S)$ be a centered Gaussian pair with $\E[X_0^2]=m_0$, $\E[S^2]=1$, and $\E[X_0S]=\rho_0$, and let $\{z^t\}_{t\geq0}$ be independent standard Gaussians, independent of $(X_0,S)$. For every $x$, set $X_0(x)=X_0$ and define
\begin{equation}\label{eq:B_scalar_discrete}
X_{t+1}(x) = \big(1+\gamma(x-m_t)\big)X_t(x) + \gamma\lambda\rho_t S + \sqrt{\frac{\gamma}{\beta}}z^t.
\end{equation}
Using the first recursion in \eqref{eq:spectral_dmft} and iterating \eqref{eq:B_scalar_discrete}, we obtain the decomposition
\begin{align*}
X_t(x)=\mu_t(x)S+Z_t(x),
\end{align*}
where
\begin{align*}
Z_t(x)=P_{t,-1}(x)(X_0-\rho_0 S) + \sqrt{\frac{\gamma}{\beta}} \sum_{r=0}^{t-1}P_{t,r}(x)z^r.
\end{align*}
Since $X_0-\rho_0 S$ and $\{z^r\}_{r\geq0}$ are centered and
independent of $S$, so is $Z_t(x)$. Moreover, for $t\geq s$,
\begin{align*}
Z_t(x)=P_{t,s-1}(x)Z_s(x) + \sqrt{\frac{\gamma}{\beta}} \sum_{r=s}^{t-1}P_{t,r}(x)z^r,
\end{align*}
where the second term is centered and independent of $Z_s(x)$. Consequently,
\begin{align*}
\E[Z_t(x)Z_s(x)] = P_{t,s-1}(x)\E[Z_s(x)^2] =P_{t,s-1}(x)v_s(x),
\end{align*}
where the last equality follows from the variance recursion in \eqref{eq:spectral_dmft}. This further implies that
\begin{align}\label{eq:rho_C_spectral}
\rho_t=\int\E[X_t(x)S]\mu_{\smc}(\d x),\qquad C(t,s)=\int\E[X_t(x)X_s(x)]\mu_{\smc}(\d x).
\end{align}

For both recursions, we use the following divided-difference identity for $X_t(x)$. Subtracting \eqref{eq:B_scalar_discrete} at $x$ and $y$ cancels the common signal and noise terms. Iterating from $X_0(x)=X_0(y)$ gives
\begin{align}\label{eq:B_divided_difference}
\frac{X_t(x)-X_t(y)}{x-y} = \gamma\sum_{r=0}^{t-1}P_{t,r}(x)X_r(y).
\end{align}
We now derive the recursion of $\rho_t$. Multiplying \eqref{eq:B_scalar_discrete} by $S$, taking expectations, and integrating over the semicircle law gives
\begin{align*}
\rho_{t+1} = \big(1+\gamma(\lambda-m_t)\big)\rho_t + \gamma\int x\E[X_t(x)S]\mu_{\smc}(\d x).
\end{align*}
To evaluate the last term, applying the semicircle identity
\eqref{eq:ibp2} and then \eqref{eq:B_divided_difference} gives
\begin{align*}
\int x\E[X_t(x)S]\mu_{\smc}(\d x) &= \iint \E\Big[\frac{X_t(x)-X_t(y)}{x-y}S\Big] \mu_{\smc}(\d x)\mu_{\smc}(\d y)\\
&= \gamma\sum_{r=0}^{t-1} \Big(\int P_{t,r}(x)\mu_{\smc}(\d x)\Big) \Big(\int\E[X_r(y)S]\mu_{\smc}(\d y)\Big) =\sum_{r=0}^{t-1}R(t,r)\rho_r,
\end{align*}
where the last equality follows from the definition of $R(t,r)$ in \eqref{eq:R_spectral} and (\ref{eq:rho_C_spectral}). Consequently,
\begin{equation}\label{eq:B_rho_recursion}
\rho_{t+1} =\big(1+\gamma(\lambda-m_t)\big)\rho_t + \gamma\sum_{r=0}^{t-1}R(t,r)\rho_r.
\end{equation}

We next derive the recursion of $C(t,s)$. By (\ref{eq:rho_C_spectral}), for $0\leq s\leq t+1$, we have
\begin{align*}
C(t+1,s) =(1-\gamma m_t)C(t,s)+\gamma\lambda\rho_t\rho_s +\gamma\int x\E[X_t(x)X_s(x)]\mu_{\smc}(\d x) +\frac{\gamma}{\beta}\bm{1}\{s=t+1\},
\end{align*}
where the last term follows from $\E[z^tX_s(x)]=\sqrt{\gamma/\beta}\bm{1}\{s=t+1\}$. To evaluate the integral, note that
\begin{align*}
\frac{X_t(x)X_s(x)-X_t(y)X_s(y)}{x-y} &=\frac{X_t(x)-X_t(y)}{x-y}X_s(y) +X_t(x)\frac{X_s(x)-X_s(y)}{x-y}\\
&= \gamma\sum_{r=0}^{t-1} P_{t,r}(x)X_r(y)X_s(y) + \gamma\sum_{r=0}^{s-1} P_{s,r}(y)X_t(x)X_r(x),
\end{align*}
where the last equality follows from \eqref{eq:B_divided_difference}. Applying the semicircle identity \eqref{eq:ibp2} gives
\begin{align*}
\int x\E[X_t(x)X_s(x)]\mu_{\smc}(\d x) &=\iint \E\Big[\frac{X_t(x)X_s(x)-X_t(y)X_s(y)}{x-y}\Big]\mu_{\smc}(\d x)\mu_{\smc}(\d y)\\
&=\gamma\sum_{r=0}^{t-1} \Big(\int P_{t,r}(x)\mu_{\smc}(\d x)\Big)\Big(\int\E[X_r(y)X_s(y)]\mu_{\smc}(\d y)\Big)\\
&\qquad + \gamma\sum_{r=0}^{s-1} \Big(\int P_{s,r}(y)\mu_{\smc}(\d y)\Big)\Big(\int\E[X_t(x)X_r(x)]\mu_{\smc}(\d x)\Big)\\
&=\sum_{r=0}^{t-1}R(t,r)C(r,s) + \sum_{r=0}^{s-1}R(s,r)C(t,r).
\end{align*}
Consequently,
\begin{align}\label{eq:B_C_recursion}
C(t+1,s) &= (1-\gamma m_t)C(t,s)+\gamma\lambda\rho_t\rho_s \notag\\
&\quad + \gamma\sum_{r=0}^{t-1}R(t,r)C(r,s) + \gamma\sum_{r=0}^{s-1}R(s,r)C(t,r) + \frac{\gamma}{\beta}\bm{1}\{s=t+1\}.
\end{align}
In particular, taking $s=t+1$ gives the recursion for
$m_{t+1}=C(t+1,t+1)$.

Next we verify that the stochastic process formulation \eqref{eq:dmft_theta}--\eqref{eq:dmft_resp} satisfies the same recursions. Its response $R(t,s)$ satisfies \eqref{eq:dmft_resp} by definition. Multiplying \eqref{eq:dmft_theta} by $\theta^\star$ and taking expectations gives the recursion \eqref{eq:B_rho_recursion} for $\rho_t$, since $u^t$ and $b^t$ are centered and independent of $\theta^\star$. For the recursion of $C(t,s)$, multiplying
\eqref{eq:dmft_theta} by $\theta^s$ and taking expectations
gives, for $0\leq s\leq t+1$,
\begin{align*}
C(t+1,s) =(1-\gamma m_t)C(t,s)+\gamma\lambda\rho_t\rho_s + \gamma\sum_{r=0}^{t-1}R(t,r)C(r,s) + \gamma\E[u^t\theta^s] + \sqrt{\frac{\gamma}{\beta}}\E[b^t\theta^s].
\end{align*}
To evaluate $\E[u^t\theta^s]$, differentiating
\eqref{eq:dmft_theta} with respect to $u^r$ (with
$\rho_t$, $m_t$, and $R(t,s)$ fixed), and comparing with
\eqref{eq:dmft_resp}, we obtain $\partial\theta^s/\partial u^r = R(s,r)$ for $0\leq r<s$. Gaussian integration by parts thus gives
\begin{align*}
\E[u^t\theta^s] = \sum_{r=0}^{s-1}C(t,r) \frac{\partial\theta^s}{\partial u^r} = \sum_{r=0}^{s-1}C(t,r)R(s,r).
\end{align*}
Moreover, since $b^t$ is independent of $\{\theta^r\}_{r\leq t}$, we have
\begin{align*}
\sqrt{\frac{\gamma}{\beta}}\E[b^t\theta^s] = \frac{\gamma}{\beta}\bm{1}\{s=t+1\}.
\end{align*}
Substituting these two identities into the above recursion gives \eqref{eq:B_C_recursion}.

Finally, we claim that the recursions \eqref{eq:dmft_resp}, \eqref{eq:B_rho_recursion}, and \eqref{eq:B_C_recursion} uniquely determine $(\rho_t,m_t,C,R)$ from the initial values $\rho_0$ and $C(0,0)=m_0$. Indeed, given these quantities through time $t$, \eqref{eq:dmft_resp} and \eqref{eq:B_rho_recursion} determine $R(t+1,r)$ for $0\leq r\leq t$ and $\rho_{t+1}$, respectively. Next, \eqref{eq:B_C_recursion} determines $C(t+1,s)$ for $0\leq s\leq t$. Using symmetry, the same recursion with $s=t+1$ then determines $m_{t+1}=C(t+1,t+1)$. Since the two formulations satisfy the same recursions with the same initial values, the desired conclusion follows.
\end{proof}

\subsection{Continuous-time equations}\label{sec:continuous_dmft}

We derive the continuous-time analogues of the spectral equations \eqref{eq:spectral_dmft}, \eqref{eq:R_spectral}, and \eqref{eq:C_spectral}. By eliminating the mean and variance functions $(\mu_t,v_t)$, we obtain a closed integral system for the overlap and correlation $(\rho,C)$, from which the second moment $m_t$ and response $R(t,s)$ can be recovered. We then relate this system to the equations of \cite{liang2022high}.

Under the time scaling $t=k\gamma$, dividing the increments
in \eqref{eq:spectral_dmft} by $\gamma$ and formally taking
$\gamma\downarrow0$ gives the continuous-time analogue of
\eqref{eq:spectral_dmft}:
\begin{align}\label{eq:mu_v_pde}
\partial_t\mu_t(x)&=(x-m_t)\mu_t(x)+\lambda\rho_t,\qquad \partial_tv_t(x)=2(x-m_t)v_t(x)+\frac{1}{\beta},
\end{align}
with $\mu_0 := \rho_0$ and $v_0 := m_0-\rho_0^2$, and $\rho_t,m_t$ defined by the same spectral averages as in \eqref{eq:spectral_dmft}. For $t\geq s$, define
\begin{align}\label{eq:B_continuous_propagator}
G(t,s;x) := H(t,s)e^{x(t-s)}, \qquad \text{ with }\quad H(t,s) := \exp\Big(-\int_s^t m_r\,\d r\Big),
\end{align}
which is the continuous-time analogue of the propagator $P_{t,s}(x)$ in \eqref{eq:P_t_def}. The continuous-time analogues of \eqref{eq:R_spectral} and \eqref{eq:C_spectral} are, for $0\leq s\leq t$,
\begin{align}\label{eq:R_C_continuous}
R(t,s) := \int G(t,s;x)\mu_{\smc}(\d x), \qquad C(t,s) := \int\Big(\mu_t(x)\mu_s(x) + G(t,s;x)v_s(x)\Big)\mu_{\smc}(\d x).
\end{align}
Note that $C(t,t)=m_t$ and $R(t,t)=1$, where the latter
normalization corresponds to dividing the discrete-time
response by $\gamma$. The continuous-time analogue of Lemma \ref{lem:dmft_equiv} can be proved along the same lines, where the stochastic process formulation of DMFT is given by the self-consistent system
\begin{gather*}
\d\theta^t = \Big(\lambda\rho_t \theta^\star - m_t\theta^t + \int_0^t R(t,s)\theta^s \d s + u^t\Big)\d t + \sqrt{\frac{1}{\beta}}\d b^t,\\
\E[u^tu^s] = C(t,s) := \E[\theta^t\theta^s],\\
\partial_t R(t,s) =  -m_tR(t,s) + \int_s^t R(t,r)R(r,s)\d r, \quad R(t,t) = 1.
\end{gather*}
Here $\{b^t\}_{t\geq0}$ is a standard Brownian motion, and $\{u^t\}_{t\geq0}$ is a centered Gaussian process, both independent of $(\theta^0,\theta^\star)$.

To obtain a closed system for $(\rho,C)$, we first solve
the differential equations (\ref{eq:mu_v_pde}) as
\begin{equation}\label{eq:B_continuous_profiles}
\begin{aligned}
\mu_t(x) &= \rho_0G(t,0;x) +\lambda\int_0^tG(t,r;x)\rho_r\,\d r,\\
v_t(x) &= (m_0-\rho_0^2)G(t,0;x)^2 + \frac{1}{\beta}\int_0^tG(t,r;x)^2\,\d r.
\end{aligned}
\end{equation}
Let $\psi(u):=\int e^{xu}\mu_{\smc}(\d x)$. Averaging $G(t,s;x)$ and $\mu_t(\cdot)$ of \eqref{eq:B_continuous_profiles} over the semicircle law gives $R(t,s) = H(t,s)\psi(t-s)$, and
\begin{align}\label{eq:rho_final}
\rho_t =\rho_0H(t,0)\psi(t) + \lambda\int_0^tH(t,r)\psi(t-r)\rho_r\,\d r.
\end{align}
On the other hand, substituting $v_s(\cdot)$ of \eqref{eq:B_continuous_profiles} into the expression of $C(t,s)$ in (\ref{eq:R_C_continuous}) gives, for $t\geq s$,
\begin{equation}\label{eq:B_C_expanded}
\begin{aligned}
C(t,s) &=m_0H(t,0)H(s,0)\psi(t+s)\\
&\quad+\frac{1}{\beta}\int_0^s H(t,r)H(s,r)\psi(t+s-2r)\,\d r\\
&\quad+\lambda\rho_0H(t,0)\int_0^s H(s,r)\psi(t+s-r)\rho_r\,\d r\\
&\quad+\lambda\rho_0H(s,0)\int_0^t H(t,r)\psi(t+s-r)\rho_r\,\d r\\
&\quad+\lambda^2\int_0^t\int_0^s H(t,r)H(s,u)\psi(t+s-r-u)\rho_r\rho_u\,\d u\,\d r.
\end{aligned}
\end{equation}
Equations \eqref{eq:rho_final} and \eqref{eq:B_C_expanded}, with
$m_t=C(t,t)$, form a closed integral system for $(\rho,C)$, from which $R$ can be computed as above. These coincide with  \cite[Theorem~1, Eqs.~(1.3)--(1.4)]{liang2022high} upon taking the limiting spectral measure to be $\mu_{\smc}$, $f(q)=q^2/2$, and $m_0=1$, up to a rescaling of the overlap by a factor of $\sqrt{\lambda}$.

\section{Analysis of gradient descent (\texorpdfstring{$\beta=\infty$}{beta = infinity})}\label{sec:gd_weak_recovery}

At zero temperature (i.e., $\beta = \infty$), \eqref{eq:langevin} with $f(q)=q^2/2$ becomes
\begin{align}\label{eq:gd_weak_dynamic}
\btheta^{t+1} = \big(\I + \gamma(\Y-m_{N,t}\I)\big)\btheta^t,
\qquad m_{N,t} = \frac{\pnorm{\btheta^t}{}^2}{N}.
\end{align}
Equivalently, the rescaled iterates $\btheta^t/\sqrt{\lambda}$ are precisely the gradient descent iterates on the loss $L_N(\btheta) = \frac N4\pnorm{\Y-\frac{\lambda}{N}\btheta\btheta^\top}{F}^2$ with step size $\gamma/\lambda$. Below we establish an analogue of Theorem \ref{thm:main} that is valid for all $t\geq 0$ (instead of $t\leq N^{10}$).

Throughout this section, we write $\lambda_1(\Y)\geq\lambda_2(\Y)$ for the two largest eigenvalues of $\Y$, and let $\v_N$ be the leading unit eigenvector of $\Y$ as in Lemma \ref{lem:outlier}. Set $s=\sgn(\iprod{\v_N}{\btheta^0})$.

\begin{proposition}\label{appdx:gd_recovery}
Suppose $\lambda>1$, $\pnorm{\btheta^\star}{}=\sqrt N$, and $\btheta^0\sim\N(0,\I_N)$ independently of $\Y$. There exist constants $c,C,\gamma_0>0$, depending only on $\lambda$, such that for every fixed $\gamma\in(0,\gamma_0]$ and $0<\eps<1/2$, with probability $1-O(N^{-10})$, $m_{N,t}\le \lambda_1(\Y) \leq C$ for all $t\ge0$, and
\begin{align}\label{eq:gd_long_time}
\frac{\pnorm{\btheta^t-s\sqrt{N\lambda_1(\Y)}\,\v_N}{}}{\sqrt N} \le C N^{21/2}e^{-c\gamma t},\qquad t\ge0.
\end{align}
Moreover, with the same probability, for all $t\geq0$,
\begin{align}\label{eq:gd_limiting_overlap}
\Big||\rho_{N,t}|-\sqrt{\tilde\lambda(1-\lambda^{-2})}\Big|+|m_{N,t}-\tilde\lambda| \leq CN^{21/2}e^{-c\gamma t}+C_\eps N^{-1/2+\eps}.
\end{align}
\end{proposition}
\begin{proof}
We use $\lambda_1,\lambda_2$ as a shorthand for $\lambda_1(\Y),\lambda_2(\Y)$. We first collect the estimates on $\Y$ and on the initialization that are used below. By Lemma \ref{lem:outlier} and the bound $\pnorm{\W}{\op}\leq r_N$, which holds on $\cE_{\mathrm{sp}}$ of \eqref{eq:spectral_event}, there are constants $M,\Delta>0$, depending only on $\lambda$, such that with probability $1-O(N^{-10})$,
\begin{align}\label{eq:gd_spectral_event}
\pnorm{\Y}{\op}\le M,\qquad \lambda_1\ge2,\qquad \lambda_1-\lambda_2\ge\Delta.
\end{align}
For the initialization, since $\btheta^0\sim\N(0,\I_N)$, we have $m_{N,0}\leq2$ with probability $1-O(N^{-10})$ and, conditionally on $\Y$, $\iprod{\v_N}{\btheta^0}\sim\N(0,1)$, so that $\P(|\iprod{\v_N}{\btheta^0}|<N^{-10})\leq N^{-10}$. Together with $\lambda_1\geq2$, this shows that with probability $1-O(N^{-10})$,
\begin{align}\label{eq:gd_initial_event}
m_{N,0}\le \lambda_1,\qquad |\iprod{\v_N}{\btheta^0}|\ge N^{-10}.
\end{align}
We work on the intersection of the events \eqref{eq:gd_spectral_event} and \eqref{eq:gd_initial_event}, and take $\gamma_0=(4M)^{-1}$.

We first show by induction that $m_{N,t}\le\lambda_1$ for every $t\geq0$. The case $t=0$ is \eqref{eq:gd_initial_event}. Suppose $m_{N,t}\le\lambda_1$. Then $0\leq m_{N,t}\leq M$, so every eigenvalue of the matrix $\I+\gamma(\Y-m_{N,t}\I)$ in \eqref{eq:gd_weak_dynamic} lies in $\big[1-2\gamma M,\ 1+\gamma(\lambda_1-m_{N,t})\big]$, where $1-2\gamma M\geq\frac12$. In particular this matrix is positive definite with operator norm $1+\gamma(\lambda_1-m_{N,t})$, and therefore
\begin{align*}
m_{N,t+1}\le m_{N,t}\big(1+\gamma(\lambda_1-m_{N,t})\big)^2\le \lambda_1,
\end{align*}
where the last inequality holds because the map $m\mapsto m(1+\gamma(\lambda_1-m))^2$ is increasing on $[0,\lambda_1]$ and equals $\lambda_1$ at $m=\lambda_1$. This completes the induction, and gives $m_{N,t}\leq\lambda_1\leq M$ for all $t\geq0$.

Next, let $\Pi_\perp:=\I_N-\v_N\v_N^\top$ be the projection onto the orthogonal complement of $\v_N$. Since $\Y\v_N=\lambda_1\v_N$ and $\Pi_\perp$ commutes with $\Y$, the dynamic \eqref{eq:gd_weak_dynamic} satisfies
\begin{align*}
\iprod{\v_N}{\btheta^{t+1}}=\big(1+\gamma(\lambda_1-m_{N,t})\big)\iprod{\v_N}{\btheta^t},\qquad \Pi_\perp\btheta^{t+1}=\big(\I+\gamma(\Y-m_{N,t}\I)\big)\Pi_\perp\btheta^t.
\end{align*}
Since $m_{N,t}\leq \lambda_1$ as shown above, the factor $1+\gamma(\lambda_1-m_{N,t})$ lies in $[1,5/4]$. Since $\iprod{\v_N}{\btheta^0}\neq0$ by \eqref{eq:gd_initial_event}, the inner product $\iprod{\v_N}{\btheta^t}$ never vanishes and keeps the sign $s=\sgn(\iprod{\v_N}{\btheta^0})$ for all $t$. Define
\begin{align*}
a_t:=\frac{\iprod{\v_N}{\btheta^t}^2}{N},\qquad \cR_t:=\frac{\pnorm{\Pi_\perp\btheta^t}{}}{|\iprod{\v_N}{\btheta^t}|},
\end{align*}
so that
\begin{align}\label{eq:mt_at_relation}
m_{N,t}=a_t(1+\cR_t^2) \in [a_t,\lambda_1].
\end{align}

We first bound $\cR_t$. On the range of $\Pi_\perp$, the eigenvalues of $\Y$ are at most $\lambda_2$, so the eigenvalues of $\I+\gamma(\Y-m_{N,t}\I)$ there lie in $[1/2,\,1+\gamma(\lambda_2-m_{N,t})]$. Hence $\pnorm{\Pi_\perp\btheta^{t+1}}{}\leq(1+\gamma(\lambda_2-m_{N,t}))\pnorm{\Pi_\perp\btheta^t}{}$, and dividing by $|\iprod{\v_N}{\btheta^{t+1}}|$ gives
\begin{align}\label{eq:gd_ratio_contraction}
\cR_{t+1} \le\frac{1+\gamma(\lambda_2-m_{N,t})}{1+\gamma(\lambda_1-m_{N,t})}\,\cR_t =\bigg(1-\frac{\gamma(\lambda_1-\lambda_2)}{1+\gamma(\lambda_1-m_{N,t})}\bigg)\cR_t \le\Big(1-\frac{\gamma\Delta}{2}\Big)\cR_t,
\end{align}
where the last step uses $\lambda_1-\lambda_2\geq\Delta$ and $1+\gamma(\lambda_1-m_{N,t})\leq2$. We next compare $a_t$ with $\lambda_1$. Write $h:=\gamma(\lambda_1-m_{N,t})\in[0,1/4]$, so that $a_{t+1}=(1+h)^2a_t$. Using $(1+h)^{-2}\le1-h$ for $0\le h\le1/4$, we obtain
\begin{align}\label{eq:gd_reciprocal_amplitude}
\frac{\lambda_1}{a_{t+1}}-1 =\frac{\lambda_1}{a_t(1+h)^2}-1 \le\frac{\lambda_1}{a_t}\big(1-\gamma(\lambda_1-m_{N,t})\big)-1 = (1-\gamma \lambda_1)\Big(\frac{\lambda_1}{a_t}-1\Big) +\gamma \lambda_1\cR_t^2,
\end{align}
where the last step applies $m_{N,t}/a_t -1 = \cR_t^2$ implied by (\ref{eq:mt_at_relation}).

We now combine (\ref{eq:gd_ratio_contraction}) and (\ref{eq:gd_reciprocal_amplitude}) to derive the exponential convergence of $\cR_t$ and $|a_t - \lambda_1|$. Directly iterating \eqref{eq:gd_ratio_contraction}, we have
\begin{align*}
\cR_r^2\leq\Big(1-\frac{\gamma\Delta}{2}\Big)^{2r}\cR_0^2\leq e^{-\gamma\Delta r}\cR_0^2,\qquad r\geq0.
\end{align*}
Moreover, $0\leq1-\gamma\lambda_1\leq e^{-2\gamma}$ because $2\leq\lambda_1\leq M$. Hence both $1-\gamma\lambda_1$ and $e^{-\gamma\Delta}$ are at most $e^{-c\gamma}$, where $c:=\min\{2,\Delta\}$. Iterating \eqref{eq:gd_reciprocal_amplitude} and inserting the bound on $\cR_r^2$, we obtain
\begin{align*}
\frac{\lambda_1}{a_t}-1 &\leq(1-\gamma\lambda_1)^t\Big(\frac{\lambda_1}{a_0}-1\Big)+\gamma\lambda_1\sum_{r=0}^{t-1}(1-\gamma\lambda_1)^{t-1-r}\cR_r^2\\
&\leq e^{-c\gamma t}\,\frac{\lambda_1}{a_0}+\gamma\lambda_1\cR_0^2\sum_{r=0}^{t-1}e^{-c\gamma(t-1-r)}e^{-c\gamma r}\\
&=e^{-c\gamma t}\,\frac{\lambda_1}{a_0}+\gamma\lambda_1\cR_0^2\,t\,e^{-c\gamma(t-1)}.
\end{align*}
By \eqref{eq:gd_initial_event}, $a_0\geq N^{-21}$, and $\cR_0^2=(m_{N,0}-a_0)/a_0\leq\lambda_1/a_0$. Since $\lambda_1\leq M$ and $c\gamma\leq1$, it follows that
\begin{align}\label{eq:gd_lyapunov}
\frac{\lambda_1}{a_t}-1\leq CN^{21}(1+\gamma t)e^{-c\gamma t}\leq CN^{21}e^{-c\gamma t/2},\qquad t\geq0.
\end{align}

\noindent\textbf{Proof of \eqref{eq:gd_long_time}.} By definition of $a_t$, $\btheta^t=s\sqrt{Na_t}\,\v_N+\Pi_\perp\btheta^t$ with $\pnorm{\Pi_\perp\btheta^t}{}^2=Na_t\cR_t^2$. Therefore
\begin{align*}
\frac{\pnorm{\btheta^t-s\sqrt{N\lambda_1}\,\v_N}{}^2}{N} =\big(\sqrt{\lambda_1}-\sqrt{a_t}\big)^2+a_t\cR_t^2 \overset{(a)}{\le} 2(\lambda_1-a_t) \overset{(b)}{\le} 2\lambda_1\Big(\frac{\lambda_1}{a_t}-1\Big) \overset{(c)}{\le} C N^{21}e^{-c\gamma t/2}.
\end{align*}
Here $(a)$ uses $(\sqrt{\lambda_1}-\sqrt{a_t})^2\leq\lambda_1-a_t$ which holds since $a_t\leq\lambda_1$, and $a_t\cR_t^2=m_{N,t}-a_t\leq\lambda_1-a_t$, $(b)$ uses $a_t\leq\lambda_1$, and $(c)$ is \eqref{eq:gd_lyapunov}. Taking square roots proves \eqref{eq:gd_long_time}, with $c/4$ in place of $c$.

\medskip
\noindent\textbf{Proof of \eqref{eq:gd_limiting_overlap}.} We work in addition on the events of Lemmas \ref{lem:spec_concentration} and \ref{lem:outlier}. By the triangle inequality and \eqref{eq:gd_long_time}, $|\sqrt{m_{N,t}}-\sqrt{\lambda_1}|\leq CN^{21/2}e^{-c\gamma t}$. Since $m_{N,t}\leq\lambda_1\leq M$ and $\lambda_1=\tilde\lambda+O_\eps(N^{-1/2+\eps})$ by \eqref{eq:outlier_eigenvalue_bounds}, this gives the bound on $|m_{N,t}-\tilde\lambda|$. For the overlap, the Cauchy--Schwarz inequality and \eqref{eq:gd_long_time} give
\begin{align*}
\Big|\rho_{N,t}-s\sqrt{\lambda_1}\,\frac{\iprod{\btheta^\star}{\v_N}}{\sqrt N}\Big|\leq\frac{\pnorm{\btheta^t-s\sqrt{N\lambda_1}\,\v_N}{}}{\sqrt N}\leq CN^{21/2}e^{-c\gamma t}.
\end{align*}
By \eqref{eq:outlier_bounds}, and by \eqref{eq:monotone_gram} applied to $f(x)=(\tilde\lambda-x)^{-1}$, for which $\int f\,\d\mu_{\smc}=S(\tilde\lambda)=\lambda^{-1}$,
\begin{align*}
\frac{\iprod{\btheta^\star}{\v_N}}{\sqrt N} =\sqrt{\lambda^2-1}\, \frac{\iprod{\btheta^\star}{(\tilde\lambda\I-\W)^{-1}\btheta^\star}}{N} + O_\eps\big(N^{-1/2+\eps}\big) =\sqrt{1-\lambda^{-2}}+O_\eps\big(N^{-1/2+\eps}\big).
\end{align*}
Combining the last two displays with $\lambda_1=\tilde\lambda+O_\eps(N^{-1/2+\eps})$ gives the bound on $|\rho_{N,t}|$.
\end{proof}

\section{Asymptotics of a Gibbs sample}\label{sec:asymptotics_static}

For $f(q)=q^2/2$, the Langevin dynamic \eqref{eq:langevin_dynamic_main} admits the invariant Gibbs distribution
\begin{align}\label{eq:soft-gibbs}
\Pi_{N,\beta}^{\Y}(\d\btheta) = \frac{1}{Z_{N,\beta}^{\Y}} \exp\Big(\beta\btheta^\top\Y\btheta - \frac{\beta}{2N}\pnorm{\btheta}{}^4\Big)\d\btheta,
\end{align}
where $\beta>0$ is fixed and
\begin{align}\label{eq:soft_partition_function}
Z_{N,\beta}^{\Y} = \int_{\R^N}\exp\Big(\beta\btheta^\top\Y\btheta - \frac{\beta}{2N}\pnorm{\btheta}{}^4\Big)\d\btheta.
\end{align}

Let $\Theta_N$ be a sample from $\Pi_{N,\beta}^{\Y}$. All convergence-in-probability statements below refer to the joint law of $\Y$ and $\Theta_N$. Equivalently, for measurable functions $g_N$, $g_N(\Theta_N)\overset{\P}{\to}x$ means that, for every $\eps>0$,
\begin{align*}
\Pi_{N,\beta}^{\Y}\big(|g_N(\Theta_N)-x|>\eps\big) \overset{\P}{\to}0,
\end{align*}
where the convergence on the left is with respect to $\Y$. Define
\begin{align}\label{eq:observables}
m_N:=\frac{\pnorm{\Theta_N}{}^2}{N}, \qquad \rho_N:=\frac{1}{N}\iprod{\Theta_N}{\btheta^\star}.
\end{align}

Recall that, for $\lambda>1$, $\tilde\lambda=\lambda+\lambda^{-1}$ and $\beta_c(\lambda)=1/[2(\lambda^2+1)]$ as defined after (\ref{eq:beta_crit}). The following result shows that a Gibbs sample achieves non-trivial recovery precisely when $\beta>\beta_c(\lambda)$.

\begin{theorem}\label{thm:static}
Let $\Y$ be as in \eqref{eq:model}, with $\W$ satisfying \eqref{eq:W_wigner} and a deterministic signal $\btheta^\star$ such that $\pnorm{\btheta^\star}{}^2=N$, and let $\Theta_N$ be a sample from $\Pi_{N,\beta}^{\Y}$. For any fixed $\lambda>1$ and $\beta>0$,
\begin{align*}
\frac{\rho_N^2}{m_N} = \frac{\iprod{\Theta_N}{\btheta^\star}^2}
{N\pnorm{\Theta_N}{}^2} \overset{\P}{\to}
\begin{cases}
0, & \beta\leq\beta_c(\lambda),\\
\Big(1-\frac{1}{\lambda^2}\Big)\Big(1-\frac{\beta_c(\lambda)}{\beta}\Big), & \beta>\beta_c(\lambda).
\end{cases}
\end{align*}
\end{theorem}

Below we prove Theorem \ref{thm:static} in three steps: (1) we compute the limiting free energy of a related spherical Gibbs distribution using the spherical integral formula of \cite{guionnet2005fourier}; (2) we apply the Laplace method to compute the limiting free energy of \eqref{eq:soft-gibbs}; (3) we obtain the limiting overlap by tilting the Gibbs measure in the spike strength $\lambda$.

\subsection{Spherical free energy limit}

Let $\mathbb S_N:=\{x\in\R^N:\pnorm{x}{}^2=N\}$, and let $\omega_N$ denote the uniform probability measure on $\mathbb S_N$. For $a>0$, define the spherical partition function and free energy \begin{align}\label{eq:spherical-Z}
Z_N^{\sph}(a;\Y) := \int_{\mathbb S_N}\exp\big(a x^\top\Y x\big)\omega_N(\d x), \qquad F_N^{\sph}(a;\Y):=\frac{1}{N}\log Z_N^{\sph}(a;\Y).
\end{align}

\begin{lemma}\label{prop:BL}
Fix $\lambda>1$. For every compact interval $K\subset(0,\infty)$,
\begin{align}\label{eq:BL-local-uniform}
\sup_{a\in K} \big|F_N^{\sph}(a;\Y)-F^{\sph}(a,\lambda)\big| \overset{\Prob}{\to} 0,
\end{align}
where
\begin{align}\label{eq:BL-free-energy}
F^{\sph}(a,\lambda) =
\begin{cases}
a^2, & 0<a\leq\dfrac{1}{2\lambda},\\[1mm]
\displaystyle
a\Big(\lambda+\frac{1}{\lambda}\Big) - \frac{1}{2}\log(2a\lambda)-\frac{1}{4\lambda^2}-\frac{1}{2}, & a>\dfrac{1}{2\lambda}.
\end{cases}
\end{align}
\end{lemma}
\begin{proof}
Let $\mu_{\Y,N}$ denote the empirical spectral measure of $\Y$. By Lemmas \ref{lem:wigner_spectral_cdfs} and \ref{lem:outlier} and rank-one interlacing, we have
\begin{align*}
\mu_{\Y,N}\overset{\Prob}{\to}\mu_{\smc},\qquad \lambda_1(\Y)\overset{\Prob}{\to}\tilde\lambda,\qquad \lambda_N(\Y)\overset{\Prob}{\to} -2,
\end{align*}
where the convergence of $\mu_{\Y,N}$ is weak. Applying the rank-one spherical integral formula \cite[Theorem~6]{guionnet2005fourier} along almost surely convergent subsequences gives, for every $a>0$,
\begin{align}\label{eq:intermediate_limit}
F_N^{\sph}(a;\Y) \overset{\Prob}{\to} av(a)-\frac12\int\log(1+2av(a)-2ax)\mu_{\smc}(\d x),
\end{align}
where
\begin{align*}
v(a)=
\begin{cases}
S^{-1}(2a)-(2a)^{-1}, & 2a\leq S(\tilde\lambda),\\
\tilde\lambda-(2a)^{-1}, & 2a>S(\tilde\lambda).
\end{cases}
\end{align*}
Using $S(\tilde\lambda)=\lambda^{-1}$ and $S^{-1}(w)=w+w^{-1}$ for $0<w<1$, we obtain
\begin{align*}
v(a)=
\begin{cases}
2a, & 0<a\leq(2\lambda)^{-1},\\
\tilde\lambda-(2a)^{-1}, & a>(2\lambda)^{-1}.
\end{cases}
\end{align*}
To evaluate the integral in (\ref{eq:intermediate_limit}), note that
\begin{align*}
\int\log(r+r^{-1}-x)\mu_{\smc}(\d x) = \frac{r^2}{2}-\log r,\qquad 0<r<1,
\end{align*}
which holds since both sides admit the same derivative in $r$, and $\lim_{r\rightarrow 0} \Big[\int\log(r+r^{-1}-x)\mu_{\smc}(\d x) + \log r\Big] = \lim_{r\rightarrow 0} r^2/2 = 0$. Taking $r=2a$ for $a\leq(2\lambda)^{-1}$ and $r=\lambda^{-1}$ otherwise gives precisely \eqref{eq:BL-free-energy}.

To upgrade the pointwise convergence to local uniform convergence, note that
\begin{align}\label{eq:spherical-lipschitz}
|F_N^{\sph}(a;\Y)-F_N^{\sph}(a';\Y)| \leq \pnorm{\Y}{\op}|a-a'|.
\end{align}
By Lemma \ref{lem:wigner_spectral_cdfs}, $\pnorm{\Y}{\op}\leq\lambda+3$ with probability tending to one. Thus, by a standard equicontinuity argument, pointwise convergence and \eqref{eq:spherical-lipschitz} imply uniform convergence on every compact interval $K\subset(0,\infty)$, which proves \eqref{eq:BL-local-uniform}.
\end{proof}

\subsection{Free energy of soft-constrained system}

We now compute the limiting free energy of \eqref{eq:soft-gibbs}, namely,
\begin{align}\label{eq:soft_free_energy}
F_{N,\beta}^{\Y} := \frac{1}{N}\log Z_{N,\beta}^{\Y}.
\end{align}
We start by connecting it to the spherical free energy in \eqref{eq:spherical-Z}.

\begin{lemma}\label{lem:free_energy_connect}
For every $\beta>0$,
\begin{align}\label{eq:exact-shell}
Z_{N,\beta}^{\Y} = C_N\int_0^\infty q^{N/2-1}e^{-\beta Nq^2/2} Z_N^{\sph}(\beta q;\Y)\d q,
\end{align}
where $C_N=\pi^{N/2}N^{N/2}/\Gamma(N/2)$. Moreover, conditionally on $\Y$, the density of $m_N$ in \eqref{eq:observables} is given by
\begin{align}\label{eq:radial-density}
\frac{C_N}{Z_{N,\beta}^{\Y}} q^{N/2-1}e^{-\beta Nq^2/2} Z_N^{\sph}(\beta q;\Y),\qquad q>0.
\end{align}
\end{lemma}
\begin{proof}
Using polar coordinates, for any non-negative measurable
$g:\R^N\to\R_+$,
\begin{align}\label{eq:polar-formula}
\int_{\R^N}g(\btheta)\d\btheta = C_N\int_0^\infty q^{N/2-1} \int_{\mathbb S_N}g(\sqrt q x)\omega_N(\d x)\d q.
\end{align}
Then (\ref{eq:exact-shell}) follows by taking $g(\btheta)=\exp\big(\beta\btheta^\top\Y\btheta -\frac{\beta}{2N}\pnorm{\btheta}{}^4\big)$. Moreover, for any non-negative measurable function $\varphi:(0,\infty)\to\R_+$, applying \eqref{eq:polar-formula} to $g(\btheta)\varphi(\pnorm{\btheta}{}^2/N)$ gives
\begin{align*}
\E[\varphi(m_N)\mid\Y] = \frac{C_N}{Z_{N,\beta}^{\Y}} \int_0^\infty \varphi(q)q^{N/2-1} e^{-\beta Nq^2/2}Z_N^{\sph}(\beta q;\Y)\d q,
\end{align*}
which proves \eqref{eq:radial-density}.
\end{proof}

We will use the following version of the Laplace principle.

\begin{lemma}\label{lem:laplace}
Let $H_N:(0,\infty)\to\R$ be random continuous functions and let $H:(0,\infty)\to\R$ be deterministic and continuous. Suppose:
\begin{enumerate}
\item For every compact interval $I\subset(0,\infty)$, $\sup_{q\in I}|H_N(q)-H(q)|\overset{\Prob}{\to}0$.
\item There exists a deterministic continuous function $h:(0,\infty)\to\R$ satisfying
\begin{align*}
\lim_{q\downarrow0}h(q)=\lim_{q\to\infty}h(q)=-\infty, \qquad \int_0^\infty e^{h(q)}\d q<\infty,
\end{align*}
such that, with probability tending to one, $H_N(q)\leq h(q)$ for every $q>0$.
\item $H$ has a unique maximizer $q_\star\in(0,\infty)$.
\end{enumerate}
Assume also that $\int_0^\infty e^{NH_N(q)}\d q<\infty$ almost surely, and define
\begin{align*}
\nu_N(\d q):= \frac{e^{NH_N(q)}\d q}{\int_0^\infty e^{NH_N(u)}\d u}.
\end{align*}
Then
\begin{align}\label{eq:laplace-pressure}
\frac{1}{N}\log\int_0^\infty e^{NH_N(q)}\d q \overset{\Prob}{\to} H(q_\star),
\end{align}
and, for every $\eps>0$,
\begin{align}\label{eq:laplace-concentration}
\nu_N(|q-q_\star|>\eps)\overset{\Prob}{\to}0.
\end{align}
\end{lemma}
\begin{proof}
Let $H_\star:=H(q_\star)$. Fix $\eta>0$ and choose a compact interval $I\subset(0,\infty)$ containing $q_\star$ in its interior such that $\sup_{q\notin I}h(q)\leq H_\star-4\eta$. By continuity of $H$, there is an interval $J\subset I$ of positive length containing $q_\star$ such that $H(q)\geq H_\star-\eta$ for every $q\in J$. By conditions (1) and (2), with probability tending to one,
\begin{align*}
H_N(q)\leq h(q)\quad\text{for every }q>0, \qquad \sup_{q\in I}|H_N(q)-H(q)|\leq\eta.
\end{align*}
On this event, for all sufficiently large $N$,
\begin{align*}
\int_{I^c}e^{NH_N(q)}\d q \leq\int_{I^c}e^{Nh(q)}\d q \leq e^{(N-1)(H_\star-4\eta)} \int_0^\infty e^{h(q)}\d q \leq e^{N(H_\star-3\eta)}.
\end{align*}
Consequently,
\begin{align}\label{eq:energy_lower_upper}
|J|e^{N(H_\star-2\eta)} \leq\int_0^\infty e^{NH_N(q)}\d q \leq |I|e^{N(H_\star+\eta)} + e^{N(H_\star-3\eta)}.
\end{align}
Taking logarithms, dividing by $N$, and letting $\eta\downarrow0$ proves \eqref{eq:laplace-pressure}.

For (\ref{eq:laplace-concentration}), fix $\eps>0$. Conditions (1) and (2) imply $H(q)\leq h(q)$ for every $q>0$, so $H(q)\to-\infty$ both as $q\downarrow0$ and as $q\to\infty$. By uniqueness of the maximizer, we can choose $\eta>0$ such that $\sup_{|q-q_\star|\geq\eps}H(q)\leq H_\star-4\eta$. On the same event as above, with $I$ and $J$ chosen for this
value of $\eta$, we have
\begin{align*}
\int_{|q-q_\star|\geq\eps}e^{NH_N(q)}\d q \leq |I|e^{N(H_\star-3\eta)} + \int_{I^c}e^{NH_N(q)}\d q \leq (|I|+1)e^{N(H_\star-3\eta)}.
\end{align*}
Combining this with the first inequality in (\ref{eq:energy_lower_upper}), we have
\begin{align*}
\nu_N(|q-q_\star|\geq\eps) = \frac{\int_{|q-q_\star|\geq \eps} e^{NH_N(q)}\d q}{\int e^{NH_N(q)}\d q} \leq \frac{|I|+1}{|J|}e^{-N\eta},
\end{align*}
which proves \eqref{eq:laplace-concentration}.
\end{proof}

To apply Lemma \ref{lem:laplace}, define
\begin{align}\label{eq:Phi}
\Phi_{\beta,\lambda}(q) := \frac12\log q-\frac\beta2q^2+F^{\sph}(\beta q,\lambda), \qquad q>0,
\end{align}
and write
\begin{align}\label{eq:P_simplified}
\bar\cP(\lambda,\beta) := \sup_{q>0}\Phi_{\beta,\lambda}(q), \qquad \cP(\lambda,\beta) := \frac12 + \frac12\log(2\pi) + \bar\cP(\lambda,\beta).
\end{align}
We first identify the maximizer and the derivative of $\cP$.

\begin{lemma}\label{lem:Phi_property}
For every $\lambda>1$ and $\beta>0$, $\Phi_{\beta,\lambda}$ has a unique maximizer
\begin{align}\label{eq:q_star}
q_\star(\beta,\lambda) =
\begin{cases}
\displaystyle\frac{1}{\sqrt{2\beta(1-2\beta)}}, &0<\beta\leq\beta_c(\lambda),\\[1mm]
\tilde\lambda, &\beta>\beta_c(\lambda),
\end{cases}
\end{align}
where the two branches agree at $\beta=\beta_c(\lambda)$. Moreover,
\begin{align}\label{eq:reduced_pressure}
\bar\cP(\lambda,\beta) =
\begin{cases}
\displaystyle -\frac14-\frac14\log\big(2\beta(1-2\beta)\big), &0<\beta\leq\beta_c(\lambda),\\[1mm]
\displaystyle \frac{\beta\tilde\lambda^2}{2} -\frac12\log(2\beta\lambda)-\frac{1}{4\lambda^2}-\frac12, &\beta>\beta_c(\lambda).
\end{cases}
\end{align}
For each fixed $\beta>0$, the map $\lambda\mapsto\cP(\lambda,\beta)$ is differentiable on $(1,\infty)$, with
\begin{align}\label{eq:par_P_derivative_lambda}
\partial_\lambda\cP(\lambda,\beta) =
\begin{cases}
0,&\beta\leq\beta_c(\lambda),\\
\displaystyle \beta\tilde\lambda\Big(1-\frac{1}{\lambda^2}\Big) \Big(1-\frac{\beta_c(\lambda)}{\beta}\Big), &\beta>\beta_c(\lambda).
\end{cases}
\end{align}
\end{lemma}

\begin{proof}
Let $q_c:=1/(2\beta\lambda)$ be the separation point of the two branches in \eqref{eq:BL-free-energy} with the change of variable $a/\beta = q$. Substituting into \eqref{eq:Phi} gives
\begin{align*}
\Phi_{\beta,\lambda}(q) = 
\begin{cases}
\displaystyle \frac12\log q-\frac\beta2(1-2\beta)q^2, &q\leq q_c,\\[1mm]
\displaystyle -\frac\beta2q^2+\beta\tilde\lambda q -\frac12\log(2\beta\lambda)-\frac{1}{4\lambda^2}-\frac12, &q\geq q_c.
\end{cases}
\end{align*}
The two branches and their first derivatives agree at $q_c$, and
\begin{align*}
\partial_q\Phi_{\beta,\lambda}(q) =
\begin{cases}
\displaystyle\frac{1}{2q}-\beta(1-2\beta)q,&q\leq q_c,\\[1mm]
\beta(\tilde\lambda-q),&q\geq q_c.
\end{cases}
\end{align*}
For $q<q_c$,
\begin{align*}
\partial_q^2\Phi_{\beta,\lambda}(q) = -\frac{1}{2q^2}-\beta(1-2\beta) \leq -\beta-2\beta^2(\lambda^2-1)<0,
\end{align*}
while for $q>q_c$, the second derivative is $-\beta$. Thus $\Phi_{\beta,\lambda}$ is strictly concave. Its derivative tends to $+\infty$ as $q\downarrow0$ and to $-\infty$ as $q\to\infty$, so it has a unique maximizer. Since
\begin{align*}
\partial_q\Phi_{\beta,\lambda}(q_c) = \beta\tilde\lambda-\frac{1}{2\lambda} = \tilde\lambda\big(\beta-\beta_c(\lambda)\big),
\end{align*}
the maximizer lies in the first branch when $\beta\leq\beta_c(\lambda)$ and in the second when $\beta\geq\beta_c(\lambda)$. Solving $\partial_q\Phi_{\beta,\lambda}=0$ on the corresponding branch gives \eqref{eq:q_star}. Substituting $q_\star$ into $\Phi_{\beta,\lambda}$ gives \eqref{eq:reduced_pressure}.

It remains to prove the claimed formula for $\partial_\lambda\mathcal P(\lambda,\beta)$. For fixed $\beta>0$, when $\beta<\beta_c(\lambda)$, the expression for $\mathcal P(\lambda,\beta)$ does not
depend on $\lambda$, so
$\partial_\lambda\mathcal P(\lambda,\beta)=0$.
When $\beta>\beta_c(\lambda)$, differentiating gives
\begin{align*}
\partial_\lambda\mathcal P(\lambda,\beta) = \beta\tilde\lambda\Big(1-\frac{1}{\lambda^2}\Big) -\frac{1}{2\lambda}+\frac{1}{2\lambda^3} =\Big(1-\frac{1}{\lambda^2}\Big)\Big(\beta\tilde\lambda-\frac{1}{2\lambda}\Big) =\beta\tilde\lambda\Big(1-\frac{1}{\lambda^2}\Big)\Big(1-\frac{\beta_c(\lambda)}{\beta}\Big).
\end{align*}
Finally, fix $\lambda_0>1$ such that $\beta=\beta_c(\lambda_0)$.
Since
\begin{align*}
\lim_{\lambda\to\lambda_0}q_\star(\beta,\lambda)  = q_\star(\beta,\lambda_0)=\lambda_0+\lambda_0^{-1},
\end{align*}
and $\Phi_{\beta,\lambda}(q)$ is jointly continuous in $(\lambda,q)$, $\mathcal P(\cdot,\beta)$ is continuous at $\lambda_0$. Moreover, by the derivative formulas above, we have $\lim_{\lambda\to\lambda_0,\,\lambda\neq\lambda_0}\partial_\lambda\mathcal P(\lambda,\beta)=0$. By the mean value theorem, $\mathcal P(\cdot,\beta)$ is differentiable at $\lambda_0$ with $\partial_\lambda\mathcal P(\lambda_0,\beta)=0$. This completes the proof.
\end{proof}

We can now state and prove the limit of the soft free energy and the concentration of $m_N$.

\begin{proposition}\label{prop:soft_pressure}
For every fixed $\lambda>1$ and $\beta>0$,
\begin{align}\label{eq:soft-pressure-limit}
F_{N,\beta}^{\Y}\overset{\P}{\to}\cP(\lambda,\beta) =\frac12 + \frac12\log(2\pi) + \Phi_{\beta,\lambda}(q_\star),
\end{align}
where $q_\star(\beta,\lambda)$ is given by (\ref{eq:q_star}). Moreover, $m_N$ of \eqref{eq:observables} satisfies
\begin{align}\label{eq:radius-concentration}
m_N \overset{\P}{\to} q_\star(\beta,\lambda).
\end{align}
\end{proposition}
\begin{proof}
Define
\begin{align}\label{eq:HN}
H_N(q):=\Big(\frac12-\frac1N\Big)\log q - \frac\beta2q^2+F_N^{\sph}(\beta q;\Y).
\end{align}
By Lemma \ref{prop:BL}, $H_N\to\Phi_{\beta,\lambda}$ locally
uniformly in probability, verifying condition (1) of Lemma \ref{lem:laplace}. Moreover, $F_N^{\sph}(\beta q;\Y)\leq\beta q\pnorm{\Y}{\op}$, and $\pnorm{\Y}{\op}\leq\lambda+3$ with probability tending to one by Lemma \ref{lem:wigner_spectral_cdfs}. Consequently, for $N\geq4$, with probability tending to one, $H_N(q)\leq h(q)$ for every $q>0$, where
\begin{align*}
h(q) := \frac14\log q - \frac{\beta}{2}q^2 + \Big(\beta(\lambda+3)+\frac14\Big)q.
\end{align*}
Since $h(q)\to-\infty$ both as $q\downarrow0$ and as $q\to\infty$, and $\int_0^\infty e^{h(q)}\d q<\infty$, condition (2) of Lemma \ref{lem:laplace} is satisfied. Condition (3) is also satisfied since $\Phi_{\beta,\lambda}$ admits a  unique maximizer $q_\star(\beta,\lambda)$ given by Lemma \ref{lem:Phi_property}. The normalizing integral is finite for every realization of $\Y$, since
\begin{align*}
e^{NH_N(q)} \leq q^{N/2-1} \exp\left(-\frac{N\beta}{2}q^2 + N\beta q\pnorm{\Y}{\op}\right).
\end{align*}
Thus all the assumptions of Lemma \ref{lem:laplace} are satisfied.

By \eqref{eq:exact-shell},
\begin{align*}
F_{N,\beta}^{\Y} = \frac1N\log C_N + \frac1N\log\int_0^\infty e^{NH_N(q)}\d q.
\end{align*}
Stirling's formula gives $N^{-1}\log C_N\to\frac12+\frac12\log(2\pi)$, so \eqref{eq:laplace-pressure} proves \eqref{eq:soft-pressure-limit}. Moreover, by \eqref{eq:radial-density}, the conditional law of $m_N$ given $\Y$ is precisely the probability measure $\nu_N$ in Lemma \ref{lem:laplace}. Hence \eqref{eq:laplace-concentration} gives \eqref{eq:radius-concentration}.
\end{proof}

\subsection{Completing the proof}

We need one more lemma that, given an observable and a base measure,
computes the limiting value of the observable under a linear tilt
of the base measure.

\begin{lemma}\label{lem:tilting}
For each $N$, let $\mu_N$ be a finite, possibly random measure,
let $X_N\geq0$ be measurable, and define
\begin{align*}
Z_N(t):=\int e^{NtX_N}\mu_N(\d x),
\qquad p_N(t):=\frac1N\log Z_N(t).
\end{align*}
Suppose that, on an open interval containing $t_0$,
$0<Z_N(t)<\infty$ almost surely and
$p_N(t)\to p(t)$ in probability for every fixed $t$, where $p$ is
deterministic and differentiable at $t_0$.
Let $\nu_{N,t_0}$ be the probability measure with density
$Z_N(t_0)^{-1}e^{Nt_0X_N}$ with respect to $\mu_N$.
Then, for every $\eps>0$,
\begin{align}\label{eq:tilting-concentration}
\nu_{N,t_0}\big(|X_N-p'(t_0)|>\eps\big)
\overset{\P}{\to}0.
\end{align}
\end{lemma}

\begin{proof}
Fix $\eps>0$. By differentiability, choose $h>0$ sufficiently small that
\begin{align}\label{eq:secant}
\frac{p(t_0+h)-p(t_0)}{h} \leq p'(t_0)+\frac\eps2, \qquad  \frac{p(t_0)-p(t_0-h)}{h} \geq p'(t_0)-\frac\eps2.
\end{align}
By the definition of $\nu_{N,t_0}$, we have
\begin{align*}
\E_{\nu_{N,t_0}}[e^{\pm NhX_N}] = \frac{Z_N(t_0\pm h)}{Z_N(t_0)} = \exp\big(N[p_N(t_0\pm h)-p_N(t_0)]\big).
\end{align*}
Applying the exponential Markov inequality gives
\begin{align*}
\nu_{N,t_0}\big(X_N\geq p'(t_0)+\eps\big) & \leq\exp\Big(N\big[p_N(t_0+h)-p_N(t_0) - h(p'(t_0)+\eps)\big]\Big),\\
\nu_{N,t_0}\big(X_N\leq p'(t_0)-\eps\big) & \leq\exp\Big(N\big[p_N(t_0-h)-p_N(t_0) + h(p'(t_0)-\eps)\big]\Big).
\end{align*}
By pointwise convergence of $p_N$ at $t_0\pm h, t_0$ and \eqref{eq:secant}, each exponent is at most $-Nh\eps/4$ with probability tending to one. This proves \eqref{eq:tilting-concentration}.
\end{proof}

We are now ready to conclude the proof of Theorem \ref{thm:static}.

\begin{proof}[Proof of Theorem \ref{thm:static}]
Fix $\lambda>1$ and $\beta>0$, and keep the same matrix $\W$ and signal $\btheta^\star$ throughout while varying the spike strength. Write
\begin{align*}
\Y(t):=\W+\frac{t}{N}\btheta^\star\btheta^{\star\top}.
\end{align*}
Let
\begin{align}\label{eq:base-measure}
\mu_N(\d\btheta) :=\exp\Big(\beta\btheta^\top\W\btheta -\frac{\beta}{2N}\pnorm{\btheta}{}^4\Big)\d\btheta
\end{align}
be the unspiked part of the Gibbs density \eqref{eq:soft-gibbs}, which is a finite random measure on $\R^N$. Define the observable $X_N(\btheta) := \beta\big(\iprod{\btheta}{\btheta^\star}/N\big)^2$. For every $t>0$,
\begin{align}\label{eq:lambda-tilt}
\beta\btheta^\top\Y(t)\btheta = \beta\btheta^\top\W\btheta + \frac{\beta t}{N}\iprod{\btheta}{\btheta^\star}^2 = \beta\btheta^\top\W\btheta+NtX_N(\btheta).
\end{align}
We verify the assumptions of Lemma \ref{lem:tilting} with base measure $\mu_N$ and observable $X_N$. By \eqref{eq:lambda-tilt}, we have (recall $Z_{N,\beta}^{\Y(t)}, F_{N,\beta}^{\Y(t)}, \Pi_{N,\beta}^{\Y(t)}$ defined in (\ref{eq:soft_partition_function}), (\ref{eq:soft_free_energy}), (\ref{eq:soft-gibbs}) respectively, with $\Y(t)$ in place of $\Y$)
\begin{align*}
Z_N(t) = Z_{N,\beta}^{\Y(t)},\qquad p_N(t) = F_{N,\beta}^{\Y(t)}, \qquad \nu_{N,t} = \Pi_{N,\beta}^{\Y(t)}.
\end{align*}
Note that $0<Z_N(t)<\infty$ for every $t\in\R$, since
\begin{align*}
Z_N(t)\leq \int_{\R^N}\exp\Big(\beta\pnorm{\Y(t)}{\op}\pnorm{\btheta}{}^2 -\frac{\beta}{2N}\pnorm{\btheta}{}^4 \Big)\d\btheta<\infty.
\end{align*} 
Fix an open interval $I\subset(1,\infty)$ containing $\lambda$. For each fixed $t\in I$, Proposition \ref{prop:soft_pressure} gives $p_N(t)\overset{\Prob}{\to}\mathcal P(t,\beta)$, and Lemma \ref{lem:Phi_property} shows that $t\mapsto\mathcal P(t,\beta)$ is differentiable on $I$. Thus all the assumptions of Lemma \ref{lem:tilting} are satisfied. 

Applying the lemma with $t_0=\lambda$ and noting that $X_N(\Theta_N)=\beta\rho_N^2$, we obtain
\begin{align}\label{eq:rho-limit}
\rho_N^2\overset{\P}{\to} \frac1\beta\partial_\lambda\cP(\lambda,\beta) =
\begin{cases}
0,&\beta\leq\beta_c(\lambda),\\
\displaystyle \tilde\lambda\Big(1-\frac{1}{\lambda^2}\Big) \Big(1-\frac{\beta_c(\lambda)}{\beta}\Big), &\beta>\beta_c(\lambda),
\end{cases}
\end{align}
where the derivative formula is given by (\ref{eq:par_P_derivative_lambda}). For the second moment $m_N$, \eqref{eq:radius-concentration} gives $m_N\overset{\P}{\to}q_\star(\beta,\lambda)$ in (\ref{eq:q_star}), which is strictly positive for every $\beta > 0$. Combining with \eqref{eq:rho-limit},
\begin{align*}
\frac{\iprod{\Theta_N}{\btheta^\star}^2}{N\pnorm{\Theta_N}{}^2} =\frac{\rho_N^2}{m_N} \overset{\P}{\to} \frac{1}{\beta q_\star(\beta,\lambda)} \partial_\lambda\cP(\lambda,\beta).
\end{align*}
For $\beta\leq\beta_c(\lambda)$, the numerator vanishes so the limit is zero. For $\beta>\beta_c(\lambda)$, we have $q_\star(\beta,\lambda)=\tilde\lambda$, and thus
\begin{align*}
\frac{\rho_N^2}{m_N}\overset{\P}{\to} \Big(1-\frac{1}{\lambda^2}\Big) \Big(1-\frac{\beta_c(\lambda)}{\beta}\Big),
\end{align*}
as claimed. The proof is complete.
\end{proof}

\bibliographystyle{alpha}
\bibliography{spike_dmft}
	
\end{document}